\documentclass{article}
\usepackage{braket,tikz,float,mathrsfs,verbatim,bbm,dsfont, amssymb,mathtools,amsthm,enumerate,hyperref}
\usepackage{float}
\usepackage{algorithm}
\usepackage{algorithmic}
\usepackage[margin=1.0in]{geometry}
\usepackage{xcolor}
\usepackage{hyperref}
\hypersetup{hidelinks}

\newtheorem{Thm}{Theorem}[section] 
\newtheorem{Def}[Thm]{Definition} 
\newtheorem{Lemma}[Thm]{Lemma} 
\newtheorem{Coro}[Thm]{Corollary}
\newtheorem{Ex}{Example}[section]
\newtheorem{Prop}[Thm]{Proposition}
\newtheorem{remark}{Remark}[section]
\newtheorem{Asm}{Assumption}[section]

\let\oldthebibliography\thebibliography
\renewcommand{\thebibliography}[1]{%
  \oldthebibliography{#1}%
  \small                      % reference（10pt -> 9pt）
  \setlength{\itemsep}{0pt}%  % reference no space
  \setlength{\parskip}{0pt}%
}

\numberwithin{equation}{section}

\newcommand{\Pcal}{\mathcal{P}}
\newcommand{\Ccal}{\mathcal{C}}
\newcommand{\Vcal}{\mathcal{V}}
\newcommand{\Mcal}{\mathcal{M}}
\newcommand{\Ecal}{\mathcal{E}}

\newcommand{\Lcal}{\mathcal{L}}

\newcommand{\Ical}{\mathcal{I}}

\newcommand{\Tcal}{\mathcal{T}}

\newcommand{\Bcal}{\mathcal{B}}
\newcommand{\Dcal}{\mathcal{D}}
\newcommand{\Fcal}{\mathcal{F}}
\newcommand{\Scal}{\mathcal{S}}

\newcommand{\E}{\mathbb{E}}
\newcommand{\C}{\mathbb{C}}
\newcommand{\N}{\mathbb{N}}
\newcommand{\Z}{\mathbb{Z}}
\newcommand{\R}{\mathbb{R}}
\newcommand{\T}{\mathbb{T}}
\newcommand{\D}{\mathbb{D}}
\newcommand{\one}{\mathbbm{1}}

\newcommand{\Kcal}{\mathcal{K}}

\newcommand{\mRPC}{\mathrm{mRPC}}

\newcommand{\Span}{\operatorname{span}}
\newcommand{\diag}{\operatorname{diag}}

\newcommand{\Ext}{\mathrm{Ext}}
\newcommand{\Id}{\mathbf{I}}

\newcommand{\ad}{\operatorname{ad}}
\newcommand{\Tr}{\operatorname{Tr}}
\newcommand{\sign}{\operatorname{sign}}

\newcommand{\normw}[2]{\left\|#1\right\|_{\ell^1_{#2}}}

\title{Convergence Analysis of a Recursive Polynomial Chaos Moment Closure for Stochastic Differential Equations on the Torus}

\author{
Guillaume Bal\thanks{Corresponding author. Departments of Statistics and Mathematics, University of Chicago, Chicago, IL 60637, USA. Email: \texttt{guillaumebal@uchicago.edu}.}
\and
Shengbo Ma\thanks{Department of Mathematics, The University of Hong Kong, Pokfulam Road, Hong Kong SAR, P.R. China. Email: \texttt{u3011677@connect.hku.hk}.}
\and
Su Zhang\thanks{Department of Mathematics, The University of Hong Kong, Pokfulam Road, Hong Kong SAR, P.R. China. Email: \texttt{zhangsu24@connect.hku.hk}.}
\and
Zhiwen Zhang\thanks{Corresponding author. Department of Mathematics, The University of Hong Kong, Pokfulam Road, Hong Kong SAR, P.R. China. Email: \texttt{zhangzw@hku.hk}.}
}

\date{}

\begin{document}
    \maketitle

   \begin{abstract}
        We study moment closure schemes for approximating probability laws and Fourier moments of stochastic differential equations on the $d$-dimensional torus $\mathbb{T}^d$. Building on recursive polynomial chaos, we formulate a multidimensional moment-based closure, $\mathbb{T}^d$-mRPC, that reconstructs exterior moments via orthogonal projections onto lower-degree trigonometric polynomials in the inner product induced by stored moments. In any dimension, this gives an explicit, grid-free, non-iterative closure via local Toeplitz Gram matrices, acting index-wise as a local maximum-determinant completion. Under regularity and small-oscillation conditions, we develop a convergence framework for explicit Euler moment closures. We formulate static decay and local stability conditions ensuring that any closure remains well defined on any finite time horizon, preserves strict positive definiteness of the multilevel Toeplitz moment matrices, and converges with explicit algebraic rates in $\ell^1$. The extended moments correspond to strictly positive densities converging in $L^\infty$ and the $1$-Wasserstein metric. Besides mRPC, the zero, Shannon maximum entropy, and Burg maximum entropy closures satisfy these conditions. For $\mathbb{T}^d$-mRPC, we verify them without a priori stability assumptions by establishing uniform off-diagonal decay of inverse Gram matrices via iterated commutators. We further prove one-dimensional exactness and unbiased stationary recovery on Bernstein--Szeg\H{o} densities, show that $\mathbb{T}^d$-mRPC avoids higher-dimensional existence obstructions of the global Burg closure, and extend the scheme to anisotropic and sparse index sets. Numerical experiments in one, three, and four dimensions illustrate the theory and compare mRPC with the zero, Shannon, and Burg closures.
    \end{abstract}

    
    
    \section{Introduction}
    This paper considers the numerical approximation of probability laws and Fourier moments of stochastic differential equations (SDEs) on the $d$-dimensional torus $\T^d \cong [0,2\pi)^d$,
    \[
      d\theta_t = b(\theta_t)\,dt + \sigma(\theta_t)\,dW_t,
    \]
    whose density $p(t,\theta)$ solves the associated Fokker--Planck equation $\partial_t p = -\nabla_\theta\cdot(bp) + \nabla_\theta^2:(\nu p)$ with $\nu = \tfrac12\sigma\sigma^\top$. Periodic diffusions of this form arise in many problems of statistical mechanics and applied sciences, such as Brownian motion in periodic potentials, coupled phase oscillators, passive tracer transport in periodic flows, and periodic homogenization \cite{ zbMATH03890953, MAJDA1999237,zbMATH03627589,zbMATH06313590}. Standard Monte Carlo methods and their variants \cite{zbMATH05913352,zbMATH01215244,zbMATH06443651} are broadly applicable but suffer from slow statistical convergence, while direct PDE discretizations of the Fokker--Planck equation become costly as dimension grows. Spectral surrogates based on polynomial chaos expansions (PCE) and generalized polynomial chaos (gPC) \cite{zbMATH03031370,zbMATH01848753,zbMATH05046936} avoid sampling, yet face a curse of dimensionality in time for Brownian-forced systems: representing white noise over $[0,T]$ requires a growing number of independent random variables, leading to exponential basis growth and often to spurious oscillations over long horizons \cite{luo2006wiener,zbMATH06200795}.

    Measure-adapted dynamical basis methods address this growth by exploiting the Markov property of white-noise forcing: the stochastic basis or collocation rule is updated to follow the evolving law, as in TDgPC \cite{zbMATH05810894}, DgPC \cite{zbMATH06605414,zbMATH06832673,Lacour2020DynamicSF}, dynamical sparse grid collocation \cite{arXiv:1706.03712}, and the recursive polynomial chaos (RPC) method \cite{arXiv:2605.03853}. In the moment-based implementation of RPC, denoted $\mRPC$, projecting the one-step dynamics onto the orthonormal polynomials of the current law turns the basis evolution into a closed discrete system for the moments. On $\R^d$, however, the convergence proof in \cite{arXiv:2605.03853} relies on unverified stability assumptions on the numerical iterates, namely that the Hankel moment matrices stay positive definite and that the computed moments obey uniform factorial growth bounds. The aim of this paper is to formulate $\mRPC$ on $\T^d$, to embed it into a general framework for Fourier moment closure schemes in which convergence and positivity preservation are proved without such assumptions, and to establish the structural properties of the resulting closure.

    On $\T^d$, the Fourier moments of the law satisfy an infinite linear hierarchy of ODEs, coupled through the Fourier coefficients of the drift and diffusion. Truncating these coefficients to a finite bandwidth makes the coupling local, so that advancing a box of stored moments requires only a closure rule that determines the unresolved moments on a boundary shell from the stored ones. A closure thus confines the moment evolution to a finite-dimensional manifold parametrized by the stored moments, much as dynamical low-rank methods---the dynamically orthogonal \cite{zbMATH05666201} and bi-orthogonal \cite{zbMATH06334689,zbMATH06334684} methods and dynamical low-rank approximation \cite{zbMATH05268603,zbMATH07489359,zbMATH07074837,zbMATH07984333}---confine a high-dimensional evolution to a manifold of low-rank states; the closures considered below differ in the manifold they select. The simplest one, the zero closure, sets the shell moments to zero and recovers the Fourier--Galerkin discretization of the Fokker--Planck equation; it is explicit and grid-free but discards shell correlations and can violate positivity. Global maximum entropy closures instead take the shell moments from the density with the stored moments that maximizes the Shannon entropy of kinetic theory \cite{zbMATH01554087,zbMATH01882741} or the Burg entropy of spectral estimation and rational covariance extension \cite{burg1975maximum,zbMATH03477793,zbMATH05454396,zbMATH06623929}; they preserve positivity, but require nonlinear optimization and multidimensional quadrature at every time step.

    The above discussion motivates a closure that operates directly in the Fourier domain. Building on \cite{arXiv:2605.03853}, we formulate the $\T^d$-$\mRPC$ closure directly in the Fourier domain: each exterior shell moment is reconstructed by splitting its frequency into two halves, orthogonally projecting the two associated Fourier modes onto a lower-degree trigonometric polynomial subspace in the inner product induced by the stored moments, and taking the inner product of the projections. In one dimension, this projection subspace is spanned by the finite Cantero--Moral--Vel\'azquez (CMV) basis of orthogonal polynomials on the unit circle \cite{zbMATH01880062,zbMATH02134205}; in arbitrary dimension, the closure reduces to an explicit, basis-free matrix expression in terms of local Toeplitz Gram matrices of stored moments. Unlike the global entropy closures, $\T^d$-$\mRPC$ is therefore grid-free and non-iterative, while preserving local positivity. We retain the name $\mRPC$ for this periodic closure: although it differs in form from the algorithm of \cite{arXiv:2605.03853}, it rests on the same principle, operating solely on moments via orthogonal projection onto polynomials adapted to the current law.

    We prove convergence for explicit Euler schemes with a general closure. The closure is only required to be consistent and stable near the moment sequences of smooth positive densities: it preserves Hermitian symmetry, the shell moments it returns inherit the high-frequency decay of the exact ones, and it is locally Lipschitz in $\ell^1$, with constants independent of the truncation level. Under smoothness assumptions on the coefficients and the initial density, a small-oscillation condition on the diffusion matrix, and a CFL-type condition, Theorem~\ref{thm:main} shows that such a scheme remains well defined on any finite time interval, keeps the multilevel Toeplitz moment matrices positive definite, and converges in $\ell^1$. Theorem~\ref{thm:prob_measure} and Corollary~\ref{coro:W1} further show that the closure-extended moments are those of a strictly positive probability density, which converges in $L^\infty$ and in the $1$-Wasserstein metric. This general framework encompasses the zero, Shannon, and Burg closures introduced above. For $\T^d$-$\mRPC$, we verify its requirements without any a priori stability assumption on the numerical iterates; the key ingredient is a uniform off-diagonal decay estimate for the inverse Gram matrices, obtained via iterated commutators with position operators.

    $\T^d$-$\mRPC$ is not meant to be the closure of choice in all situations: on smooth problems with weak coupling, the zero closure is often the cheapest option. Its interest lies in a combination of properties that none of the other closures considered here shares, which we establish in Section~\ref{sec:mrpc_analysis}. In one dimension, Theorem~\ref{thm:verblunsky} bounds its closure error by the Verblunsky coefficients of the law with indices near the truncation level. The closure is therefore exact on Bernstein--Szeg\H{o} laws of sufficiently low degree, whose Verblunsky coefficients vanish beyond their degree, and on their tensor products in any dimension; these include sharply peaked densities on which Fourier truncation converges slowly. Bernstein--Szeg\H{o} laws are not exceptional as invariant laws: we show that in one dimension, every SDE with smooth coefficients and non-degenerate diffusion is a limit of SDEs with such invariant densities. We also show that in the long-time limit, what matters is the error that the closure makes on the invariant moments. If it vanishes, the invariant moments are a fixed point of the scheme, to which nearby solutions converge exponentially under a contraction condition; otherwise, the fixed points near the invariant moments deviate from them by at most a multiple of this error. Moreover, each shell moment is the maximum-determinant completion of a local Gram matrix, the same variational principle that the Burg closure applies globally. The local problems have a unique solution whenever the Toeplitz matrix of the stored moments is positive definite. By contrast, Proposition~\ref{prop:mrpc_burg_comparison} shows that for $d\ge3$ the Burg closure is undefined on some such arrays near those of smooth positive densities, where the $\mRPC$ extension is still realized by a strictly positive density. Finally, since the closure involves only stored moments and requires no spatial quadrature, we extend the algorithm to sparse index sets and establish its convergence analysis in Proposition~\ref{prop:sparse_mrpc}, which provides explicit error bounds on anisotropic boxes and hyperbolic crosses.

   Numerical experiments compare $\mRPC$ with the zero, Shannon, and Burg closures. On a smooth one-dimensional problem, all four closures converge nearly exponentially in the truncation level, including in parameter regimes that are not covered by Theorem~\ref{thm:main}. With a strongly oscillating diffusion coefficient, $\mRPC$ remains accurate well beyond the small-oscillation threshold of the theory but loses stability when the oscillation becomes too large, so that this condition cannot simply be dropped; the smallest eigenvalue of the extended Toeplitz matrix serves as an a posteriori monitor of admissibility. For a four-dimensional diffusion whose invariant density is a tensor product of Bernstein--Szeg\H{o} densities, the $\mRPC$ error decays exponentially in time, whereas the other three closures level off at errors between $5\%$ and $17\%$. For advection-dominated transport in a three-dimensional ABC-type flow, $\mRPC$ meets the prescribed tolerances at the same truncation level as the Shannon closure and at lower cost, while the Burg closure fails on coarse quadrature grids and is prohibitively expensive on the fine grid where it succeeds.

    \paragraph{Outline.} The paper is organized as follows. Section~\ref{sec:setting} derives the Fourier moment hierarchy and defines the closure scheme, and Section~\ref{sec:mrpc} introduces the $\T^d$-$\mRPC$ closure. Section~\ref{sec:main} states the assumptions and main results, which are proved for general closure maps in Section~\ref{Conver}. Section~\ref{sec:mrpc_analysis} verifies the closure assumptions for $\T^d$-$\mRPC$ and establishes the properties described above. Section~\ref{sec:numerics} presents the numerical experiments, and Appendices~\ref{app:pos_smooth}--\ref{app:mrpc_proofs} collect technical proofs.

    \paragraph{Notation.}
    For a multi-index $n=(n_1,\dots,n_d)\in\Z^d$, we write $|n|_\infty=\max_{1\le\alpha\le d}|n_\alpha|$, $|n|_1=\sum_{\alpha=1}^d|n_\alpha|$, and $|n|_2=(\sum_{\alpha=1}^d n_\alpha^2)^{1/2}$, so that $|n|_\infty\le|n|_2\le|n|_1\le d\,|n|_\infty$; for $s\ge0$, the weights $(1+|n|_\infty)^s$ and $(1+|n|_1)^s$ are submultiplicative. For a scalar sequence $x=(x_n)_{n\in\Z^d}\subset\C$ and $M\in\N_0$, we set $\|x\|_{\ell^1}=\sum_{n\in\Z^d}|x_n|$, $\normw{x}{s}=\sum_{n\in\Z^d}(1+|n|_\infty)^s|x_n|$, $\|x\|_{1,M}=\sum_{|n|_\infty\le M}|x_n|$, and $\delta_M(x,\tilde x)=\|x-\tilde x\|_{1,M}$. For vector-valued sequences $(x_n)\subset\C^d$ or matrix-valued sequences $(x_n)\subset\C^{d\times d}$, $|x_n|$ in the $\ell^1$ and $\ell^1_s$ norms denotes the Euclidean norm $|x_n|_2$ and the spectral norm $\|x_n\|_{2\to2}$, respectively. A sequence $c$ is Hermitian on a symmetric index set $B\subset\Z^d$ if $c_{-n}=\overline{c_n}$ for all $n\in B$.

    \section{Moment equations and the closure scheme}\label{sec:setting}

In this section we derive the Fourier moment hierarchy of the SDE on $\T^d$ together with its finite-bandwidth approximation, and formulate the general discrete moment closure scheme.

\subsection{Dynamics and moment equations}\label{subsec:dynamics}

Consider the $d$-dimensional SDE on $\T^d\cong[0,2\pi)^d$,
\begin{equation}\label{eq:sde_exact}
  d\theta_t=b(\theta_t)\,dt+\sigma(\theta_t)\,dW_t,
\end{equation}
where $b:\T^d\to\R^d$ is the drift, $\sigma:\T^d\to\R^{d\times m_W}$ is the diffusion coefficient, and $W_t$ is a standard $m_W$-dimensional Brownian motion. Setting $\nu=\tfrac12\sigma\sigma^\top$ for the diffusion matrix, the law of $\theta_t$ has a density $p(t,\cdot)$ with respect to the normalized Lebesgue measure $(2\pi)^{-d}\,d\theta$ on $\T^d$, which solves the Fokker--Planck equation
\begin{equation}\label{eq:fp_exact}
  \partial_tp=-\nabla_\theta\cdot(bp)+\nabla^2_\theta:(\nu p),
  \qquad t\in[0,T],
\end{equation}
with initial density $p_0$ normalized by $(2\pi)^{-d}\int_{\T^d}p_0(\theta)\,d\theta=1$. Throughout the paper, all probability densities on $\T^d$ are normalized with respect to $(2\pi)^{-d}\,d\theta$. For a probability density $p$ on $\T^d$ and $n\in\Z^d$, its Fourier moments are
\begin{equation}\label{eq:moment_def}
  c_n=\frac{1}{(2\pi)^d}\int_{\T^d}e^{-in\cdot\theta}p(\theta)\,d\theta .
\end{equation}
Along \eqref{eq:sde_exact}, $c_n(t)=\E[e^{-in\cdot\theta_t}]$, so that $c_0(t)=1$ and the sequence $c(t)=(c_n(t))_{n\in\Z^d}$ is Hermitian.

We expand $b$ and $\nu$ in Fourier series using the convention
\[
  b(\theta)=\sum_{s\in\Z^d}b_se^{-is\cdot\theta},\qquad
  \nu(\theta)=\sum_{s\in\Z^d}\nu_se^{-is\cdot\theta},
\]
with $b_s\in\C^d$ and $\nu_s\in\C^{d\times d}$. Since $b$ and $\nu$ are real-valued and $\nu$ is symmetric, the coefficients satisfy $b_{-s}=\overline{b_s}$, $\nu_{-s}=\overline{\nu_s}$, and $\nu_s^\top=\nu_s$. Applying It\^o's formula to $e^{-in\cdot\theta_t}$ gives
\[
  \frac{d}{dt}c_n(t)
  =\E\Big[e^{-in\cdot\theta_t}\big(-i\,n\cdot b(\theta_t)
   -n^\top\nu(\theta_t)n\big)\Big].
\]
Substituting the Fourier expansions of $b$ and $\nu$ and interchanging expectation and summation---which is justified by dominated convergence whenever $\|b\|_{\ell^1}$ and $\|\nu\|_{\ell^1}$ are finite---yields the infinite linear moment hierarchy
\begin{equation}\label{eq:exact_moment_ode}
  \frac{d}{dt}c_n(t)
  =-i\sum_{s\in\Z^d}(n\cdot b_s)\,c_{n+s}(t)
   -\sum_{s\in\Z^d}(n^\top\nu_sn)\,c_{n+s}(t),
  \qquad n\in\Z^d .
\end{equation}

In \eqref{eq:exact_moment_ode}, each moment $c_n$ is coupled to every $c_{n+s}$ for which $b_s$ or $\nu_s$ is nonzero. A numerical scheme storing finitely many moments requires this coupling to have finite range. For integers $S_b,S_\sigma\ge 1$, we therefore replace $b$ and $\nu$ by their Fourier truncations
\begin{equation}\label{eq:bS_nuS_def}
  b_S(\theta)=\sum_{|s|_\infty\le S_b}b_se^{-is\cdot\theta},
  \qquad
  \nu_S(\theta)=\sum_{|s|_\infty\le S_\sigma}\nu_se^{-is\cdot\theta},
  \qquad S=\max\{S_b,S_\sigma\},
\end{equation}
and refer to $S$ as the bandwidth of the approximation; the subscript $S$ stands for the pair $(S_b,S_\sigma)$. Both $b_S$ and $\nu_S$ are real-valued, and $\nu_S$ is symmetric. Splitting $\nu_S=\nu_0+\nu_{S,\mathrm{osc}}$ into its mean $\nu_0=(2\pi)^{-d}\int_{\T^d}\nu\,d\theta$, which is unchanged by truncation, and its oscillatory part $\nu_{S,\mathrm{osc}}(\theta)=\sum_{0<|s|_\infty\le S_\sigma}\nu_se^{-is\cdot\theta}$, and writing $\lambda_0=\lambda_{\min}(\nu_0)$ and $\nu_{\mathrm{osc}}=\nu-\nu_0$, the bound $\|\nu_{S,\mathrm{osc}}(\theta)\|_{2\to2}\le\|\nu_{S,\mathrm{osc}}\|_{\ell^1}\le\|\nu_{\mathrm{osc}}\|_{\ell^1}$ gives
\begin{equation}\label{eq:nuS_ellip}
  \nu_S(\theta)\succeq\big(\lambda_0-\|\nu_{S,\mathrm{osc}}\|_{\ell^1}\big)\Id
  \succeq\big(\lambda_0-\|\nu_{\mathrm{osc}}\|_{\ell^1}\big)\Id,
  \qquad\theta\in\T^d,\ S_\sigma\ge0 .
\end{equation}
Whenever $\|\nu_{\mathrm{osc}}\|_{\ell^1}<\lambda_0$, every truncation $\nu_S$ is uniformly positive definite with the same ellipticity margin $\lambda_0-\|\nu_{\mathrm{osc}}\|_{\ell^1}>0$, independent of $S_\sigma$. Its symmetric square root $\sigma_S=\sqrt{2\nu_S}$ is then well defined, and the modified SDE
\begin{equation}\label{eq:sde_mod}
  d\theta^S_t=b_S(\theta^S_t)\,dt+\sigma_S(\theta^S_t)\,dW_t
\end{equation}
has coefficients of bandwidth $S$. Its density $p_S(t)$ solves the modified Fokker--Planck equation
\begin{equation}\label{eq:fp_mod}
  \partial_tp_S=-\nabla_\theta\cdot(b_Sp_S)+\nabla^2_\theta:(\nu_Sp_S),
  \qquad t\in[0,T],
\end{equation}
with the same initial density $p_0$, and its Fourier moments $c^S_n(t)$ satisfy the finite-range moment system
\begin{equation}\label{eq:mod_moment_ode}
  \frac{d}{dt}c^S_n(t)
  =-i\sum_{|s|_\infty\le S_b}(n\cdot b_s)\,c^S_{n+s}(t)
   -\sum_{|s|_\infty\le S_\sigma}(n^\top\nu_sn)\,c^S_{n+s}(t),
  \qquad n\in\Z^d .
\end{equation}
In both \eqref{eq:exact_moment_ode} and \eqref{eq:mod_moment_ode} the coefficients vanish at $n=0$, so $c_0(t)=c^S_0(t)=1$.

\subsection{The closure scheme}\label{subsec:schemes}

Fix a truncation level $N\in\N$ and let
\begin{equation}\label{eq:N_def}
  B_N=\{n\in\Z^d:|n|_\infty\le N\}
\end{equation}
be the index box of stored moments. For $n\in B_N$, the right-hand side of \eqref{eq:mod_moment_ode} depends on the stored moments together with the exterior moments indexed by the boundary shell
\begin{equation}\label{eq:shell_def}
  \Scal_{N,S}=\{m\in\Z^d: N<|m|_\infty\le N+S\}.
\end{equation}
To obtain a closed finite-dimensional evolution on $B_N$, a closure map supplies the shell moments from the stored ones. In practice, a closure is often defined by solving algebraic or variational equations whose data are the stored moments, such as linear systems with Toeplitz Gram matrices or maximum entropy problems, which are solvable only on a restricted set of arrays. A closure map is therefore a mapping
\[
  \Ecal=(\Ecal_m)_{m\in\Scal_{N,S}}:\ \mathcal D(\Ecal)\to\C^{\Scal_{N,S}}
\]
defined on a domain $\mathcal D(\Ecal)\subset\C^{B_N}$. For $M\in\N_0$, the multilevel Toeplitz matrix of order $M$ associated with a sequence $c$ is
\begin{equation}\label{eq:TM_def}
  \Tcal_M(c)=(c_{i-j})_{i,j\in\{0,\dots,M\}^d},
\end{equation}
which is a Hermitian matrix of size $(M+1)^d\times(M+1)^d$ whenever $c$ is Hermitian on $B_M$. A natural domain of admissibility is the set of Hermitian arrays satisfying $\Tcal_N(c)\succ0$; by Parseval's identity, $x^*\Tcal_N(c)x=(2\pi)^{-d}\int_{\T^d}|\sum_{j}x_je^{ij\cdot\theta}|^2p(\theta)\,d\theta$, so strict positive definiteness of $\Tcal_N(c)$ is a necessary condition for $c$ to be the moment array of a positive density on $\T^d$. For $c\in\mathcal D(\Ecal)$, we define the closure extension to $B_N\cup\Scal_{N,S}$ by
\begin{equation}\label{eq:Ext_def}
  (\Ext_Nc)_j=
  \begin{cases}
    c_j, & |j|_\infty\le N,\\
    \Ecal_j(c), & j\in\Scal_{N,S}.
  \end{cases}
\end{equation}

Let $h>0$ be a step size with $T=Kh$ for $K\in\N$, and set $t_k=kh$. Initialized at the exact initial moments
\begin{equation}\label{eq:mRPC_init}
  \hat c^{\,0}_n=c_n(0),\qquad n\in B_N,
\end{equation}
the explicit Euler closure scheme advances the stored moments by
\begin{equation}\label{eq:mRPC_scheme}
  \hat c^{\,k+1}_n
  =\hat c^{\,k}_n
   -h\sum_{|s|_\infty\le S_\sigma}(n^\top\nu_sn)\,(\Ext_N\hat c^{\,k})_{n+s}
   -ih\sum_{|s|_\infty\le S_b}(n\cdot b_s)\,(\Ext_N\hat c^{\,k})_{n+s},
  \qquad n\in B_N.
\end{equation}
The scheme is well defined up to step $K$ provided $\hat c^{\,k}\in\mathcal D(\Ecal)$ for every $0\le k<K$.

Two structural invariants follow immediately from \eqref{eq:mRPC_scheme}. First, because every coefficient vanishes at $n=0$, the zeroth moment is conserved, $\hat c^{\,k}_0=1$ for all $k$. Second, if $\Ecal$ maps Hermitian arrays to Hermitian shell extensions, then Hermitian symmetry is preserved at every step: when $\hat c^{\,k}$ is Hermitian on $B_N$, $\Ext_N\hat c^{\,k}$ is Hermitian on $B_N\cup\Scal_{N,S}$, and replacing $(n,s)$ by $(-n,-s)$ in \eqref{eq:mRPC_scheme} together with $b_{-s}=\overline{b_s}$ and $\nu_{-s}=\overline{\nu_s}$ gives $\hat c^{\,k+1}_{-n}=\overline{\hat c^{\,k+1}_n}$; since $\hat c^{\,0}$ is Hermitian, all iterates remain Hermitian.

The discrete system \eqref{eq:mRPC_scheme} is completely specified once the closure map $\Ecal$ is chosen. In the next section we construct the concrete $\T^d$-$\mRPC$ closure, and in Sections~\ref{sec:main}--\ref{Conver} we establish general conditions on $\Ecal$ under which \eqref{eq:mRPC_scheme} is provably stable, positivity-preserving, and convergent.

\section{The mRPC closure}
\label{sec:mrpc}

We now introduce the $\T^d$-$\mRPC$ closure, adapting the moment-based recursive polynomial chaos construction of \cite{arXiv:2605.03853} to the periodic Fourier setting. Assume $N\ge S$. The stored moments $\{c_n\}_{n\in B_N}$ define a weighted inner product on trigonometric polynomials of coordinate degree at most $\lfloor N/2\rfloor$. Each shell moment $c_m$, $m\in\Scal_{N,S}$, is evaluated by splitting $m$ into two halves of roughly equal size, orthogonally projecting the two associated Fourier modes onto a subspace with frequencies contained in $B_N$, and computing the inner product of the two projections.

Specifically, set $L := N - S \geq 0$. For each exterior index $m \in \Scal_{N,S}$, we split $m$ componentwisely by setting
\begin{equation}\label{eq:m_split}
    m^{(1)}_\alpha := \sign(m_\alpha)\Big\lceil \frac{|m_\alpha|}{2} \Big\rceil, \quad
    m^{(2)}_\alpha := \sign(m_\alpha)\Big\lfloor \frac{|m_\alpha|}{2} \Big\rfloor, \quad
    r_m := N - |m^{(1)}|_\infty
\end{equation}
for $\alpha \in \{1, \dots, d\}$. Then $m = m^{(1)} + m^{(2)}$, $|m^{(2)}|_\infty \le |m^{(1)}|_\infty = \lceil |m|_\infty / 2 \rceil$, and since $N < |m|_\infty \le N + S$, the parameters satisfy
\begin{equation}\label{eq:rm_bounds}
    r_m \ge \Big\lfloor \frac{L}{2} \Big\rfloor, \qquad
    2 r_m \le N, \qquad
    |m^{(1)}|_\infty - r_m = 2|m^{(1)}|_\infty - N \ge 1, \qquad
    |m|_\infty - |m^{(1)}|_\infty - r_m = |m|_\infty - N \ge 1.
\end{equation}

Write $z^j(\theta):=e^{ij\cdot\theta}$ for $j\in\Z^d$. A Hermitian array $c$
defines a sesquilinear form on trigonometric polynomials by
\begin{equation}\label{eq:sesquilinear_def}
    \langle z^i, z^j \rangle_c := c_{i-j},
\end{equation}
conjugate linear in the first argument. When $c$ consists of the moments
of a density $p$, this is the weighted inner product
$(2\pi)^{-d}\int_{\T^d}\overline{f}\,g\,p\,d\theta$. Each exterior
moment can be written as
\[
    c_m = \langle z^m, 1 \rangle_c = \big\langle z^{m^{(1)}}, z^{-m^{(2)}} \big\rangle_c.
\]
In particular, when only the stored interior moments $(c_n)_{n \in B_N}$ are available, the form $\langle z^i, z^j \rangle_c= c_{i-j}$ in \eqref{eq:sesquilinear_def} can be evaluated directly whenever $|i - j|_\infty \le N$. For each exterior index $m \in \Scal_{N,S}$, where $|m^{(1)} - (-m^{(2)})|_\infty = |m|_\infty > N$, we therefore introduce the local projection subspace
\begin{equation}\label{eq:Vm_def}
    \Vcal_m := \Span\big\{ z^j : j \in I_m \big\}, \qquad
    I_m := \big\{ j \in \Z^d : |j|_\infty \le r_m \big\} = [-r_m, r_m]^d \cap \Z^d.
\end{equation}
By \eqref{eq:rm_bounds}, for all $i, j \in I_m$, the frequency differences involved in projecting $z^{m^{(1)}}$ and $z^{-m^{(2)}}$ onto $\Vcal_m$ all lie within the stored box $B_N$:
\[
    |i - j|_\infty \le 2r_m \le N, \qquad
    |j - m^{(1)}|_\infty \le r_m + |m^{(1)}|_\infty = N, \qquad
    |j + m^{(2)}|_\infty \le r_m + |m^{(2)}|_\infty \le N.
\]
When $\Tcal_N(c)\succ0$, the Hermitian form $\langle\cdot,\cdot\rangle_c$
in \eqref{eq:sesquilinear_def} is an inner product on $\Vcal_m$ and on
the two spaces $\Vcal_m+\Span\{z^{m^{(1)}}\}$ and
$\Vcal_m+\Span\{z^{-m^{(2)}}\}$, because their Gram matrices are
principal submatrices of $\Tcal_N(c)$. It therefore defines an orthogonal
projection $\Pi^c_m$ onto $\Vcal_m$, characterized for
$f\in\{z^{m^{(1)}},z^{-m^{(2)}}\}$ by
\begin{equation}\label{eq:Pim_orth}
    \Pi_m^c f \in \Vcal_m, \qquad \big\langle z^j, \, \Pi_m^c f \big\rangle_c = \langle z^j, f \rangle_c, \quad \forall\, j \in I_m,
\end{equation}
which depends solely on the stored interior moments $(c_n)_{n \in B_N}$. The $\T^d$-$\mRPC$ closure then defines the reconstructed moment $\Ecal_m(c)$ as the inner product of the two projections:
\begin{equation}\label{eq:Em_proj_inner}
    \Ecal_m(c) := \big\langle \Pi_m^c z^{m^{(1)}}, \, \Pi_m^c z^{-m^{(2)}} \big\rangle_c.
\end{equation}

    We define the local Gram matrix and right-hand side vectors by
    \begin{align}
        G_m(c) &:= (c_{i-j})_{i,j \in I_m}, \label{eq:Gm_def} \\
        g_{1,m}(c) &:= (c_{j - m^{(1)}})_{j \in I_m}, \label{eq:g1m_def} \\
        g_{2,m}(c) &:= (c_{j+m^{(2)}})_{j \in I_m}. \label{eq:g2m_def}
    \end{align}
    $G_m(c)$, $g_{1,m}(c)$, and $g_{2,m}(c)$ depend solely on the stored moments $\{c_n\}_{|n|_\infty \le N}$. By a multi-index shift $j' = j + r_m \mathbf{1}_d$, $i' = i + r_m \mathbf{1}_d \in \{0, \dots, 2r_m\}^d $, the Gram matrix $G_m(c) = (c_{i-j})_{i,j \in I_m}$ is algebraically identical to the multilevel Toeplitz matrix $\Tcal_{2r_m}(c) = (c_{i'-j'})_{i',j' \in \{0, \dots, 2r_m\}^d }$, which is a principal submatrix of $\Tcal_N(c)$ since $2r_m \le N$. The next proposition identifies the closure with the projection described above and records its symmetry.
    \begin{Prop}\label{lem:closure_proj}
    Let $c$ be Hermitian with $\Tcal_N(c)\succ0$, and let $\Pi^c_m$ be the
orthogonal projection onto $\Vcal_m$ in \eqref{eq:Pim_orth}. Then
    \begin{equation}\label{eq:Em_quad}
      \Ecal_m(c)=\big\langle\Pi^c_{m}z^{m^{(1)}},\Pi^c_{m}z^{-m^{(2)}}\big\rangle_c = g_{1,m}(c)^* G_m(c)^{-1} g_{2,m}(c).
    \end{equation}
    Moreover, $\Ecal_{-m}(c)=\overline{\Ecal_m(c)}$ for all $m\in\Scal_{N,S}$.
    \end{Prop}
    \begin{proof}
        Write
        \begin{equation}\label{eq:proj_exp}
            \Pi_{m}^c z^{m^{(1)}} = \sum_{j \in I_m} a_j z^j, \qquad
            \Pi_{m}^c z^{-m^{(2)}} = \sum_{j \in I_m} d_j z^j.
        \end{equation}
        The two sets of normal equations are $G_m(c) a = g_{1,m}(c)$ and $G_m(c) d = g_{2,m}(c)$. Consequently,
        \[
        \big\langle \Pi_{m}^c z^{m^{(1)}}, \, \Pi_{m}^c z^{-m^{(2)}} \big\rangle_c = a^* G_m(c) d = g_{1,m}(c)^* G_m(c)^{-1} g_{2,m}(c).
        \]
        Furthermore, let $(Ju)_j := u_{-j}$ be the reflection involution on $\C^{I_m}$. Since $(-m)^{(1)} = -m^{(1)}$ and $(-m)^{(2)} = -m^{(2)}$, Hermitian symmetry $c_{-n} = \overline{c_n}$ gives $g_{1,-m}(c) = J \overline{g_{1,m}(c)}$, $g_{2,-m}(c) = J \overline{g_{2,m}(c)}$, and $J G_{-m}(c) J = \overline{G_m(c)}$, which yields $\Ecal_{-m}(c) = \overline{\Ecal_m(c)}$.
    \end{proof}
    By Proposition~\ref{lem:closure_proj}, the projections in \eqref{eq:Pim_orth} exist whenever $\Tcal_N(c)\succ0$, and their inner product has the explicit form \eqref{eq:Em_quad}. Accordingly, we define the $\T^d$-$\mRPC$ closure map on the domain
\begin{equation}\label{eq:mRPC_domain_def}
    \mathcal{D}(\Ecal) := \big\{ \tilde{c} \in \C^{B_N}\ \text{Hermitian} : \Tcal_N(\tilde c)\succ0 \big\}
\end{equation}
    by
    \begin{equation}\label{eq:mRPC_closure_def}
        \Ecal_m(\tilde{c}) := \big\langle\Pi^{\tilde{c}}_{m}z^{m^{(1)}},\Pi^{\tilde{c}}_{m}z^{-m^{(2)}}\big\rangle_{\tilde{c}} = g_{1,m}(\tilde{c})^* G_m(\tilde{c})^{-1} g_{2,m}(\tilde{c}), \qquad m \in \Scal_{N,S}.
    \end{equation}

We can now combine the $\T^d$-$\mRPC$ moment closure method with the numerical moment dynamics \eqref{eq:mRPC_scheme}. Given the initial density $p_0$, its moments $c_n(0)$ are computed from \eqref{eq:moment_def}; the stored moments are then advanced by 
\begin{algorithm}[H]
\caption{The mRPC scheme}\label{alg:mrpc}
\begin{algorithmic}[1]
\REQUIRE Fourier coefficients $b_s$ ($|s|_\infty\le S_b$) and $\nu_s$ ($|s|_\infty\le S_\sigma$); truncation level $N\ge\max\{S_b,S_\sigma\}$; step size $h$ with $T=Kh$; initial moments $c_n(0)$, $n\in B_N$
\STATE $\hat c^{\,0}_n\gets c_n(0)$ for $n\in B_N$
\FOR{$k=0,\dots,K-1$}
  \STATE $(\Ext_N\hat c^{\,k})_n\gets\hat c^{\,k}_n$ for $n\in B_N$
  \FOR{$m\in\Scal_{N,S}$}
    \STATE $(\Ext_N\hat c^{\,k})_m\gets\Ecal_m(\hat c^{\,k})$ by \eqref{eq:mRPC_closure_def}
  \ENDFOR
  \FOR{$n\in B_N$}
    \STATE $\hat c^{\,k+1}_n\gets\hat c^{\,k}_n
       -h\sum_{|s|_\infty\le S_\sigma}(n^\top\nu_sn)\,(\Ext_N\hat c^{\,k})_{n+s}
       -ih\sum_{|s|_\infty\le S_b}(n\cdot b_s)\,(\Ext_N\hat c^{\,k})_{n+s}$
  \ENDFOR
\ENDFOR
\ENSURE $(\hat c^{\,k}_n)_{n\in B_N}$, $k=0,\dots,K$
\end{algorithmic}
\end{algorithm}

\begin{remark}\label{rem:cmv} For $d=1$ the window is $I_m=\{-r_m,\dots,r_m\}$, and $\Vcal_m$ is spanned by the first $2r_m+1$ elements of the CMV basis of $L^2(\T,p\,d\theta/2\pi)$, which orthonormalizes $1,z,z^{-1},z^2,z^{-2},\dots$ in this order. In an orthonormal basis a projection is a partial expansion, so \eqref{eq:Em_quad} reduces to a finite sum of products of expansion coefficients, and the CMV basis is expressed explicitly through the orthonormal polynomials on the unit circle associated with $p\,d\theta/2\pi$ and their reversed polynomials \cite{zbMATH01880062,zbMATH02134205}. The expression $g_{1,m}^*G_m^{-1}g_{2,m}$ is the same quantity written without choosing a basis, and since the CMV ordering has no canonical analogue on $\T^d$, we use this expression in every dimension. 
\end{remark}

\begin{remark}\label{rem:bandwidth}
The condition $S\le N$ ensures that both halves $m^{(1)}$ and $m^{(2)}$ of every shell index lie in $B_N$. If $b$ or $\nu$ has a larger bandwidth, we truncate both at $S_b,S_\sigma = \lfloor\xi N\rfloor$ for a fixed $\xi\in(0,1]$. By Theorem~\ref{thm:main}, this truncation contributes a term of order $(\xi N)^{-q}$to the error, which is of the same order as the error $N^{-q}$ caused by the closure. More generally, because \eqref{eq:mRPC_closure_def} only requires the index differences in \eqref{eq:Gm_def}--\eqref{eq:g2m_def} to belong to the stored index set, the construction extends naturally beyond the isotropic box $B_N$ to anisotropic and sparse index sets; see Section~\ref{subsec:sparse_mrpc}.
\end{remark}

\begin{remark}\label{rem:cost}
The Gram matrix $G_m(c)$ depends on $m$ only through $r_m=N-\lceil|m|_\infty/2\rceil$, which takes at most $\lceil S/2\rceil+1$ distinct values on $\Scal_{N,S}$. One step of the scheme therefore requires at most $\lceil S/2\rceil+1$ Cholesky factorizations of multilevel Toeplitz matrices of size at most $(N+1)^d$, followed by triangular solves for the vectors $g_{1,m}(c)$ and $g_{2,m}(c)$; no quadrature and no iteration are involved.
\end{remark}

% \begin{remark}
%due to we have it in intro
% The projection procedure employed in the present formulation on
% $\T^d$ differs from that of the original $\mRPC$ method on $\R^d$
% \cite{arXiv:2605.03853}. Nevertheless, both methods share the same underlying principle of constructing orthogonal polynomials from
% the stored moments and computing higher-order moments through orthogonal projection. We therefore retain the name $\mRPC$ for the present method.
% \end{remark}

\section{Assumptions and Main Results}\label{sec:main}

This section states the convergence and positivity-preservation results for the scheme \eqref{eq:mRPC_scheme} with any closure map $\Ecal$ satisfying Assumption~\ref{asm:closure}. Theorem~\ref{thm:main} provides an explicit $\ell^1$ error estimate and a uniform Toeplitz coercivity bound for the stored moments; Theorem~\ref{thm:prob_measure} shows that the closure-extended moment array is that of a strictly positive probability density on $\T^d$; and Corollary~\ref{coro:W1} gives the corresponding error estimates in the $L^\infty$ norm and the $1$-Wasserstein metric. Assumption~\ref{asm:closure} is verified for the zero, Shannon, and Burg closures in Section~\ref{subsec:examples} and for $\T^d$-$\mRPC$ in Section~\ref{sec:mrpc_analysis}, which also establishes the further properties of $\T^d$-$\mRPC$: Verblunsky error bounds and Bernstein--Szeg\H{o} exactness, long-time behavior, the local maximum-determinant characterization, and the extension to sparse index sets.

Throughout this section, let $T \in (0, \infty)$ be a fixed terminal time and $q \ge 4$ be a fixed integer. We set the regularity index
$
  r=q+d .
$
If a density $p$ belongs to $C^{r+1}(\T^d)$, then $r+1$ integrations by parts in \eqref{eq:moment_def} give $|c_n|\lesssim(1+|n|_\infty)^{-(q+d+1)}$; the dimensional shift by $d$  ensures that summing over $\Z^d$ places the moment sequence in $\ell^1_q(\Z^d)$. 

For $0<a\le A<\infty$ and $M>0$, we denote by
    \begin{equation}\label{eq:reg_moment_set}
        \mathcal{M}(a, A, M) := \Big\{ c = (c_n)_{n \in \Z^d} : c_n = \frac{1}{(2\pi)^d}\int_{\T^d} e^{-in\cdot\theta} p(\theta)\,d\theta,\; p \in C^{r+1}(\T^d),\; a \le p \le A,\; \|p\|_{C^{r+1}} \le M \Big\}.
    \end{equation}
the moment sequences of regular densities bounded away from zero. Elements of $\mathcal M(a,A,M)$ are called regular moment sequences.

We now formulate the main assumptions on the Fokker--Planck dynamics and numerical parameters.

\begin{Asm}\label{asm:drift}
The drift satisfies $b\in C^{r+1}(\T^d;\R^d)$.
\end{Asm}

\begin{Asm}\label{asm:diff}
The diffusion matrix satisfies
$\nu=\tfrac12\sigma\sigma^\top\in C^{r+2}(\T^d;\R^{d\times d})$,
and its oscillatory part is dominated by its mean,
\begin{equation}\label{eq:cont_osc_small}
  \|\nu_{\mathrm{osc}}\|_{\ell^1}=\sum_{s\ne0}\|\nu_s\|_{2\to2}<\lambda_0
  =\lambda_{\min}(\nu_0).
\end{equation}
\end{Asm}

\begin{Asm}\label{asm:init}
The initial law has a density $p_0\in C^{r+2}(\T^d)$ with
\begin{equation}\label{eq:asm_init}
  0<p_*\le p_0(\theta)\le p^*<\infty ,
  \qquad
  \frac{1}{(2\pi)^d}\int_{\T^d}p_0(\theta)\,d\theta=1 .
\end{equation}
\end{Asm}

\begin{Asm}\label{asm:cfl}
There is $\vartheta\in(0,1)$ such that
\begin{equation}\label{eq:asm_cfl}
  h\max_{n\in B_N}n^\top\nu_0n\le\vartheta .
\end{equation}
\end{Asm}

Assumption~\ref{asm:drift} and \ref{asm:diff} concern the regularity of drift and the diffusion matrix. Condition \eqref{eq:cont_osc_small} is a small-oscillation condition on the
diffusion matrix. It requires that the fluctuation of $\nu$ around its
mean, measured in $\ell^1$ of the Fourier coefficients, be smaller than
the smallest eigenvalue of the mean. Since
$\|\nu_{\mathrm{osc}}(\theta)\|_{2\to2}\le\|\nu_{\mathrm{osc}}\|_{\ell^1}$
for every $\theta$, it implies the uniform ellipticity
\begin{equation}\label{eq:unif_ellip}
  \nu(\theta)\succeq\underline\lambda\,\Id,
  \quad \text{with} \quad
  \underline\lambda:=\lambda_0-\|\nu_{\mathrm{osc}}\|_{\ell^1}>0,
\end{equation}
and by \eqref{eq:nuS_ellip} every truncation $\nu_S$ satisfies the same
bound, whatever the bandwidth $S$. In particular the modified
dynamics \eqref{eq:sde_mod} is well defined for every $S$. We write
\begin{equation}\label{eq:theta0_def}
  \theta_0:=\frac{\|\nu_{\mathrm{osc}}\|_{\ell^1}}{\lambda_0}<1 ,
\end{equation}
so that $\|\nu_{S,\mathrm{osc}}\|_{\ell^1}\le\theta_0\lambda_0$ for every
$S_\sigma$. 

Assumption~\ref{asm:init} implies that the initial moment sequence $c(0)$ belongs to the regular class $\mathcal{M}(p_*, p^*, \|p_0\|_{C^{r+1}})$. In particular, the strict pointwise lower and upper bounds $0 < p_* \le p_0 \le p^*$ directly induce uniform coercivity and spectral bounds on the associated multilevel Toeplitz matrices:
\begin{equation}\label{eq:init_toeplitz_bounds}
    p_* \Id \preceq \Tcal_N(c(0)) \preceq p^* \Id, \qquad \forall\, N \in \N,
\end{equation}
ensuring that the initial moment array is strictly positive and well-conditioned, independent of the truncation size $N$. Assumption~\ref{asm:cfl} is the stability condition of the explicit Euler step \eqref{eq:mRPC_scheme} for the diagonal part of the diffusion. It restricts $h$ to be of order $N^{-2}$.

The numerical moment scheme of Section~\ref{subsec:schemes} is fully specified once the closure operator $\Ecal$ is determined. In practice, the discrete evolution remains well-defined at each time step only as long as the updated moment array belongs to the domain of admissibility $\mathcal{D}(\Ecal)$, and it preserves the reality of the underlying distribution only if $\Ecal$ respects Hermitian symmetry. The following assumption formalizes these admissibility and structural constraints, while additionally imposing a quantitative consistency condition on regular moment sequences.

\begin{Asm}\label{asm:closure}
For all $0<a\le A<\infty$ and $M>0$ there exist $\delta_*>0$ and $C_{\mathrm{con}},C_{\mathrm{sh}} \geq 0$, depending only on $a,A,M,d$, such that the following hold for every pair $(N,S)$ for which the closure is defined. \begin{enumerate}[(i)]
\item If $\tilde c\in\mathcal D(\Ecal)$ is Hermitian on $B_N$, then $\Ecal_{-m}(\tilde c)=\overline{\Ecal_m(\tilde c)}$ for all $m\in\Scal_{N,S}$.
\item There is a non-negative sequence $\phi=(\phi_m)_{m\in\Scal_{N,S}}$, depending only on $a,A,M,d$,  such that for every $c\in\mathcal M(a,A,M)$
\begin{equation}\label{eq:asm_static_decay}
  |\Ecal_m(c)|\le\phi_m\quad\text{for all }m\in\Scal_{N,S},
  \qquad
  \sum_{m\in\Scal_{N,S}}\phi_m\le C_{\mathrm{con}}N^{-q}.
\end{equation}
\item  For every non-negative $w=(w_n)_{n\in B_N}$ with $\|w\|_{1,N}<\delta_*$ there exists a non-negative sequence $\psi(w)=(\psi_m(w))_{m\in\Scal_{N,S}}$, depending only on $a,A,M,d$ and $w$, such that for every $c\in\mathcal M(a,A,M)$ and every Hermitian array $\tilde c\in\C^{B_N}$ with $|\tilde c_n-c_n|\le w_n$ on $B_N$, one has $c|_{B_N}, \tilde c\in\mathcal D(\Ecal)$ and
\begin{equation}\label{eq:asm_static_lip}
  |\Ecal_m(\tilde c)-\Ecal_m(c)|\le\psi_m(w)
  \quad\text{for all }m\in\Scal_{N,S},
  \qquad
  \sum_{m\in\Scal_{N,S}}\psi_m(w)\le C_{\mathrm{sh}}\|w\|_{1,N}.
\end{equation}

\end{enumerate}
\end{Asm}

% \begin{Ex}[Zero closure]\label{ex:zero}
% Let $\Ecal_m(c)=0$ for all $m\in\Scal_{N,S}$ and all $c\in\C^{B_N}$, so
% that $\mathcal D(\Ecal)=\C^{B_N}$ and $\Ext_Nc$ is $c$ extended by zero.
% Assumption~\ref{asm:closure} holds with $\phi=0$, $\psi(w)=0$,
% $\delta_*=\infty$ and $C_{\mathrm{con}}=C_{\mathrm{sh}}=0$. With $S=\infty$
% the resulting scheme is the explicit Euler discretization of the moment
% system \eqref{eq:exact_moment_ode} truncated to $B_N$.
% \end{Ex}

Under Assumptions~\ref{asm:drift}--\ref{asm:init}, for every pair $(S_b,S_\sigma)$, the Fokker--Planck equations \eqref{eq:fp_exact} and \eqref{eq:fp_mod} have classical solutions that are bounded above and below by constants $\overline p$ and $\underline p>0$ and whose $C^{r+1}$ norms are bounded by a constant $M$, all three depending only on $d,b,\sigma,p_0$ and not on $S$ or $T$; See Lemma~\ref{lem:pos_smooth_density}. The closure map is therefore required to satisfy Assumption~\ref{asm:closure} on the class $\mathcal M(\underline p,\overline p,M)$, and $C_{\mathrm{con}}$,
$C_{\mathrm{sh}}$ and $\delta_*$ below denote the constants of Assumption~\ref{asm:closure} for these parameters.

\begin{Thm}\label{thm:main}
Let Assumptions~\ref{asm:drift}--\ref{asm:cfl} hold, let the moment closure map $\Ecal$ satisfy
Assumption~\ref{asm:closure}, and suppose further that
\begin{equation}\label{eq:theta0_cond}
 (1+C_{\mathrm{sh}}) \theta_0<1 .
\end{equation}
Then there exist $N_0\in\N$, $h_0>0$ and $C_T,C_T^0>0$, depending on
$T,d,b,\sigma,p_0,\vartheta$ and on $C_{\mathrm{con}},C_{\mathrm{sh}},\delta_*$,
such that for every pair $(N,S)$ for which the closure is defined with
$N\ge N_0$, and for $0<h\le h_0$,
$T/h\in\N$, the scheme \eqref{eq:mRPC_scheme} is well defined up to time
$T$ and
\begin{equation}\label{eq:main_err_bound}
  \sum_{n\in B_N}\max_{0\le k\le T/h}\big|\hat c^{\,k}_n-c_n(t_k)\big|
  \le C_T\big(N^{-q}+h\big)+C_T^0\big(S_b^{-q}+S_\sigma^{-q}\big).
\end{equation}
Moreover,
\begin{equation}\label{eq:main_toeplitz_coercive}
  \tfrac12\underline p\,\Id\preceq\Tcal_N(\hat c^{\,k})
  \preceq\big(\overline p+\tfrac12\underline p\big)\Id,
  \qquad 0\le k\le T/h .
\end{equation}
\end{Thm}

Theorem~\ref{thm:main} concerns the stored moments. The extended array $\Ext_N\hat c^{\,k}$ contains in addition the closure values on the shell. The next theorem shows that this array is the moment array of a positive density.

\begin{Thm}\label{thm:prob_measure}
Under the hypotheses of Theorem~\ref{thm:main} there exist $N_1\ge N_0$
and $h_1\le h_0$, independent of $S$, such that for $N\ge N_1$,
$h\le h_1$ and every $0\le k\le T/h$ the extended array
$\Ext_N\hat c^{\,k}$ consists of the Fourier moments of index
$m\in B_N\cup\Scal_{N,S}$ of a continuous probability density
$\tilde p^{\,k}$ on $\T^d$ with $\tilde p^{\,k}\ge\tfrac12\underline p$.
In particular,
\begin{equation}\label{eq:ext_toeplitz_coercive}
  \Tcal_{M}(\Ext_N\hat c^{\,k})\succeq\tfrac12\underline p\,\Id
  \qquad\text{for every } M\le N+S .
\end{equation}
\end{Thm}

Since the extended moment array has a corresponding density, the numerical solution can be compared with the exact density as a function and as a measure. We have the following corollary.

\begin{Coro}\label{coro:W1}
Under the hypotheses of Theorem~\ref{thm:prob_measure}, for $N \ge N_1$ and $h \le h_1$, let $\tilde\mu^k$
and $\mu(t_k)$ be the probability measures on $\T^d$ with densities
$\tilde p^{\,k}$ and $p(t_k)$. Then
\begin{equation}\label{eq:Linf_err}
  \max_{0\le k\le T/h}\big\|\tilde p^{\,k}-p(t_k)\big\|_{L^\infty(\T^d)}
  \le C_T\big(N^{-q}+h\big)+C_T^0\big(S_b^{-q}+S_\sigma^{-q}\big),
\end{equation}
and the same bound holds for $\max_{k}W_1(\tilde\mu^k,\mu(t_k))$, with
constants of the same dependence as in Theorem~\ref{thm:main}.
\end{Coro}

\begin{remark}\label{rem:scope}
Condition \eqref{eq:theta0_cond} couples the oscillation of the diffusion to the stability constant of the closure. For the zero closure, $C_{\mathrm{sh}}=0$ and \eqref{eq:theta0_cond} reduces to Assumption~\ref{asm:diff}. For the other closures considered here, the constants obtained in the proofs are large, so that \eqref{eq:theta0_cond} is a genuine smallness condition on $\theta_0$; it always holds for constant diffusion matrices, $\theta_0=0$. The experiments of Section~\ref{sec:numerics} show that $\mRPC$ remains accurate well beyond this regime, and also that some smallness condition cannot be dropped (Figure~\ref{fig:num_fejer_growth}).
\end{remark}

\begin{remark}\label{rem:time_dep} \textup{(i)} For simplicity For simplicity of presentation, the coefficients $b$ and $\sigma$ are taken independent of time. The results of this section extend to time-dependent coefficients $b(t,\theta)$ and $\sigma(t,\theta)$. In this case, $b_s$ and $\nu_s$ in \eqref{eq:mRPC_scheme} are replaced by $b_s(t_k)$ and $\nu_s(t_k)$. Assumptions~\ref{asm:drift}, \ref{asm:diff} and~\ref{asm:cfl} are required to hold uniformly in $t\in[0,T]$, where \eqref{eq:cont_osc_small} now reads $\sum_{s\ne0}\sup_t\|\nu_s(t)\|_{2\to2}<\inf_t\lambda_{\min}(\nu_0(t))$. We also need to further assume that $\partial_tb$ and $\partial_t\nu$ are bounded in $C^{r+1}(\T^d)$ and $C^{r+2}(\T^d)$. The main change in the proof is in Lemma~\ref{lem:pos_smooth_density}, while the remaining arguments follow the same lines as in Section~\ref{Conver}.

\textup{(ii)} Under the CFL scaling $h \sim N^{-2}$ of Assumption~\ref{asm:cfl}, the $O(h)$ time error in Theorem~\ref{thm:main} dominates the $O(N^{-q})$ closure error whenever $q \ge 4$. Temporal accuracy can be raised by Richardson extrapolation \cite{zbMATH05688205, zbMATH03220026}, combining runs of \eqref{eq:mRPC_scheme} with step sizes $h/2^i$, $i=0,\dots,p$, at fixed $N$ and $S$; since the base step remains explicit Euler, condition \eqref{eq:theta0_cond} need not be strengthened. With $q\ge2(p+2)$ and $N$-uniform bounds on the derivatives of $\Ecal$, which follow for $\T^d$-$\mRPC$ from the domination argument of Proposition~\ref{prop:stable_error} on a complex $\ell^1$-neighborhood and Cauchy estimates, the time error is expected to reduce to $O(h^{p+1})$ with the spatial error unchanged. Applying the same extrapolation to IMEX or exponential Euler base schemes would further remove the CFL restriction of Assumption~\ref{asm:cfl}.
\end{remark}

The general convergence theory of Theorems~\ref{thm:main}--\ref{thm:prob_measure} and Corollary~\ref{coro:W1} applies to several standard closures, including the zero, Shannon, and Burg closures analyzed in Section~\ref{subsec:examples}. For the $\T^d$-$\mRPC$ closure \eqref{eq:mRPC_closure_def} with $N \ge S$, Section~\ref{sec:mrpc_analysis} verifies Assumption~\ref{asm:closure} without a priori stability assumptions: Lemma~\ref{lem:commutator_decay} establishes uniform off-diagonal decay of $G_m(c)^{-1}$ via iterated commutators, and Propositions~\ref{prop:closure_error} and~\ref{prop:stable_error} deduce the static decay and local Lipschitz bounds, ensuring that the same convergence and positivity guarantees hold for Algorithm~\ref{alg:mrpc}. In one dimension, Theorem~\ref{thm:verblunsky} bounds the $\T$-$\mRPC$ closure error by the Verblunsky coefficients of the law near the truncation level; Proposition~\ref{prop:bs_exactness} then yields exactness on rational Bernstein--Szeg\H{o} densities $p(\theta) = \sigma_0^2 / |\Phi_\ell(e^{i\theta})|^2$ of degree $\ell \le 2\lfloor(N-S)/2\rfloor + 1$, and Corollary~\ref{coro:bs_tensor} shows that both properties extend to $d$-dimensional tensor products. Section~\ref{subsec:longtime} further shows, as established in Proposition~\ref{prop:bs_sde}, that admissible SDEs on $\T$ with Bernstein--Szeg\H{o} invariant densities are dense up to a near-identity time change; it also proves exponential convergence to equilibria on which the closure is exact in Propositions~\ref{prop:fixed_points} and~\ref{prop:exp_conv}, and bounds the stationary bias near general equilibria in Proposition~\ref{prop:stat_bias}.

In arbitrary dimension, the remaining results of Section~\ref{sec:mrpc_analysis} establish a combination of properties of $\T^d$-$\mRPC$. First, Proposition~\ref{prop:schur_center} characterizes each $\Ecal_m(c)$ as the center of the positivity disk of the augmented local Gram matrix $M_m(x)$ in \eqref{eq:local_gram_aug} and the unique maximizer of $\log\det M_m(x)$; in this sense, it rests on a maximum-determinant completion principle, applied index by index by $\mRPC$. Unlike the zero closure, which can violate local positivity, and unlike the Shannon and Burg closures, which enforce positivity implicitly via iterative nonlinear solves, $\T^d$-$\mRPC$ preserves local positivity purely through explicit, non-iterative matrix operations. Second, by reconstructing shell moments without imposing a prescribed global density form, $\T^d$-$\mRPC$ avoids multidimensional existence obstructions of the Burg closure: near any $c \in \Mcal(a, A, M)$, Proposition~\ref{prop:mrpc_burg_comparison} shows that for $d \ge 3$ arrays within $\ell^\infty(B_N)$-distance $O(|B_N|^{-1})$ can leave the Burg closure undefined while the full $\mRPC$ extension admits a strictly positive trigonometric polynomial density. Finally, whereas the Shannon and Burg closures still require spatial quadrature over $\T^d$ even on sparse frequency sets, \eqref{eq:mRPC_closure_def} operates purely algebraically on stored moments without any spatial grid; Proposition~\ref{prop:sparse_mrpc} accordingly extends the scheme and its positivity-preserving convergence to general symmetric index sets $\Lambda \supset \Sigma$ satisfying \eqref{eq:sparse_win}, achieving $\ell^1(\Lambda)$, $L^\infty(\T^d)$, and $W_1$ error bounds of order $O((\min_\alpha N_\alpha)^{-q} + h + S_b^{-q} + S_\sigma^{-q})$ on anisotropic boxes and $O((N+1)^{-q} + h + S_b^{-q} + S_\sigma^{-q})$ on hyperbolic crosses under mixed smoothness.

   \section{Convergence of General Moment Closure Schemes}
   \label{Conver}

In this section, we establish Theorem~\ref{thm:main}, Theorem~\ref{thm:prob_measure}, and Corollary~\ref{coro:W1} under the general framework of Section~\ref{sec:main}. Throughout this section Assumptions~\ref{asm:drift} to \ref{asm:cfl} are in force, the closure map $\Ecal$ satisfies Assumption~\ref{asm:closure}, and the bandwidths $S_b,S_\sigma\ge1$ are arbitrary. By \eqref{eq:nuS_ellip} and \eqref{eq:unif_ellip}, every truncated diffusion tensor $\nu_S$ is uniformly elliptic with constant $\underline\lambda$, and by \eqref{eq:theta0_def}, $\|\nu_{S,\mathrm{osc}}\|_{\ell^1}/\lambda_0\le\theta_0<1$, ensuring that the modified equations \eqref{eq:fp_mod} and \eqref{eq:sde_mod} are well-defined. To prove the main error bound \eqref{eq:main_err_bound}, we compare the three moment arrays defined in \eqref{eq:sde_exact}, \eqref{eq:sde_mod}, \eqref{eq:mRPC_scheme} as
\begin{equation}\label{eq:mom_diff}
    c_n(t_k) - \hat c^{\,k}_n
  =\big(c_n(t_k) - c^S_n(t_k)\big) + \big(c^S_n(t_k) - \hat c^{\,k}_n\big).
\end{equation}
The first difference is the coefficient truncation error, estimated in Section~\ref{subsec:poly_approx}. The second is the discretization and closure error relative to the modified dynamics \eqref{eq:sde_mod}; it is driven by the local truncation error of the Euler step (Section~\ref{subsec:time_disc}) and by the closure error on the shell, and it is propagated by an error recursion in which the diagonal diffusion term provides the damping (Section~\ref{subsec:error_prop}). All estimates rest on bounds for $p$ and $p_S$ that are uniform in $S$, established first in Section~\ref{subsec:uniform}.

\subsection{Uniform properties of the modified dynamics}\label{subsec:uniform}

    We first establish the weighted $\ell^1$ bounds and Fourier truncation estimates for the coefficients $b_S$ and $\nu_S$. Here and in what follows, we define 
    \begin{equation}
        \kappa_d := \sum_{n\in\Z^d}(1+|n|_\infty)^{-(d+1)} < \infty.
    \end{equation}

    \begin{Lemma}\label{lem:fourier_trunc}
        Let Assumptions~\ref{asm:drift} and~\ref{asm:diff} hold, and let
        $S_b,S_\sigma\ge1$ be integers.
        \begin{enumerate}[(i)]
        \item The Fourier coefficients are summable with weight $q$,
        \[
          \normw{b}{q}\le2^{r+1}\kappa_d\|b\|_{C^{r+1}(\T^d)},\qquad
          \normw{\nu}{q+1}\le2^{r+2}\kappa_d\|\nu\|_{C^{r+2}(\T^d)} .
        \]
        \item For every $0\le j\le q$,
        \begin{equation*}
                \normw{b_S}{j}\le\normw{b}{j},\qquad   \normw{\nu_S}{j}\le\normw{\nu}{j},
        \end{equation*}
        \begin{equation*}
            \normw{b-b_S}{j}\le(1+S_b)^{j-q}\normw{b}{q},\qquad
          \normw{\nu-\nu_S}{j}\le(1+S_\sigma)^{j-q}\normw{\nu}{q}.
        \end{equation*}
        \end{enumerate}
    \end{Lemma}

\begin{proof}
For $s\ne0$ choose $\alpha$ with $|s_\alpha|=|s|_\infty$. Integrating by parts $r+1$ times in $\theta_\alpha$ and using $1+|s|_\infty\le2|s_\alpha|$ gives $|b_s|_2\le2^{r+1}(1+|s|_\infty)^{-(r+1)}\|b\|_{C^{r+1}}$, which also
holds for $s=0$. Since $r+1-q=d+1$, summing with the weight $(1+|s|_\infty)^q$ proves the first bound in (i); the second follows in the same way with $r+2$ integrations by parts. Restricting a sum of non-negative terms to $|s|_\infty\le S_b$ or $|s|_\infty\le S_\sigma$ does not increase it, which gives the first two inequalities in (ii). Finally, every $s$ with $|s|_\infty>S_b$ satisfies $(1+|s|_\infty)^{j-q}\le(1+S_b)^{j-q}$, so
\[
  \normw{b-b_S}{j}
  =\sum_{|s|_\infty>S_b}(1+|s|_\infty)^{j}|b_s|_2
  \le(1+S_b)^{j-q}\normw{b}{q},
\]
and the estimate for $\nu$ is identical.
\end{proof}
Using Lemma~\ref{lem:fourier_trunc} and the uniform ellipticity \eqref{eq:nuS_ellip}, we establish uniform positivity and regularity bounds for the densities $p$ and $p_S$ and their Fourier moments.
    \begin{Lemma}\label{lem:pos_smooth_density}
        Let Assumptions~\ref{asm:drift}--\ref{asm:init} hold. Then the Fokker--Planck equations \eqref{eq:fp_exact} and \eqref{eq:fp_mod} admit unique classical solutions $p, p_S \in C^1([0, \infty); C^{r-1}(\T^d)) \cap C([0, \infty); C^{r+1}(\T^d))$ satisfying the uniform coercivity and smoothness bounds
        \begin{equation}\label{eq:p_pS_unif_bounds}
            \underline{p} \le p(t, \theta) \le \overline{p}, \qquad \underline{p} \le p_S(t, \theta) \le \overline{p}, \qquad \forall\, t \ge 0, \ \theta \in \T^d,
        \end{equation}
        and
        \begin{equation}\label{eq:p_pS_Cr_bound}
            \sup_{t \ge 0} \|p(t)\|_{C^{r+1}(\T^d)} \le M, \qquad \sup_{t \ge 0} \|p_S(t)\|_{C^{r+1}(\T^d)} \le M.
        \end{equation}
        Consequently, the time-envelope sequences
        $\gamma_n := \sup_{0 \le t \le T} |c_n(t)|$ and
        $\gamma_n^S := \sup_{0 \le t \le T} |c_n^S(t)|$, $n \in \Z^d$, satisfy
        \begin{equation}\label{eq:gamma_l1q_bound}
            \normw{\gamma}{q} \le M_\gamma, \qquad \normw{\gamma^S}{q} \le M_\gamma,
            \qquad M_\gamma := 2^{r+1} \kappa_d M,
        \end{equation}
        and in particular $\Gamma := \|\gamma\|_{\ell^1} \le M_\gamma$. The constants
        $\underline{p}, \overline{p}, M > 0$ depend only on $d, r, p_0, b$, and
        $\sigma$, and are independent of $S$ and $T$.
    \end{Lemma}
    
    The proof of Lemma~\ref{lem:pos_smooth_density} is given in Appendix~\ref{app:pos_smooth}; the main point is to obtain bounds uniform in both the bandwidth $S$ and time $T$. Since rectangular Fourier partial sums are not uniformly bounded in $C^k(\T^d)$, the proof trades half a derivative via $L^{2d}$ boundedness and Morrey's embedding for $S$-uniform H\"older bounds on $b_S$ and $\nu_S$, and uses multiples of the stationary density of \eqref{eq:fp_mod} as comparison barriers for uniform positive lower and upper bounds. The estimates \eqref{eq:p_pS_unif_bounds} and \eqref{eq:p_pS_Cr_bound} imply that $c(t), c^S(t) \in \mathcal{M}(\underline{p}, \overline{p}, M)$ for all $t \ge 0$, and the pointwise density bounds \eqref{eq:p_pS_unif_bounds} immediately yield uniform spectral bounds for the associated multilevel Toeplitz matrices.
    \begin{Coro}\label{coro:toeplitz_coercive}
        For every $N \ge 0$ and every $t \ge 0$,
        \begin{equation}\label{eq:exact_toeplitz_bounds}
            \underline{p} \Id \preceq \Tcal_N(c^S(t)) \preceq \overline{p} \Id,
        \end{equation}
        where $\underline{p}, \overline{p} > 0$ are independent of $N, S$, and $T$.
    \end{Coro}
    
    \begin{proof}
        For any $x = (x_j)_{j \in \{0,\dots,N\}^d}$ and $P_x(e^{i\theta}) = \sum_{j \in \{0,\dots,N\}^d} x_j e^{i j \cdot \theta}$, Parseval's identity on $\T^d$ gives
        \[
        x^* \Tcal_N(c^S(t)) x = \frac{1}{(2\pi)^d} \int_{\T^d} |P_x(e^{i\theta})|^2 p_S(t, \theta) \, d\theta.
        \]
        Using \eqref{eq:p_pS_unif_bounds} and $(2\pi)^{-d} \int_{\T^d} |P_x(e^{i\theta})|^2 \, d\theta = \|x\|_2^2$ yields \eqref{eq:exact_toeplitz_bounds}.
    \end{proof}

\subsection{Drift and diffusion truncation error}\label{subsec:poly_approx}

Replacing the coefficients $b$ and $\nu$ by their Fourier truncations $b_S$ and $\nu_S$ modifies the Fokker--Planck dynamics and the associated moment sequences. The next lemma bounds the resulting difference in $\ell^1(\Z^d)$ uniformly on $[0,T]$ in terms of the coefficient truncation errors.

 \begin{Lemma}\label{lem:poly_approx}
Let Assumptions~\ref{asm:drift} to \ref{asm:init} hold. Then
\begin{equation}\label{eq:poly-approx-var}
  \sum_{n\in\Z^d}\sup_{0\le t\le T}\big|c_n(t)-c^S_n(t)\big|
  \le C_T^0\big(S_b^{-q}+S_\sigma^{-q}\big),
\end{equation}
where $C_T^0$ depends only on $T,d,b,\sigma,p_0$ and not on $S$. 
\end{Lemma}
\begin{proof}
Set $d_n(t):=c_n(t)-c^S_n(t)$, so that $d_n(0)=0$. Subtracting
\eqref{eq:mod_moment_ode} from \eqref{eq:exact_moment_ode} and separating the
term $s=0$ of the diffusion part, we obtain for each $n\in\Z^d$
\begin{equation}\label{eq:d-duhamel}
  d_n(t)=\int_0^te^{-(n^\top\nu_0n)(t-\tau)}
  \Bigl[(\Fcal_bd)_n+(\Fcal_{\sigma,\mathrm{osc}}d)_n+F_n+G_n\Bigr](\tau)\,d\tau ,
\end{equation}
where $(\Fcal_bd)_n=-i\sum_{|s|_\infty\le S_b}(n\cdot b_s)\,d_{n+s}$,
$(\Fcal_{\sigma,\mathrm{osc}}d)_n=-\sum_{0<|s|_\infty\le S_\sigma}(n^\top\nu_sn)\,d_{n+s}$,
$F_n(t)=-i\sum_{|s|_\infty>S_b}(n\cdot b_s)\,c_{n+s}(t)$, and
$G_n(t)=-\sum_{|s|_\infty>S_\sigma}(n^\top\nu_sn)\,c_{n+s}(t)$.
Define $D_n(t):=\sup_{0\le\tau\le t}|d_n(\tau)|$ and $D(t):=\sum_{n\in\Z^d}D_n(t)$.
With $\gamma$ and $\Gamma$ as in Lemma~\ref{lem:pos_smooth_density}, for every $\tau\in[0,T]$,
\[
  |F_n(\tau)|\le|n|_2\sum_{|s|_\infty>S_b}|b_s|_2\,\gamma_{n+s},\qquad
  |G_n(\tau)|\le|n|_2^2\sum_{|s|_\infty>S_\sigma}\|\nu_s\|_{2\to2}\,\gamma_{n+s}.
\]
For $n\ne0$, using $n^\top\nu_0n\ge\lambda_0|n|_2^2$,
$\int_0^te^{-\lambda_0|n|_2^2(t-\tau)}\,d\tau\le\frac{1}{\lambda_0|n|_2^2}$, and
$|n|_2\ge|n|_\infty$, we obtain from \eqref{eq:d-duhamel}:
\[
\begin{aligned}
  |d_n(t)|&\le\frac{1}{\lambda_0|n|_\infty}\sum_{|s|_\infty\le S_b}|b_s|_2\,D_{n+s}(t)
           +\frac{1}{\lambda_0}\sum_{0<|s|_\infty\le S_\sigma}\|\nu_s\|_{2\to2}\,D_{n+s}(t)\\
          &\qquad+\frac{1}{\lambda_0|n|_\infty}\sum_{|s|_\infty>S_b}|b_s|_2\,\gamma_{n+s}
           +\frac{1}{\lambda_0}\sum_{|s|_\infty>S_\sigma}\|\nu_s\|_{2\to2}\,\gamma_{n+s}.
\end{aligned}
\]
Taking the supremum over $t$ on the left-hand side and summing over
$|n|_\infty\ge n_0$ for a fixed $n_0\ge1$, we get
\begin{equation}\label{eq:polynomial-approx-eq2}
  \sum_{|n|_\infty\ge n_0}D_n(t)\le
  \left(\dfrac{\normw{b_S}{}}{\lambda_0n_0}+\dfrac{\normw{\nu_{S,\mathrm{osc}}}{}}{\lambda_0}\right)D(t)
  +\left(\dfrac{\normw{b-b_S}{}}{\lambda_0n_0}+\dfrac{\normw{\nu-\nu_S}{}}{\lambda_0}\right)\Gamma .
\end{equation}
For $|n|_\infty<n_0$ we instead bound the exponential in \eqref{eq:d-duhamel}
by one and use $|n|_2\le\sqrt d\,|n|_\infty<\sqrt d\,n_0$. Taking the supremum
over $t$, summing over $|n|_\infty<n_0$, and using the above bounds on $F_n$
and $G_n$, we obtain
\begin{equation}\label{eq:polynomial-approx-eq3}
  \sum_{|n|_\infty<n_0}D_n(t)\le
  \int_0^t\left(\sqrt d\,n_0\normw{b_S}{}+d\,n_0^2\normw{\nu_{S,\mathrm{osc}}}{}\right)D(\tau)\,d\tau
  +T\sqrt d\,n_0\left(\normw{b-b_S}{}+\sqrt d\,n_0\normw{\nu-\nu_S}{}\right)\Gamma .
\end{equation}
By Lemma~\ref{lem:fourier_trunc}(ii) and \eqref{eq:theta0_def},
$\normw{b_S}{}\le\|b\|_{\ell^1}$ and
$\normw{\nu_{S,\mathrm{osc}}}{}/\lambda_0\le\theta_0<1$. Choose $n_0\ge1$,
depending only on $b$ and $\nu$, such that
$\chi_*:=\|b\|_{\ell^1}/(\lambda_0n_0)+\theta_0\le\tfrac12(1+\theta_0)<1$.
Since $|d_n|\le\gamma_n+\gamma^S_n$, we have $D(t)\le2M_\gamma<\infty$, so the
term $\chi_*D(t)$ may be absorbed. Combining \eqref{eq:polynomial-approx-eq2}
and \eqref{eq:polynomial-approx-eq3}, and using $\sqrt d\,n_0\ge1$,
\[
  (1-\chi_*)D(t)\le C_1\int_0^tD(\tau)\,d\tau
  +C_2\Big(\normw{b-b_S}{}+\sqrt d\,n_0\normw{\nu-\nu_S}{}\Big)\Gamma,
\]
with $C_1=\sqrt d\,n_0\|b\|_{\ell^1}+d\,n_0^2\|\nu_{\mathrm{osc}}\|_{\ell^1}$ and
$C_2=\lambda_0^{-1}+T\sqrt d\,n_0$. Gr\"onwall's inequality,
Lemma~\ref{lem:fourier_trunc}(ii) and $\Gamma\le M_\gamma$ then give
\eqref{eq:poly-approx-var} with
$C_T^0=C_2M_\gamma(1-\chi_*)^{-1}e^{C_1T/(1-\chi_*)}
\max\{\normw{b}{q},\sqrt d\,n_0\normw{\nu}{q}\}$, which depends only on
$T,d,b,\nu,p_0$.
\end{proof}

\subsection{Time discretization error}\label{subsec:time_disc}

In this subsection, we estimate the local truncation error of the explicit Euler step along the exact trajectory $c^S(t)$. We define the truncated drift and diffusion operators on sequences $a=(a_n)_{n\in\Z^d}$ by
\[
  (\Fcal_ba)_n=-i\sum_{|s|_\infty\le S_b}(n\cdot b_s)\,a_{n+s},
  \qquad
  (\Fcal_\sigma a)_n=-\sum_{|s|_\infty\le S_\sigma}(n^\top\nu_sn)\,a_{n+s},
\]
so that \eqref{eq:mod_moment_ode} reads $\dot c^S=(\Fcal_b+\Fcal_\sigma)c^S$.

\begin{Lemma}\label{lem:time_disc}
Let Assumptions~\ref{asm:drift} to \ref{asm:init} hold. For $0\le k<K$ set
\begin{equation}\label{eq:tau_def}
  \tau^k:=c^S(t_{k+1})-c^S(t_k)-h(\Fcal_\sigma+\Fcal_b)c^S(t_k).
\end{equation}
Then
\begin{equation}\label{eq:tau_l1_bound}
  \sup_{0\le k<K}\|\tau^k\|_{\ell^1}\le C_\tau h^2,
\end{equation}
where
\[
  C_\tau=\tfrac12\big(\sqrt d\,\normw{b}{1}+d\,\normw{\nu}{2}\big)
  \big(\sqrt d\,\normw{b}{3}+d\,\normw{\nu}{4}\big)M_\gamma ,
\]
and $M_\gamma$ is the constant in \eqref{eq:gamma_l1q_bound}. The
constant $C_\tau$ depends only on $d,b,\nu,p_0$ and not on $S$, $N$, $h$ or $T$.
\end{Lemma}

\begin{proof}
Write $\Lcal_S:=\Fcal_b+\Fcal_\sigma$, so that $(c^S)'=\Lcal_Sc^S$ and
$(c^S)''=\Lcal_S^2c^S$ by \eqref{eq:mod_moment_ode}. Using the
submultiplicativity of $(1+|\cdot|_\infty)^\rho$ together with
$|n\cdot b_s|\le|n|_2|b_s|_2\le\sqrt d\,(1+|n|_\infty)|b_s|_2$ and
$|n^\top\nu_sn|\le|n|_2^2\|\nu_s\|_{2\to2}\le d\,(1+|n|_\infty)^2\|\nu_s\|_{2\to2}$,
we obtain for each $\rho\ge0$, by Lemma~\ref{lem:fourier_trunc}(ii),
\begin{equation}\label{eq:Fb_bound}
  \normw{\Fcal_ba}{\rho}
  \le\sqrt d\sum_{n\in\Z^d}\sum_{|s|_\infty\le S_b}
     (1+|n+s|_\infty)^{\rho+1}|a_{n+s}|\,(1+|s|_\infty)^{\rho+1}|b_s|_2
   \le\sqrt d\,\normw{b}{\rho+1}\normw{a}{\rho+1},
\end{equation}
and in the same way
$\normw{\Fcal_\sigma a}{\rho}\le d\,\normw{\nu}{\rho+2}\normw{a}{\rho+2}$.
Since $\normw{a}{\rho+1}\le\normw{a}{\rho+2}$, this gives
$\normw{\Lcal_Sa}{\rho}\le\Lambda_\rho\normw{a}{\rho+2}$ with
$\Lambda_\rho:=\sqrt d\,\normw{b}{\rho+1}+d\,\normw{\nu}{\rho+2}$, uniformly
in $S$. By Lemma~\ref{lem:pos_smooth_density} and $q\ge4$,
$\normw{c^S(t)}{4}\le\normw{\gamma^S}{q}\le M_\gamma$ for $0\le t\le T$.
Applying the bound for $\Lcal_S$ twice, we obtain
\[
  \|(c^S)''(t)\|_{\ell^1}=\|\Lcal_S^2c^S(t)\|_{\ell^1}
  \le\Lambda_0\normw{\Lcal_Sc^S(t)}{2}
  \le\Lambda_0\Lambda_2\normw{c^S(t)}{4}
  \le\Lambda_0\Lambda_2M_\gamma,\qquad 0\le t\le T .
\]
Taylor's formula with integral remainder in $\ell^1(\Z^d)$ then yields
\eqref{eq:tau_l1_bound}:
\[
  \|\tau^k\|_{\ell^1}
  =\Big\|\int_{t_k}^{t_{k+1}}(t_{k+1}-s)\,(c^S)''(s)\,ds\Big\|_{\ell^1}
  \le\Lambda_0\Lambda_2M_\gamma\int_{t_k}^{t_{k+1}}(t_{k+1}-s)\,ds
  =C_\tau h^2 .
\]
\end{proof}

   \subsection{Error propagation}\label{subsec:error_prop}
We now compare the numerical moments with the exact moments of the
modified dynamics. For $0\le k\le K$ such that $\hat c^{j}\in\mathcal D(\Ecal)$ for all $j\leq k$, we define
\begin{equation}\label{eq:enk_def}
  e_n^k=
  \begin{cases}
    \hat c^{k}_n-c^S_n(t_k), & n\in B_N,\\
    (\Ext_N\hat c^{k})_n-c^S_n(t_k), & n\in\Scal_{N,S}.
  \end{cases}
\end{equation}
By \eqref{eq:tau_def}, the exact moments satisfy
$c^S(t_{k+1})=c^S(t_k)+h(\Fcal_\sigma+\Fcal_b)c^S(t_k)+\tau^k$, while the scheme \eqref{eq:mRPC_scheme} computes $\hat c^{k+1}$ from $\hat c^{k}$ by the same operators applied to $\Ext_N\hat c^{\,k}$. Subtracting the two relations, the error on $B_N$ satisfies
\[
  e^{k+1}_n=\rho_ne^k_n
  -h\sum_{0<|s|_\infty\le S_\sigma}(n^\top\nu_sn)\,e^k_{n+s}
  -ih\sum_{|s|_\infty\le S_b}(n\cdot b_s)\,e^k_{n+s}-\tau^k_n ,
  \qquad \rho_n=1-h\,(n^\top\nu_0n),
\]
where the term $s=0$ of the diffusion part has been separated and produces the factor $\rho_n$. By Assumption~\ref{asm:cfl}, $1-\vartheta\le\rho_n\le1$ for all $n\in B_N$. Since $e^0=0$ on $B_N$, iterating this relation gives, for $n\in B_N$,
\begin{equation}\label{eq:enk_duhamel}
  e_n^k
  =-ih\sum_{j=0}^{k-1}\rho_n^{k-1-j}\sum_{|s|_\infty\le S_b}(n\cdot b_s)e^j_{n+s}
   -h\sum_{j=0}^{k-1}\rho_n^{k-1-j}\sum_{0<|s|_\infty\le S_\sigma}(n^\top\nu_sn)e^j_{n+s}
   -\sum_{j=0}^{k-1}\rho_n^{k-1-j}\tau^j_n .
\end{equation}
Because \eqref{eq:enk_duhamel} involves the errors at all earlier times, the estimates below are formulated for the quantities
\begin{equation}\label{eq:Enk_def}
  E_n^k=\max_{0\le j\le k}|e_n^j|,\quad n\in B_N\cup\Scal_{N,S},
  \qquad
  E^k=\sum_{n\in B_N}E_n^k ,
\end{equation}
which take the maximum over time before summing over indices. The
sequence $E^k$ is nondecreasing in $k$.

The right-hand side of \eqref{eq:enk_duhamel} also contains errors $e^j_{n+s}$ on the shell, where the numerical value is a closure value. The next lemma bounds these in terms of $E^k$ and of the closure error along the exact trajectory.

   \begin{Lemma}\label{lem:moment-closure-error}
        Let Assumptions~\ref{asm:drift}--\ref{asm:closure} hold. Assume that for a fixed $k \le T/h$, the interior error envelope satisfies $E^{k} = \sum_{|n|_\infty \le N} E_n^k < \delta_*$. Then
        \begin{equation}\label{eq:envelope_shell_l1}
            \sum_{N < |n|_\infty \le N+S} E_n^{k} \le C_{\mathrm{sh}} E^{k} + \eta_L,
        \end{equation}
        where 
        \begin{equation}\label{eq:eta_L_def}
            \eta_L := \sum_{N < |m|_\infty \le N+S} \sup_{0 \le t \le T} \big|c_m^S(t) - \Ecal_m(c^S(t))\big| \le C_{\eta}N^{-q},
        \end{equation}
        with $C_{\eta} := C_{\mathrm{con}} + M_\gamma$, where $C_{\mathrm{con}}$, $C_{\mathrm{sh}}$ are the constants of Assumption~\ref{asm:closure} for $(\underline p,\overline p,M)$.
    \end{Lemma}

    \begin{proof}
        By the triangle inequality, for every $m \in \Scal_{N,S}$ and $0 \le k' \le k$,
        \[
        |e_m^{k'}| \le \big|\Ecal_m(\hat{c}^{k'}) - \Ecal_m(c^S(t_{k'}))\big| + \big|\Ecal_m(c^S(t_{k'})) - c_m^S(t_{k'})\big|.
        \]
        By Lemma~\ref{lem:pos_smooth_density}, the exact reference trajectory satisfies $c^S(t) \in \mathcal{M}(\underline{p}, \overline{p}, M)$ for all $t \in [0, T]$, and its temporal envelope $\gamma_n^S := \sup_{0 \le t \le T} |c_n^S(t)|$ satisfies $\normw{\gamma^S}{q} \le M_\gamma < \infty$. 
        
        Applying Assumption~\ref{asm:closure}(ii) to $c^S(t)$ yields $|\Ecal_m(c^S(t))| \le \phi_m$ for all $t \in [0, T]$ and $m \in \Scal_{N,S}$, where $\phi_m$ is independent of $t$. Together with $|c_m^S(t)| \le \gamma_m^S$, taking $\sup_{0 \le t \le T}$ first and summing over $m \in \Scal_{N,S}$ gives
        \[
        \eta_L \le \sum_{m \in \Scal_{N,S}} \big(\phi_m + \gamma_m^S\big) 
        \le C_{\mathrm{con}} N^{-q} + N^{-q} \normw{\gamma^S}{q} 
        \le (C_{\mathrm{con}} + M_\gamma) N^{-q} = C_{\eta} N^{-q}.
        \]
        Next, define the non-negative perturbation envelope $w := (E_n^k)_{|n|_\infty \le N}$, which satisfies $\|w\|_{1,N} = E^k < \delta_*$. For each step $0 \le k' \le k$, we have $c^S(t_{k'}) \in \mathcal{M}(\underline{p}, \overline{p}, M)$ and $|\hat{c}_n^{k'} - c_n^S(t_{k'})| \le E_n^k = w_n$ for all $|n|_\infty \le N$. Applying Assumption~\ref{asm:closure}(iii) at each step $t_{k'}$ yields
        \[
        \big|\Ecal_m(\hat{c}^{k'}) - \Ecal_m(c^S(t_{k'}))\big| \le \psi_m(w), \qquad \forall\, 0 \le k' \le k, \; m \in \Scal_{N,S}.
        \]
        Since the majorant $\psi_m(w)$ depends only on the envelope $w$ and is independent of $k'$, taking $\max_{0 \le k' \le k}$ on the left-hand side and summing over $m \in \Scal_{N,S}$ immediately gives
        \[
        \sum_{m \in \Scal_{N,S}} \max_{0 \le k' \le k} \big|\Ecal_m(\hat{c}^{k'}) - \Ecal_m(c^S(t_{k'}))\big| 
        \le \sum_{m \in \Scal_{N,S}} \psi_m(w) \le C_{\mathrm{sh}} \|w\|_{1,N} = C_{\mathrm{sh}} E^k,
        \]
        which combines with the bound for $\eta_L$ to establish \eqref{eq:envelope_shell_l1}.
    \end{proof}

With the shell error under control, recursion \eqref{eq:enk_duhamel} can be closed in terms of the total error $E^k$ alone. To bound $E^k$ in terms of the errors at previous time steps, we introduce a threshold parameter $n_0\in\{1,\dots,N\}$, to be chosen later, and decompose the sum over $B_N$ into low-frequency and high-frequency components:
\[
  E^k = \sum_{|n|_\infty < n_0} E^k_n + \sum_{n_0 \le |n|_\infty \le N} E^k_n.
\]
The low-frequency part is estimated directly from \eqref{eq:enk_duhamel}, with the polynomial growth of the derivative factors $n\cdot b_s$ and $n^\top\nu_s n$ bounded by powers of $n_0$.

\begin{Lemma}\label{lem:low_freq}
Let Assumptions~\ref{asm:drift}--\ref{asm:closure} hold. Let $1\le n_0\le N$ and $1\le k\le T/h$,
and assume $E^{k-1}<\delta_*$. Then
\begin{equation}\label{eq:low_freq_bound}
  \sum_{|n|_\infty<n_0}E_n^k
  \le h\,(1+C_{\mathrm{sh}})\,\Theta_p\sum_{j=0}^{k-1}E^j
     +h\,k\,\Theta_p\,\eta_L
     +\sum_{j=0}^{k-1}\sum_{|n|_\infty<n_0}|\tau_n^j|,
  \qquad
    \Theta_p=\sqrt d\,n_0\|b\|_{\ell^1}+d\,n_0^2\|\nu_{\mathrm{osc}}\|_{\ell^1}.
\end{equation}
\end{Lemma}

\begin{proof}
Let $|n|_\infty<n_0$ and $1\le k'\le k$. By Assumption~\ref{asm:cfl},
$0<1-\vartheta\le\rho_n\le1$. Taking absolute values in
\eqref{eq:enk_duhamel}, with $k'$ in place of $k$, and using
$|n|_2\le\sqrt d\,|n|_\infty<\sqrt d\,n_0$, we obtain
\begin{equation}\label{eq:low_freq_onestep}
  |e^{k'}_n|\le h\sum_{j=0}^{k'-1}\Bigl[\sqrt d\,n_0\sum_{|s|_\infty\le S_b}|b_s|_2\,|e^j_{n+s}|
  +d\,n_0^2\sum_{0<|s|_\infty\le S_\sigma}\|\nu_s\|_{2\to2}\,|e^j_{n+s}|\Bigr]
  +\sum_{j=0}^{k'-1}|\tau^j_n| .
\end{equation}
The right-hand side is nondecreasing in $k'$, so \eqref{eq:low_freq_onestep}
with $k'=k$ also bounds $E^k_n$. For fixed $s$ and $j\le k-1$, the indices
$n+s$ with $|n|_\infty<n_0$ are distinct and lie in $B_N\cup\Scal_{N,S}$, and
since $E^j\le E^{k-1}<\delta_*$, Lemma~\ref{lem:moment-closure-error} gives
\begin{equation}\label{eq:shift_sum}
  \sum_{|n|_\infty<n_0}|e^j_{n+s}|\le E^j+\sum_{m\in\Scal_{N,S}}E^j_m
  \le(1+C_{\mathrm{sh}})E^j+\eta_L .
\end{equation}
Summing the bound for $E^k_n$ over $|n|_\infty<n_0$ and using
\eqref{eq:shift_sum} together with
$\sum_{|s|_\infty\le S_b}|b_s|_2\le\|b\|_{\ell^1}$ and
$\sum_{0<|s|_\infty\le S_\sigma}\|\nu_s\|_{2\to2}\le\|\nu_{\mathrm{osc}}\|_{\ell^1}$
yields \eqref{eq:low_freq_bound}.
\end{proof}

The high frequencies $|n|_\infty \ge n_0$ are controlled by the damping provided by the diagonal diffusion term $\rho_n$.

\begin{Lemma}\label{lem:high_freq}
Let Assumptions~\ref{asm:drift}--\ref{asm:closure} hold. Let $1\le n_0\le N$ and $1\le k\le T/h$,
and assume $E^{k-1}<\delta_*$. Then
\begin{equation}\label{eq:high_freq_bound}
  \sum_{n_0\le|n|_\infty\le N}E_n^k
  \le\Theta_eE^{k-1}+\Theta_\eta\,\eta_L
    +\sum_{j=0}^{k-1}\sum_{n_0\le|n|_\infty\le N}|\tau_n^j|,
\end{equation}
where
\begin{equation}\label{eq:Theta_e_def}
  \Theta_e=(1+C_{\mathrm{sh}})\Big(\theta_0+\frac{\|b\|_{\ell^1}}{\lambda_0n_0}\Big),
  \qquad
  \Theta_\eta=\theta_0+\frac{\|b\|_{\ell^1}}{\lambda_0n_0}.
\end{equation}
\end{Lemma}

 \begin{proof}
        Fix $ 1\le k'\le k $.  In \eqref{eq:enk_duhamel} with $ k' $ in place of $ k $, take absolute values and use $\sum_{j=0}^{k'-1} \rho_n^j h \le \frac{1}{n^\top \nu_0 n} \le \frac{1}{\lambda_0 |n|_2^2}$,
        \begin{equation}
            \begin{aligned}
                |e^{k'}_n| &\leq \sum_{j=0}^{k'-1}\rho_n^{\,j}\,h \left[|n|_{2}\sum_{|s|_{\infty}\le S_b}|b_s|_{2}|e^{k'-j - 1}_{n+s}| + |n|_{2}^2\sum_{0<|s|_{\infty}\le S_\sigma}\|\nu_s\|_{2\to2}|e^{k'-j-1}_{n+s}| \right] +\sum_{j=0}^{k'-1}|\tau^j_n|\\
                &\leq  \frac{1}{\lambda_{0}|n|_{2}}\sum_{|s|_{\infty}\le S_b}|b_s|_{2} E^{k'-1}_{n+s} + \sum_{0<|s|_{\infty}\leq S_\sigma}\frac{\|\nu_s\|_{2\to2}}{\lambda_{0}}E^{k'-1}_{n+s} + \sum_{j=0}^{k'-1}|\tau^j_n|.
            \end{aligned}
        \end{equation}
        Taking the maximum over $ k'\le k $ gives
        \begin{equation}\label{eq:high-frequency-est2}
            E^{k}_n \leq  \frac{1}{\lambda_0|n|_{2}}\sum_{|s|_\infty\le S_b}|b_s|_{2} E^{k-1}_{n+s} + \sum_{0<|s|_\infty\leq S_\sigma}\frac{\|\nu_s\|_{2\to2}}{\lambda_{0}}E^{k-1}_{n+s} + \sum_{j=0}^{k-1}|\tau^j_n|.
        \end{equation}
        As in \eqref{eq:shift_sum}, for fixed $s$ the indices $n+s$ are distinct and
lie in $B_N\cup\Scal_{N,S}$, so that Lemma~\ref{lem:moment-closure-error}
bounds $\sum_{n_0\le|n|_\infty\le N}E^{k-1}_{n+s}$ by
$(1+C_{\mathrm{sh}})E^{k-1}+\eta_L$. Summing \eqref{eq:high-frequency-est2} over $n_0\le|n|_\infty\le N$ and using
$|n|_2\ge|n|_\infty\ge n_0$,
$\sum_{|s|_\infty\le S_b}|b_s|_2\le\|b\|_{\ell^1}$ and, by
\eqref{eq:theta0_def},
$\sum_{0<|s|_\infty\le S_\sigma}\|\nu_s\|_{2\to2}\le\theta_0\lambda_0$,
yields \eqref{eq:high_freq_bound}.
        % Summing drift part on the right hand side of \eqref{eq:high-frequency-est2} over $n_{0}\leq |n|_{\infty} \leq N$, we split the summation according to whether $|n+s|_{\infty} \leq N$. Combining Lemma~\ref{lem:moment-closure-error} we obtain:
        % \begin{equation}\label{eq:high-frequency-est3}
        %     \begin{aligned}
        %         \sum_{n_0 \le |n|_\infty \le N} \frac{1}{\lambda_0 |n|_2} \sum_{|s|_\infty \le S_b} |b_s|_2 E_{n+s}^{k-1}
        %         &\le \frac{1}{\lambda_0n_0}\sum_{|s|_\infty\le S_b}|b_s|_2 \left[ \sum_{\substack{n_0\le |n|_\infty\le N\\ |n+s|_\infty\le N}}E_{n+s}^{k-1} + \sum_{\substack{n_0\le |n|_\infty\le N\\ |n+s|_\infty>N}}E_{n+s}^{k-1} \right] \\ 
        %         &\le \frac{\|b\|_{\ell^1}}{\lambda_0 n_0}\bigl((1+C_{\mathrm{sh}}) E^{k-1} + \eta_L\bigr).
        %     \end{aligned}
        % \end{equation}
        % Similarly, for the diffusion part, using \eqref{eq:theta0_def}, we have
        % \begin{equation}\label{eq:high-frequency-est4}
        %     \sum_{n_0 \le |n|_\infty \le N} \sum_{0 < |s|_\infty \le S_\sigma} \frac{\|\nu_s\|_{2 \to 2}}{\lambda_0} E_{n+s}^{k-1}\le \theta_0 E^{k-1} + \theta_0 (C_{sh} E^{k-1} + \eta_L).
        % \end{equation}
        % Therefore, combining \eqref{eq:high-frequency-est2}, \eqref{eq:high-frequency-est3}, and \eqref{eq:high-frequency-est4}, we obtain \eqref{eq:high_freq_bound}.
    \end{proof}

\subsection{Proof of main results}
\label{subsec:proof_main}
We can now prove the main results. The proof of Theorem~\ref{thm:main} is a continuation argument for the accumulated error $E^k$ of \eqref{eq:Enk_def}. As long as $E^k$ stays below a threshold $\delta_{\mathrm{tube}}\le\delta_*$, the iterates remain in $\mathcal D(\Ecal)$ and the bounds \eqref{eq:low_freq_bound} and \eqref{eq:high_freq_bound} hold; their sum is a recursion for $E^k$ driven by the closure error $\eta_L$ of \eqref{eq:eta_L_def} and the local truncation errors $\tau^j$ of \eqref{eq:tau_def}. Condition \eqref{eq:theta0_cond} allows the frequency threshold $n_0$ to be chosen so that the coefficient $\Theta_e$ of $E^{k-1}$ is smaller than one, and the discrete Gr\"onwall inequality gives $E^k\le C_T(\eta_L+h)$. For $N$ large and $h$ small this bound is below $\delta_{\mathrm{tube}}$, so the threshold is never reached before time $T$; Lemma~\ref{lem:poly_approx} then accounts for $c-c^S$.

    \begin{proof}[Proof of Theorem~\ref{thm:main}]
    The step $k\to k+1$ is performed whenever $\widehat c^{\,k}\in\mathcal D(\Ecal)$.
        Let
        \begin{equation*}\label{eq:Kdef}
            K_{\mathrm{def}} :=\max\left\{ j\in\{0,\ldots,K\}: \widehat c^0,\ldots,\widehat c^j \text{ have been produced by this recursion} \right\}.
        \end{equation*}
        For $0\le k\le K_{\mathrm{def}}$ the quantities $E^k$ of \eqref{eq:Enk_def} are defined.
        The set is nonempty because the initial state is prescribed. Moreover, $\widehat c^{\,0}=c(0)$ belongs to $\mathcal M(\underline p,\overline p,M)$, hence to $\mathcal D(\Ecal)$ by Assumption~\ref{asm:closure}(iii) with $w=0$, so the first step is admissible whenever $K\ge1$.
        
        Define $\delta_{\mathrm{tube}} = \min\{ \delta_*, \underline{p}/2 \}$ and define the first exit among the states that have actually been constructed:
        \begin{equation*}\label{eq:first-exit}
            k_{\mathrm{ex}} :=\min\left\{ k\in\{0,\ldots,K_{\mathrm{def}}\}: E^{k}\ge\delta_{\mathrm{tube}}\right\},
        \end{equation*}
        with the convention $k_{\mathrm{ex}}=K_{\mathrm{def}}+1$ if the set is empty. Since $\widehat c^{\,0}=c^S(0)$ on $B_N$, we have $E^0=0$ and hence $k_{\mathrm{ex}}\ge1$. Define
        $
        M_*:=\min\{k_{\mathrm{ex}},K_{\mathrm{def}}\}.
        $
        By Lemma~\ref{lem:low_freq} and Lemma~\ref{lem:high_freq}, we have for $1\le k\le M_*$
        \begin{equation}\label{eq:mthm-eq1}
        E^{k}\leq \Theta_{e}E^{k-1} + h(1+C_{\mathrm{sh}})\Theta_{p}\sum_{j=0}^{k-1}E^{j} + (\Theta_{\eta}+kh\,\Theta_p)\,\eta_{L} + \sum_{j=0}^{k-1}\|\tau^{j}\|_{1,N},
        \end{equation}
where $\Theta_p$, $\Theta_e$ and $\Theta_\eta$ are the constants of \eqref{eq:low_freq_bound} and \eqref{eq:Theta_e_def}, which depend on $n_0$.

Set $\theta_*:=\tfrac12\big(1+(1+C_{\mathrm{sh}})\theta_0\big)$, which is
smaller than one by \eqref{eq:theta0_cond}, and choose $n_0\ge1$, depending
only on $b,\nu,C_{\mathrm{sh}}$, such that
\[
  (1+C_{\mathrm{sh}})\frac{\|b\|_{\ell^1}}{\lambda_0n_0}\le1-\theta_* .
\]
Then \eqref{eq:Theta_e_def} gives
$\Theta_e\le(1+C_{\mathrm{sh}})\theta_0+(1-\theta_*)=\theta_*$ and
$\Theta_\eta\le\theta_0+(1-\theta_*)\le2$.

        Since $ E^{k-1}\leq E^{k} $ and by Lemma~\ref{lem:time_disc}, $ \sum_{j<k}\|\tau^j\|_{1,N}\le KC_\tau h^2=TC_\tau h $, \eqref{eq:mthm-eq1} yields
        \begin{equation}\label{eq:pre-gronwall-var}
            (1-\theta_*)E^{k} \leq (1+C_{\mathrm{sh}})\Theta_{p}h\sum_{j=0}^{k-1}E^{j} + (\Theta_{\eta}+T\Theta_p)\eta_L+TC_\tau h ,
        \end{equation}
        Applying the discrete Gr\"onwall inequality, we obtain
        \begin{equation}\label{eq:pre-exit-bound}
            E^{k} \leq C_{T} (\eta_{L} + h),\quad 
            C_{T} = \dfrac{\Theta_{\eta}+T\Theta_p+TC_{\tau}}{1-\theta_{*}}\exp\left(\dfrac{(1+C_{\mathrm{sh}})\Theta_{p}T}{1-\theta_{*}}\right).
        \end{equation}
        Since $n_0$ and $\theta_*$ depend only on $b$, $\nu$ and $C_{\mathrm{sh}}$,
        the constant $C_T$ depends only on $T,d,b,\sigma,p_0,C_{\mathrm{sh}}$ and not
        on $N$, $h$ or $S$.

        By \eqref{eq:eta_L_def}, choose $N_0\ge n_0$ and $h_0>0$ so that
        \begin{equation*}
            C_T(\eta_{L}+h)\le C_T(C_{\eta}N^{-q}+h)\le C_T(C_{\eta}N_{0}^{-q}+h_0)<\delta_{\mathrm{tube}}
            \qquad\text{for } N\ge N_0,\ h\le h_0 .
        \end{equation*}
        Bootstrap strategy immediately shows that $K_{\mathrm{def}}= K$.  Since the operator norm of a Toeplitz matrix is at most the $\ell^1$ norm of its symbol, $\|\Tcal_N(\widehat c^{\,k})-\Tcal_N(c^S(t_k))\|_{2\to2}\le\delta_N(c^S(t_k),\widehat c^{\,k})\le E^k<\frac{\underline p}{2}$, and Corollary~\ref{coro:toeplitz_coercive} yields \eqref{eq:main_toeplitz_coercive}. Finally, combining \eqref{eq:pre-exit-bound} and the results in Lemma~\ref{lem:poly_approx} completes the proof.
    \end{proof}
    
The bound \eqref{eq:pre-exit-bound} controls the stored moments on $B_N$. Combined with Lemma~\ref{lem:moment-closure-error}, it also bounds the closure values on the shell, which suffices to establish Theorem~\ref{thm:prob_measure}.

\begin{proof}[Proof of Theorem~\ref{thm:prob_measure}]
     Set $d_m := (\Ext_N \hat{c}^k)_m - c_m^S(t_k)$ for $|m|_\infty \le N + S$ and $\delta_k := \delta_N(c^S(t_k), \hat{c}^k)$. By Theorem~\ref{thm:main} and Lemma~\ref{lem:moment-closure-error},
        \[
\|d\|_{1, N+S} = \delta_k + \sum_{m\in\Scal_{N,S}} |d_m| \le E^k + \sum_{m\in\Scal_{N,S}} E^k_m \le (1 + C_{\mathrm{sh}}) E^k + \eta_L \le C(N^{-q} + h),
        \]
        Choosing $N_1 \ge N_0$ and $h_1 \le h_0$ so that $\|d\|_{1, N+S} \le \underline{p} / 2$. Define
        \begin{equation}
            \tilde{p}^k(\theta) := p_S(t_k, \theta) + \sum_{|m|_\infty \le N+S} d_m e^{i m \cdot \theta}.
        \end{equation}
        Since $\widehat c^{\,k}$ is Hermitian on $B_N$ by Section~\ref{subsec:schemes} and Assumption~\ref{asm:closure}(i), we have $d_{-m}=\overline{d_m}$ for all $m\in B_N\cup\Scal_{N,S}$, so $\tilde p^{\,k}$ is real-valued. Since $d_0=0$, it integrates to one, and since $d\in\ell^1$, it is continuous. The moments of $\tilde{p}^{k}(\theta)$ are
        \[ \frac{1}{(2\pi)^d}\int_{\T^d}e^{-in\cdot\theta}\tilde p^{\,k}(\theta)\,d\theta =c^S_n(t_k)+d_n=(\Ext_N\widehat c^{\,k})_n, \qquad n\in B_N\cup\Scal_{N,S}. \]
        Moreover, by Lemma~\ref{lem:pos_smooth_density} and the choice of $N_1$, $h_1$,
        \begin{equation*}
            \tilde p^{\,k}(\theta)\ge\underline p-\sup_\theta\Bigl|\sum_{|m|\le N+S}d_me^{im\theta}\Bigr| \ge\underline p-\|d\|_{\ell^1}\ge\frac{\underline p}{2}.
        \end{equation*}
        Parseval's identity on $\T^d$ then gives \eqref{eq:ext_toeplitz_coercive}.
\end{proof}

Once the extended moment is known to have a density, comparing it with $p(t_k)$, we can immediately get the Corollary~\ref{coro:W1}.

\subsection{Examples of closure maps}\label{subsec:examples}
We close this section with examples of closure maps satisfying
Assumption~\ref{asm:closure}. The first is the simplest one; it shows
that Theorem~\ref{thm:main} contains the Fourier--Galerkin discretization
of \eqref{eq:fp_exact}.

\begin{Ex}[Zero closure]\label{ex:zero}
Let $\Ecal_m(c)=0$ for all $m\in\Scal_{N,S}$ and all $c\in\C^{B_N}$, so
that $\mathcal D(\Ecal)=\C^{B_N}$ and $\Ext_Nc$ is $c$ extended by zero.
Assumption~\ref{asm:closure} holds with $\phi=0$, $\psi(w)=0$,
$\delta_*=\infty$ and $C_{\mathrm{con}}=C_{\mathrm{sh}}=0$, and condition
\eqref{eq:theta0_cond} reduces to $\theta_0<1$, which is
Assumption~\ref{asm:diff}. Theorems~\ref{thm:main}
and~\ref{thm:prob_measure} therefore hold for this closure under
Assumptions~\ref{asm:drift}--\ref{asm:cfl} alone.

With the zero closure, the factor $(\Ext_N\hat c^{\,k})_{n+s}$ in
\eqref{eq:mRPC_scheme} is nonzero only when $|n+s|_\infty\le N$, and for
$n\in B_N$ this requires $|s|_\infty\le2N$. The scheme therefore reads
only the coefficients $b_s$ and $\nu_s$ with $|s|_\infty\le2N$, and these
are left unchanged by the truncation at bandwidth $2N$. With
$S_b=S_\sigma=2N$ the scheme thus coincides with the scheme that uses the
coefficients $b$ and $\nu$ themselves. That scheme is the explicit Euler
discretization of the exact moment system \eqref{eq:exact_moment_ode}
truncated to $B_N$, which is the Fourier--Galerkin scheme for
\eqref{eq:fp_exact}. 
\end{Ex}

\begin{Ex}[Shannon maximum entropy closure]\label{ex:me}
Given $\tilde c\in\C^{B_N}$ Hermitian, let $\Lambda$ be the real
trigonometric polynomial with frequencies in $B_N$ such that the density $e^{\Lambda}$ has moments $\tilde c$ on $B_N$, and set
\begin{equation}\label{eq:me_closure}
  \Ecal_m(\tilde c)=\frac{1}{(2\pi)^d}\int_{\T^d}e^{-im\cdot\theta}e^{\Lambda(\theta)}\,d\theta,
  \qquad m\in\Scal_{N,S}.
\end{equation}
The domain $\mathcal D(\Ecal)$ consists of the arrays for which such a $\Lambda$ exists; it is then unique, and when $\tilde c_0=1$ the density $e^\Lambda$ has the largest Shannon entropy among all probability densities with moments $\tilde c$ on $B_N$ \cite{zbMATH01554087,zbMATH01882741}. Such scheme imposes no relation between
$S$ and $N$. We show in Appendix~\ref{app:me} that it satisfies
Assumption~\ref{asm:closure} on $\mathcal M(a,A,M)$ for all $N\ge N_*$,
with $N_*$ depending only on $a,A,M,d$.
\end{Ex}

\begin{Ex}[Burg maximum entropy closure]\label{ex:burg}
Given $\tilde c\in\C^{B_N}$ Hermitian, let $\mathcal{Q}$ be the positive real
trigonometric polynomial with frequencies in $B_N$ such that the density
$1/\mathcal{Q}$ has moments $\tilde c$ on $B_N$, and set
\begin{equation}\label{eq:burg_closure}
  \Ecal_m(\tilde c)=\frac{1}{(2\pi)^d}\int_{\T^d}e^{-im\cdot\theta}\,\frac{d\theta}{\mathcal{Q}(\theta)},
  \qquad m\in\Scal_{N,S}.
\end{equation}
The domain $\mathcal D(\Ecal)$ consists of the arrays for which such a $\mathcal{Q}$ exists; it is then unique, and $1/\mathcal{Q}$ has the largest Burg entropy $\int_{\T^d}\log p\,d\theta$ among all densities with moments $\tilde c$ on $B_N$ \cite{burg1975maximum,zbMATH05454396,zbMATH06623929}. For $d=1$ this closure is the Szeg\H{o} extension of the theory of orthogonal polynomials on the unit circle \cite{zbMATH02134205, zbMATH03477793}. The density $1/\mathcal{Q}$ is the Bernstein--Szeg\H{o} density $1/|\varphi_N^*|^2$ built from the orthonormal polynomial $\varphi_N$ of the measure with moments $\tilde c$, its Verblunsky coefficients vanish beyond $N$. We show in Appendix~\ref{app:me} that this closure satisfies Assumption~\ref{asm:closure} on $\mathcal M(a,A,M)$ for all $N\ge N_*$, with $N_*$ depending only on $a,A,M,d$.
\end{Ex}

\begin{remark}\label{rem:small_osc}
\textup{(i)} The small-oscillation condition \eqref{eq:cont_osc_small} is required by
the $\ell^1$ argument in the proof of Theorem~\ref{thm:main}, not by the
zero and Shannon closures themselves. Under pointwise ellipticity of
$\nu$ alone, the zero closure satisfies the standard $L^2$ energy
estimate of the Fourier--Galerkin method, and the Shannon closure
satisfies an entropy inequality.

\textup{(ii)} The restriction of Assumption~\ref{asm:closure} to the class $\mathcal M(a,A,M)$ matters. For $d\ge3$ and $N\ge1$, the polynomial $\mathcal{Q}_0(\theta)=\sum_{\ell=1}^d(1-\cos\theta_\ell)$ vanishes at the origin while $1/\mathcal{Q}_0$ is integrable; hence the probability density proportional to $1/\mathcal{Q}_0$ is well defined with strictly positive definite Toeplitz matrix on $B_N$, yet no strictly positive trigonometric polynomial $\mathcal Q$ with frequencies in $B_N$ yields a density $1/\mathcal Q$ matching its moments on $B_N$, so the Burg closure is undefined there. This density is unbounded and lies outside $\mathcal M(a,A,M)$.
\end{remark}

\section{The Analysis of the $\T^d$-mRPC Closure}
\label{sec:mrpc_analysis}

In this section, we verify that the mRPC closure introduced in Section~\ref{sec:mrpc} satisfies Assumption~\ref{asm:closure}. Consequently, Theorems~\ref{thm:main} and~\ref{thm:prob_measure}, as well as Corollary~\ref{coro:W1}, apply directly to the concrete mRPC scheme.

\subsection{Uniform off-diagonal decay of inverse Gram matrices}\label{subsec:gram_decay}

By Proposition~\ref{lem:closure_proj}, the mRPC closure takes the form $\Ecal_m(\tilde c) = g_{1,m}^*G_m(\tilde c)^{-1}g_{2,m}$ in terms of the stored moments. Verifying Assumption~\ref{asm:closure} requires establishing both the consistency decay \eqref{eq:asm_static_decay} on regular moment sequences and the Lipschitz stability \eqref{eq:asm_static_lip} under $\ell^1$ perturbations. Since the size of the Gram matrix $G_m$ grows with $N$, converting spectral norm bounds on $G_m^{-1}$ into entrywise $\ell^1$ estimates introduces powers of the matrix dimension. In this subsection, we prove that the entries of $G_m^{-1}$ exhibit off-diagonal decay in $|i-j|$, with a rate and constant independent of $m$, $N$, and $S$. This uniform decay yields $\ell^1$ bounds on $G_m^{-1}$ that are independent of $N$, from which both the consistency decay \eqref{eq:asm_static_decay} and the Lipschitz stability \eqref{eq:asm_static_lip} follow.

  \begin{Def}
        Let $I \subset \mathbb{Z}^d$ be a finite index set. A matrix $X \in \mathbb{C}^{|I| \times |I|}$ is said to be dominated by a sequence $k \in \ell^1(\mathbb{Z}^d)$ if $|X_{ij}| \le k_{i-j}$ for all $i, j \in I$. 
    \end{Def}
    It immediately follows that if $X$ is dominated by $k$ and $Y$ by $k'$, then $XY$ is dominated by the discrete convolution $k * k'$ since
    \begin{equation}\label{eq:dominate-est}
        |(XY)_{ij}| \le \sum_{l \in I} |X_{il}| |Y_{lj}| \le \sum_{m \in \mathbb{Z}^d} k_{i-m} k'_{m-j} = (k * k')_{i-j} 
    \end{equation}
    with $k * k'\in \ell^{1}$, $\|k * k'\|_{\ell^1} \le \|k\|_{\ell^1} \|k'\|_{\ell^1}$. 

    The decay is obtained from commutators with position operators. For each coordinate $\alpha\in\{1,\dots,d\}$, let $\Dcal_\alpha$ be the diagonal operator on $\C^{I_m}$ with $(\Dcal_\alpha u)_j=j_\alpha u_j$, and set $\ad_{\Dcal_\alpha}(A):= [\Dcal_\alpha, A]=\Dcal_\alpha A-A\Dcal_\alpha$, so that $(\ad_{\Dcal_\alpha}(A))_{ij}=(i-j)_\alpha A_{ij}$ for $i,j\in I_m$.

\begin{Lemma}\label{lem:ad-est}
Let $c=(c_n)_{n\in\Z^d}$ be the Fourier moment sequence
of a probability density $p\in C^{r+1}(\T^d)$.
For each $\alpha\in\{1,\dots,d\}$, $m\in\Scal_{N,S}$,
and integer $0\le\ell\le r+1$,
\begin{equation}\label{eq:ad_alpha_Linfty_bound}
\|\ad_{\Dcal_\alpha}^{\ell}(G_m(c))\|_{2\to2}
\le
\|\partial_{\theta_\alpha}^{\ell}p\|_{L^\infty(\T^d)}.
\end{equation}
\end{Lemma}

\begin{proof}
Integrating by parts $\ell$ times in $\theta_\alpha$ in \eqref{eq:moment_def} gives
\[ (\ad_{\Dcal_\alpha}^{\ell}(G_m(c)))_{i,j} = (i_\alpha - j_\alpha)^\ell c_{i-j} = (2\pi)^{-d}\int_{\T^d} e^{-i(i-j)\cdot\theta}(-i)^\ell \partial_{\theta_\alpha}^\ell p(\theta)\,d\theta \]
for $i,j\in I_m$. For any $u,v\in\C^{|I_m|}$, setting $P_u(\theta):=\sum_{i\in I_m} u_i e^{ii\cdot\theta}$ and $P_v(\theta):=\sum_{j\in I_m} v_j e^{ij\cdot\theta}$, H\"older's inequality and Parseval's identity yield
\[
    \big|u^*\ad_{\Dcal_\alpha}^{\ell}(G_m(c))v\big|
    = \Big|\frac{1}{(2\pi)^d}\int_{\T^d}\overline{P_u(\theta)}P_v(\theta)(-i)^\ell\partial_{\theta_\alpha}^\ell p(\theta)\,d\theta\Big|
    \le \|\partial_{\theta_\alpha}^{\ell}p\|_{L^\infty(\T^d)}\|u\|_2\|v\|_2,
\]
and taking the supremum over non-zero $u,v\in\C^{|I_m|}$ gives \eqref{eq:ad_alpha_Linfty_bound}.
\end{proof}

Iterating the commutator identity $\ad(G^{-1})=-G^{-1}\ad(G)\,G^{-1}$ turns the bound of Lemma~\ref{lem:ad-est} into decay of the inverse.
    
    \begin{Lemma}\label{lem:commutator_decay}
        Let $c = (c_n)_{n \in \Z^d}$ be the moment sequence of a probability density $p \in C^{r+1}(\T^d)$ satisfying $0 < a \le p(\theta) \le A < \infty$. Then for all $m \in \Scal_{N,S}$, $G_m(c)^{-1}$ is dominated by $\Kcal \in \ell^1_{q}(\Z^d)$ defined by
        \begin{equation}\label{eq:Gm_inv_kernel}
            \Kcal_n := C_{p} (1 + |n|_\infty)^{-(r+1)}, \qquad n \in \Z^d,
        \end{equation}
        where $C_{p} > 0$ depends only on $r, a^{-1}$, and $\|p\|_{C^{r+1}(\T^d)}$ (independent of $m, N, L, S$), and $\normw{\Kcal}{q} = C_{p}\kappa_d < \infty$.
    \end{Lemma}
    \begin{proof}
        Since $G_m(c)$ is a principal submatrix of $\Tcal_N(c) \succeq a\Id$, we have $\|G_m(c)^{-1}\|_{2\to2} \le a^{-1}$. Iterating the derivation identity $\ad_{\Dcal_\alpha}(G_m^{-1}) = -G_m^{-1}\ad_{\Dcal_\alpha}(G_m)G_m^{-1}$ shows that for every $\alpha \in \{1,\dots,d\}$ and $0 \le k \le r+1$, $\ad_{\Dcal_\alpha}^k(G_m^{-1})$ is a finite linear combination of products $G_m^{-1}\ad_{\Dcal_\alpha}^{k_1}(G_m)G_m^{-1}\cdots \ad_{\Dcal_\alpha}^{k_l}(G_m)G_m^{-1}$ with $k_1+\dots+k_l = k$. Lemma~\ref{lem:ad-est} therefore yields constants $M_{k,p} > 0$, depending only on $k, a^{-1}$, and $\|p\|_{C^k(\T^d)}$, such that
        \begin{equation}\label{eq:comm_norm_bound}
            \big\|\ad_{\Dcal_\alpha}^k\big(G_m(c)^{-1}\big)\big\|_{2 \to 2} \le M_{k, p}.
        \end{equation}
        For any $i, j \in I_m$, choose $\alpha$ with $|i - j|_\infty = |i_\alpha - j_\alpha|$. Expanding $(1 + |i - j|_\infty)^{r+1}$ and using $|i_\alpha - j_\alpha|^k |(G_m(c)^{-1})_{i,j}| = |(\ad_{\Dcal_\alpha}^k(G_m(c)^{-1}))_{i,j}|$ together with \eqref{eq:comm_norm_bound}, we obtain
        \begin{equation*}
            \begin{aligned}
                &(1 + |i - j|_\infty)^{r+1} \big|\big(G_m(c)^{-1}\big)_{i,j}\big|
                = \sum_{k=0}^{r+1} \binom{r+1}{k} |i_\alpha - j_\alpha|^k \big|\big(G_m(c)^{-1}\big)_{i,j}\big| \\
                =& \sum_{k=0}^{r+1} \binom{r+1}{k} \big|\big(\ad_{\Dcal_\alpha}^k(G_m(c)^{-1})\big)_{i,j}\big|  \le \sum_{k=0}^{r+1} \binom{r+1}{k} \big\|\ad_{\Dcal_\alpha}^k(G_m(c)^{-1})\big\|_{2 \to 2} \le \sum_{k=0}^{r+1} \binom{r+1}{k} M_{k, p}.
            \end{aligned}
        \end{equation*}
        Thus $|(G_m(c)^{-1})_{i,j}| \le \Kcal_{i-j}$ on $I_m$ and $(r+1)-q = d+1$ gives $\normw{\Kcal}{q} = C_p \kappa_d < \infty$ with $C_p =\sum_{k=0}^{r+1}\binom{r+1}{k} M_{k,p}$.
    \end{proof}

\subsection{Consistency, stability and admissibility}\label{subsec:mrpc_properties}

With the uniform off-diagonal decay of $G_m(c)^{-1}$ established in Lemma~\ref{lem:commutator_decay}, the two moment closure properties required in Assumption~\ref{asm:closure} follow by bounding  $g_{1,m}^*G_m^{-1}g_{2,m}$ entrywise. 
Throughout this subsection, $0<a\le A<\infty$ and $M>0$ are fixed, and $\Kcal$ is the sequence of Lemma~\ref{lem:commutator_decay} with the constant
taken for the bounds $p\ge a$ and $\|p\|_{C^{r+1}}\le M$, so that $\Kcal$ dominates $G_m(c)^{-1}$ for every $c\in\mathcal M(a,A,M)$. We also define
\begin{equation}\label{eq:cbar_def}
  \bar c_n=2^{r+1}M(1+|n|_\infty)^{-(r+1)},\qquad n\in\Z^d,
\end{equation}
which satisfies $|c_n|\le\bar c_n$ for every $c\in\mathcal M(a,A,M)$ by the same integration-by-parts argument as in the proof of Lemma~\ref{lem:pos_smooth_density}, as well as $\normw{\bar c}{q} = 2^{r+1}\kappa_d M < \infty$.

\begin{Prop}\label{prop:closure_error}
Let $\phi=\bar c*\Kcal*\bar c$. Then for every $c\in\Mcal(a,A,M)$ and every $m\in\Scal_{N,S}$,
\begin{equation}\label{eq:closure_value_bound}
  |\Ecal_m(c)|\le(|c|*\Kcal*|c|)(m)\le\phi_m,
  \qquad
  \sum_{m\in\Scal_{N,S}}\phi_m\le C_{\mathrm{con}}N^{-q},
  \quad
  C_{\mathrm{con}}=\normw{\bar c}{q}^2\normw{\Kcal}{q},
\end{equation}
where $\phi$ and $C_{\mathrm{con}}$ depend only on $a,M,d,q$ and not on $c, N, L, S$.
\end{Prop}

    \begin{proof}
        For $m \in \Scal_{N,S}$ and $i, j \in I_m$, set $i' := m^{(1)} - i$ and $j' := m^{(2)} + j$, so that $i - j = m - i' - j'$, $|(g_{1,m})_i| = |c_{i'}|$, and $|(g_{2,m})_j| = |c_{-j'}| = |c_{j'}|$. Lemma~\ref{lem:commutator_decay} gives
        \[
            |\Ecal_m(c)| \le \sum_{i, j \in I_m} |(g_{1,m})_i| \big|\big(G_m(c)^{-1}\big)_{i,j}\big| |(g_{2,m})_j|
            \le \sum_{i', j' \in \Z^d} |c_{i'}| \Kcal_{m - i' - j'} |c_{j'}|
            = \big(|c| * \Kcal * |c|\big)(m) \le \phi_m.
        \]
        Note that for every $m \in \Scal_{N,S}$, we have $|m|_\infty > N$, so $1 + |m|_\infty > N$ and thus $1 \le N^{-q} (1 + |m|_\infty)^q$. Since $(1 + |m|_\infty)^q \le (1 + |i'|_\infty)^q (1 + |m - i' - j'|_\infty)^q (1 + |j'|_\infty)^q$, we have
        \[
        \sum_{N < |m|_\infty \le N+S} \phi_m
        \le N^{-q} \sum_{N < |m|_\infty \le N+S} (1 + |m|_\infty)^q \big(\bar c * \Kcal * \bar c\big)(m)
        \le N^{-q} \normw{\bar c}{q}^2 \normw{\Kcal}{q} = C_{\mathrm{con}} N^{-q}.
        \]
    \end{proof}

The next proposition shows that the same off-diagonal decay guarantees uniform Lipschitz stability under such perturbations, with a constant independent of $N$.

\begin{Prop}\label{prop:stable_error}
Let $\delta_*=\min\{1/(2\|\Kcal\|_{\ell^1}), a/2\}$. For any non-negative $w=(w_n)_{n\in B_N}$ with $\|w\|_{1,N}<\delta_*$, extended by zero outside $B_N$, set $\tilde \Kcal(w)=\sum_{l\ge0}(\Kcal*w)^{*l}*\Kcal$ and
\begin{equation}\label{eq:psi_def}
  \psi_m(w)=\big(w*\tilde \Kcal(w)*(\bar c+w)\big)(m)
  +\big(\bar c*\tilde \Kcal(w)*w*\Kcal*(\bar c+w)\big)(m)
  +\big(\bar c*\Kcal*w\big)(m),
  \qquad m\in\Scal_{N,S}.
\end{equation}
Then for every $c\in\Mcal(a,A,M)$ and every Hermitian $\tilde c\in\C^{B_N}$ with $|\tilde c_n-c_n|\le w_n$ on $B_N$, one has $\tilde c\in\Dcal(\Ecal)$ and
\begin{equation}\label{eq:shell_lip_bound}
  |\Ecal_m(\tilde c)-\Ecal_m(c)|\le\psi_m(w)
  \quad\text{for all }m\in\Scal_{N,S},
  \qquad
  \sum_{m\in\Scal_{N,S}}\psi_m(w)\le C_{\mathrm{sh}}\|w\|_{1,N},
\end{equation}
with $C_{\mathrm{sh}}=2\|\Kcal\|_{\ell^1}^2\|\bar c\|_{\ell^1}^2 + 4\|\Kcal\|_{\ell^1}\|\bar c\|_{\ell^1} + 1$, depending only on $a,M,d,q$.
\end{Prop}

\begin{proof}
Write $G_m = G_m(c)$, and set $\epsilon_n := |\tilde c_n - c_n|$ on $B_N$ and $\epsilon_n := 0$ outside $B_N$, so $\epsilon \le w$ and $\|\epsilon\|_{\ell^1} \le \|w\|_{1,N} < \delta_*$. Since $\Tcal_N(c)\succeq a\Id$ and $\|\Tcal_N(\tilde c)-\Tcal_N(c)\|_{2\to2} \le \|w\|_{1,N} < a/2$, we have $\Tcal_N(\tilde c) \succeq \tfrac{a}{2}\Id$ and hence $\tilde c \in \Dcal(\Ecal)$. Moreover, any matrix $X$ dominated by $k \in \ell^1$ satisfies $\|X\|_{2\to2} \le (\|X\|_{1\to1}\|X\|_{\infty\to\infty})^{1/2} \le \|k\|_{\ell^1}$. Since $G_m^{-1}(G_m(\tilde c)-G_m)$ is dominated by $\Kcal*\epsilon$ with $\|\Kcal*\epsilon\|_{\ell^1} \le \|\Kcal\|_{\ell^1}\|w\|_{1,N} < \tfrac12$, the Neumann series $G_m(\tilde c)^{-1} = \sum_{l\ge 0}(-G_m^{-1}(G_m(\tilde c)-G_m))^l G_m^{-1}$ converges and is dominated by $\tilde\Kcal := \sum_{l\ge 0}(\Kcal*\epsilon)^{*l}*\Kcal \le \tilde\Kcal(w)$, with $\|\tilde\Kcal(w)\|_{\ell^1} \le 2\|\Kcal\|_{\ell^1}$, while $G_m(\tilde c)^{-1} - G_m^{-1} = -G_m(\tilde c)^{-1}(G_m(\tilde c)-G_m)G_m^{-1}$ is dominated by $\tilde\Kcal * \epsilon * \Kcal$.

Decomposing the closure difference as
\begin{equation}\label{eq:Em_diff_decomp}
    \Ecal_m(\tilde{c}) - \Ecal_m(c) = (\tilde{g}_{1,m} - g_{1,m})^* G_m(\tilde{c})^{-1} \tilde{g}_{2,m} + g_{1,m}^* \big(G_m(\tilde{c})^{-1} - G_m^{-1}\big) \tilde{g}_{2,m} + g_{1,m}^* G_m^{-1} (\tilde{g}_{2,m} - g_{2,m}),
\end{equation}
and shifting indices $i' = m^{(1)} - i$, $j' = m^{(2)} + j$ for $i,j\in I_m$ (with $\tilde c$ extended by zero outside $B_N$) yields
\begin{equation}\label{eq:Em_diff_conv}
    |\Ecal_m(\tilde{c}) - \Ecal_m(c)| \le \big(\epsilon * \tilde{\Kcal} * |\tilde{c}|\big)(m) + \big(|c| * \tilde{\Kcal} * \epsilon * \Kcal * |\tilde{c}|\big)(m) + \big(|c| * \Kcal * \epsilon\big)(m).
\end{equation}
Since $|c| \le \bar c$, $|\tilde c| \le \bar c + \epsilon \le \bar c + w$ with $\tilde c$ extended by zero outside $B_N$, and $\tilde \Kcal \le \tilde \Kcal(w)$, and since each term on the right-hand side of \eqref{eq:Em_diff_conv} is a convolution of non-negative sequences and therefore nondecreasing in each of them, the right-hand side is bounded by $\psi_m(w)$ in \eqref{eq:psi_def}. Summing over $m \in \Scal_{N,S}$ and using $\|\bar c + w\|_{\ell^1} \le \|\bar c\|_{\ell^1} + \|w\|_{1,N}$ and $\|\Kcal\|_{\ell^1} \|w\|_{1,N} \le \frac{1}{2}$ yields
\begin{equation*}
    \sum_{m \in \Scal_{N,S}} \psi_m(w) \le (2\normw{\Kcal}{}+2\normw{\Kcal}{}^{2}\normw{\bar c}{})(\normw{\bar c}{}+\|w\|_{1,N})\|w\|_{1,N} + \normw{\Kcal}{}\normw{\bar c}{}\|w\|_{1,N} \leq C_{\mathrm{sh}}\|w\|_{1,N}.
\end{equation*}
    \end{proof}

Together, Proposition~\ref{lem:closure_proj}, Proposition~\ref{prop:closure_error}, and Proposition~\ref{prop:stable_error} establish the admissibility, consistency decay, and Lipschitz stability conditions of Assumption~\ref{asm:closure}, respectively. Consequently, the main convergence and stability theorems established in Section~\ref{Conver} apply directly to the concrete mRPC scheme.

\subsection{Verblunsky error bounds and Bernstein--Szeg\H{o} exactness}
\label{subsec:verblunsky}\label{subsec:1d_exactness}

We now analyze the static approximation accuracy of $\T^d$-$\mRPC$ on probability laws. Using orthogonal polynomials on the unit circle (OPUC) and the Szeg\H{o} recursion \cite{zbMATH02134205}, we bound the one-dimensional $\mRPC$ closure error by the Verblunsky coefficients near the truncation level; this directly yields exactness on rational Bernstein--Szeg\H{o} densities, and both properties extend to $d$-dimensional tensor-product laws. Whenever $c$ is the moment sequence of a probability measure $\mu$ on $\T^d$ with $\Tcal_N(c)\succ 0$, Proposition~\ref{lem:closure_proj} and the orthogonality of the projection $\Pi_m^c$ with respect to $\langle\cdot,\cdot\rangle_c$ yield the residual representation
\begin{equation}\label{eq:closure_residual}
    c_m - \Ecal_m(c)
    = \big\langle z^{m^{(1)}},\, z^{-m^{(2)}} \big\rangle_c - \big\langle \Pi_m^c z^{m^{(1)}},\, \Pi_m^c z^{-m^{(2)}} \big\rangle_c
    = \big\langle (I - \Pi_m^c)z^{m^{(1)}},\, (I - \Pi_m^c)z^{-m^{(2)}} \big\rangle_c,
    \qquad m \in \Scal_{N,S}.
\end{equation}

For $d=1$, let $\mu$ be a probability measure on $\T$ with infinite support and moments $c$, and let $(\Phi_k)_{k\ge 0}$ denote its monic orthogonal polynomials in $L^2(\T,\mu)$, $\varphi_k = \Phi_k / \|\Phi_k\|_c$ the orthonormal polynomials, and $\Phi_k^*(z) = z^k\overline{\Phi_k(1/\bar z)}$ the reversed polynomials. Multiplication by $z$ is unitary in $\langle\cdot,\cdot\rangle_c$, $\langle z^j, \Phi_k\rangle_c = 0$ for $0 \le j \le k-1$, and the Verblunsky coefficients $\varpi_k \in \D := \{\zeta\in\C : |\zeta| < 1\}$ are defined by the Szeg\H{o} recursion
\begin{equation}\label{eq:szego_rec}
  \Phi_{k+1}(z) = z\,\Phi_k(z) - \overline{\varpi_k}\,\Phi_k^*(z), \qquad k \ge 0,
\end{equation}
with $\|\Phi_k^*\|_c^2 = \|\Phi_k\|_c^2 = \prod_{i<k}(1-|\varpi_i|^2)$ nonincreasing in $k$. By Verblunsky's theorem, $(\varpi_k)_{k\ge 0}\in\D^{\N_0}$ parametrizes $\mu$ bijectively, with $\varpi_0,\dots,\varpi_{n-1}$ determined by $c_0,\dots,c_n$ and $\varpi_k$ representing the partial correlation between modes at lag $k+1$ given the intermediate modes.

The next lemma and theorem show that the closure residual \eqref{eq:closure_residual} across the window $I_m$ is controlled by the Verblunsky coefficients near the truncation level.

\begin{Lemma}\label{lem:verbl_general}
Let $\mu$ be a probability measure on $\T$ with infinite support, moments $c$, orthonormal polynomials $(\varphi_k)_{k\ge 0}$, and Verblunsky coefficients $(\varpi_k)_{k\ge 0}$. For $r \ge 0$, let $\Pi$ be the orthogonal projection onto $\Span\{z^j : |j| \le r\}$ in $L^2(\T,\mu)$. Then for all integers $a \ge a' \ge r + 1$,
\[
\big|\big\langle(I-\Pi)z^{a},\,(I-\Pi)z^{-a'}\big\rangle_c\big|
\le \sum_{k=2r+1}^{a+r}\big|\langle\varphi_k,z^{a+r}\rangle_c\big|\sum_{j=k}^{k+a'-r-1}|\varpi_j|
\le (a'-r)\Big(\sum_{j=2r+1}^{a+a'-1}|\varpi_j|^2\Big)^{1/2}.
\]
\end{Lemma}

\begin{proof}
For any $k \ge 0$ and $b \ge 1$, set $J_k(b) := \langle z^{-b}, \Phi_k\rangle_c$. Unitarity of multiplication by $z$ and \eqref{eq:szego_rec} give $J_k(b) = \langle z^{1-b}, z\Phi_k\rangle_c = J_{k+1}(b-1) + \overline{\varpi_k}\langle z^{1-b}, \Phi_k^*\rangle_c$. Iterating $b$ times and using $J_{k+b}(0) = \langle 1, \Phi_{k+b}\rangle_c = 0$ (since $k+b \ge 1$) yields $J_k(b) = \sum_{i=0}^{b-1}\overline{\varpi_{k+i}}\langle z^{1-b+i}, \Phi_{k+i}^*\rangle_c$. Since $|\langle z^{1-b+i}, \Phi_{k+i}^*\rangle_c| \le \|\Phi_{k+i}^*\|_c = \|\Phi_{k+i}\|_c \le \|\Phi_k\|_c$, dividing by $\|\Phi_k\|_c$ gives $|\langle z^{-b}, \varphi_k\rangle_c| \le \sum_{j=k}^{k+b-1}|\varpi_j|$.

Next, multiplication by $z^r$ is unitary and maps $\Span\{z^j : |j| \le r\}$ onto $\Span\{1,\dots,z^{2r}\} = \Span\{\varphi_0,\dots,\varphi_{2r}\}$, conjugating $\Pi$ into the orthogonal projection $P$ onto $\Span\{\varphi_0,\dots,\varphi_{2r}\}$. Setting $b := a' - r \ge 1$ and expanding $(I-P)z^{a+r} = \sum_{k=2r+1}^{a+r}\langle\varphi_k, z^{a+r}\rangle_c\,\varphi_k$ (as $a + r \ge 2r + 1$), we obtain
\[
\big\langle(I-\Pi)z^{a},\,(I-\Pi)z^{-a'}\big\rangle_c
= \big\langle(I-P)z^{a+r},\,z^{-b}\big\rangle_c
= \sum_{k=2r+1}^{a+r}\overline{\langle\varphi_k,z^{a+r}\rangle_c}\;\overline{\langle z^{-b},\varphi_k\rangle_c}.
\]
Inserting the bound on $|\langle z^{-b}, \varphi_k\rangle_c|$ yields the first inequality. Applying the Cauchy--Schwarz inequality with $\sum_{k=2r+1}^{a+r}|\langle\varphi_k, z^{a+r}\rangle_c|^2 \le \|z^{a+r}\|_c^2 = 1$ and $(\sum_{j=k}^{k+b-1}|\varpi_j|)^2 \le b\sum_{j=k}^{k+b-1}|\varpi_j|^2$---each index $j \le a+r+b-1 = a+a'-1$ appearing for at most $b$ values of $k$---yields the second.
\end{proof}

By Proposition~\ref{lem:closure_proj}, $|c_{-m} - \Ecal_{-m}(c)| = |c_m - \Ecal_m(c)|$ and $r_{-m} = r_m$, so for $m \in \Scal_{N,S}$ it suffices to consider $m > 0$. By \eqref{eq:rm_bounds}, $m^{(1)} \ge m^{(2)} \ge r_m + 1$, with $m^{(1)} + r_m = N$, $m^{(2)} - r_m = m - N$, $m^{(1)} + m^{(2)} - 1 = m - 1$, and $2r_m + 1 = 2N - 2\lceil m/2\rceil + 1 \ge 2N - m$. Applying Lemma~\ref{lem:verbl_general} to \eqref{eq:closure_residual} with $a = m^{(1)}$, $a' = m^{(2)}$, and $r = r_m$ immediately yields the following bound.

\begin{Thm}\label{thm:verblunsky}
Let $d=1$, $N\ge S\ge1$, and let $\mu$ be a probability measure on $\T$ with infinite support and moments $c$. For every $m\in\Scal_{N,S}$,
\begin{equation}\label{eq:verbl_bound}
  |c_m-\Ecal_m(c)|
  \le \sum_{k=2r_m+1}^{N}\big|\langle\varphi_k,z^N\rangle_c\big|\sum_{j=k}^{k+|m|-N-1}|\varpi_j|
  \le (|m| - N)\Big(\sum_{j=2r_m+1}^{|m|-1}|\varpi_j|^2\Big)^{1/2},
\end{equation}
where the summation indices satisfy $2N - |m| \le 2r_m + 1 \le N \le |m| - 1$.
\end{Thm}

Theorem~\ref{thm:verblunsky} implies immediately that $\T$-$\mRPC$ is exact at frequency $m$ whenever $\varpi_j = 0$ for all $j \ge 2r_m + 1$. By the Bernstein--Szeg\H{o} theorem \cite[Thm.~1.7.8]{zbMATH02134205}, probability measures on $\T$ with infinite support satisfying $\varpi_k = 0$ for all $k \ge \ell$ ($\ell \ge 1$) are precisely those with rational Bernstein--Szeg\H{o} densities of degree $\ell$,
\begin{equation}\label{eq:bs_density}
    p(\theta) = \frac{\sigma_0^2}{\big|\Phi_\ell(e^{i\theta})\big|^2}, \qquad
    \Phi_\ell(z) = z^\ell + \sum_{j=0}^{\ell-1} a_j z^j = \prod_{j=1}^\ell (z - \zeta_j),
\end{equation}
where $\zeta_1, \dots, \zeta_\ell \in \D$ and $\sigma_0 > 0$ normalizes $c_0 = (2\pi)^{-1}\int_{\T} p(\theta)\,d\theta = 1$ (including factors with $\zeta_j = 0$ when $\varpi_k$ already vanishes below $\ell$). When $\ell = 1$ with $\zeta_1 = \rho e^{i\phi}$ ($\rho \in [0,1)$) and $\sigma_0^2 = 1 - \rho^2$, \eqref{eq:bs_density} is the Poisson kernel $p(\theta) = (1 - \rho^2)/(1 - 2\rho\cos(\theta - \phi) + \rho^2)$, which has $|\varpi_0| = \rho$, $\varpi_k = 0$ for $k \ge 1$, and $|c_n| = \rho^{|n|}$.

\begin{Prop}\label{prop:bs_exactness}
Let $d = 1$, $N \ge S \ge 1$, and $L = N - S$, and let $c = (c_n)_{n \in \Z}$ be the moment sequence of a Bernstein--Szeg\H{o} density $p$ of degree $\ell \ge 1$ of the form \eqref{eq:bs_density}.
\begin{enumerate}[(i)]
    \item For any exterior index $m \in \Scal_{N,S}$, if $\ell \le 2r_m + 1$, then
    \begin{equation}\label{eq:bs_single_exact}
        \Ecal_m(c) = c_m.
    \end{equation}
    \item In particular, if $\ell \le 2\lfloor L/2 \rfloor + 1$, then \eqref{eq:bs_single_exact} holds simultaneously for all $m \in \Scal_{N,S}$.
\end{enumerate}
\end{Prop}

\begin{proof}
Set $\tilde\Phi_\ell^*(z) := \prod_{j=1}^\ell (1 - \overline{\zeta_j} z)$, which has no zeros on $|z| \le 1$. Since $|\Phi_\ell(z)|^2 = z^{-\ell}\Phi_\ell(z)\tilde\Phi_\ell^*(z)$ on $|z| = 1$, substituting $z = e^{i\theta}$ into \eqref{eq:sesquilinear_def} and applying Cauchy's theorem gives
\begin{equation}\label{eq:bs_orth}
    \big\langle z^j,\, z^{k-\ell}\Phi_\ell \big\rangle_c
    = \frac{\sigma_0^2}{2\pi i} \oint_{|z|=1} \frac{z^{k - 1 - j}}{\tilde\Phi_\ell^*(z)} \, dz = 0,
    \qquad \forall\, k \ge \ell,\ j \le k - 1.
\end{equation}
By uniqueness of monic OPUC for $p\,d\theta/(2\pi)$, the $k$-th monic orthogonal polynomial in \eqref{eq:szego_rec} is $\Phi_k(z) = z^{k-\ell}\Phi_\ell(z)$ for every $k \ge \ell$ (confirming in particular that $\Phi_\ell$ in \eqref{eq:bs_density} is the $\ell$-th monic orthogonal polynomial). Comparing $\Phi_{k+1}(z) = z\Phi_k(z)$ with \eqref{eq:szego_rec} yields $\varpi_k = 0$ for all $k \ge \ell$. Whenever $\ell \le 2r_m + 1$, all Verblunsky coefficients in \eqref{eq:verbl_bound} vanish, proving~\textup{(i)}; part~\textup{(ii)} follows since $r_m \ge \lfloor L/2\rfloor$ on $\Scal_{N,S}$.
\end{proof}

From a matrix perspective, taking $k = \ell$ in \eqref{eq:bs_orth} yields $\langle z^j, \Phi_\ell\rangle_c = 0$ for all $j \le \ell - 1$, which is equivalent to the $\ell$-step autoregressive recurrence $c_n = -\sum_{j=0}^{\ell-1} \overline{a_j} c_{n - \ell + j}$ for all $n \ge 1$. Iterating this recurrence $m^{(1)} - r_m$ times for $m > N$ shows that when $\ell \le 2r_m + 1$, $g_{1,m}(c)$ lies in the span of the last $\ell$ columns of $G_m(c)$, so $G_m(c)^{-1}$ propagates the recurrence to $c_m$ without error.

More generally, Theorem~\ref{thm:verblunsky} and the Poisson kernel witness separate $\T$-$\mRPC$ from Fourier truncation on classes of laws defined by Verblunsky decay.

\begin{Coro}\label{coro:verbl_class}
Let $0\le\rho_0<1$, let $(\varepsilon_j)_{j\ge1}$ be non-negative, and let $\Ccal(\rho_0,\varepsilon)$ be the set of probability measures on $\T$ with infinite support satisfying $|\varpi_0|\le\rho_0$ and $|\varpi_j|\le\varepsilon_j$ for $j\ge1$. For every $m\in\Scal_{N,S}$,
\[
\sup_{\Ccal(\rho_0,\varepsilon)}|c_m-\Ecal_m(c)|\le(|m|-N)\Big(\sum_{j=2r_m+1}^{|m|-1}\varepsilon_j^2\Big)^{1/2},
\qquad
\sup_{\Ccal(\rho_0,\varepsilon)}|c_m|\ge\rho_0^{|m|}.
\]
\end{Coro}

\begin{proof}
The first inequality is \eqref{eq:verbl_bound}; the second is attained by the degree-$1$ Poisson kernel with $\rho = \rho_0$.
\end{proof}

\begin{remark}\label{rem:minimax}
The zero closure incurs the error $|c_m|$, which is minimax optimal up to constants over $C^{r+1}$ smoothness classes: $p_\pm(\theta)=1\pm2\delta\cos(m\theta)$ share the same moments on $B_N$ while $c_m[p_\pm]=\pm\delta$, with $\delta\asymp(1+|m|)^{-(r+1)}$ compatible with bounded $\|p_\pm\|_{C^{r+1}}$. Corollary~\ref{coro:verbl_class} shows that the comparison is reversed on Verblunsky-decay classes containing sharply peaked laws of rational type. Heuristically, the decay of $\varpi_j$ is governed by the regularity of $1/p$ and that of $c_j$ by the regularity of $p$, so that $\mRPC$ is most advantageous on peaked densities and least on densities with deep minima.
\end{remark}

Although OPUC has no direct multivariable parametrization, both the Verblunsky error bound and Bernstein--Szeg\H{o} exactness extend to tensor-product laws in arbitrary dimension $d \ge 1$.

\begin{Coro}\label{coro:bs_tensor}
Let $d\ge1$, $N\ge S\ge1$, and $p(\theta)=\prod_{\alpha=1}^dp_\alpha(\theta_\alpha)$ with moment sequence $c$, where each $p_\alpha$ has infinite support on $\T$ and Verblunsky coefficients $(\varpi^{(\alpha)}_j)_{j\ge0}$. For $m\in\Scal_{N,S}$, set $A_m := \{\alpha : |m^{(2)}_\alpha| \ge r_m + 1\}$.
\begin{enumerate}[(i)]
    \item The closure error satisfies
    \[
    |c_m-\Ecal_m(c)| \le \sum_{\alpha\in A_m}\big(|m^{(2)}_\alpha|-r_m\big)\Big(\sum_{j=2r_m+1}^{|m_\alpha|-1}|\varpi^{(\alpha)}_j|^2\Big)^{1/2}.
    \]
    \item In particular, if each $p_\alpha$ is a Bernstein--Szeg\H{o} density of degree $\ell_\alpha$ and $\ell_\alpha \le 2r_m + 1$ for every $\alpha \in A_m$ (hence whenever $\max_{1\le\alpha\le d}\ell_\alpha \le 2r_m + 1$), then $\Ecal_m(c) = c_m$. Consequently, $\Ecal_m(c) = c_m$ for all $m \in \Scal_{N,S}$ whenever $\max_{1\le\alpha\le d}\ell_\alpha \le 2\lfloor(N-S)/2\rfloor + 1$.
\end{enumerate}
\end{Coro}

\begin{proof}
Writing $c^{(\alpha)}$ for the moments of $p_\alpha$, tensor factorization of $G_m(c)$, $g_{1,m}(c)$, and $g_{2,m}(c)$ on $I_m = [-r_m, r_m]^d$ yields $c_m = \prod_{\alpha=1}^d c^{(\alpha)}_{m_\alpha}$ and $\Ecal_m(c) = \prod_{\alpha=1}^d e_\alpha$ with $e_\alpha := \langle\Pi_\alpha z^{m^{(1)}_\alpha}, \Pi_\alpha z^{-m^{(2)}_\alpha}\rangle_{c^{(\alpha)}}$, where $\Pi_\alpha$ is the orthogonal projection onto $\Span\{z^j : |j| \le r_m\}$ in $L^2(\T, p_\alpha\,d\theta/2\pi)$. Since $|c^{(\alpha)}_{m_\alpha}|, |e_\alpha| \le 1$, telescoping the product gives $|c_m - \Ecal_m(c)| \le \sum_{\alpha=1}^d |c^{(\alpha)}_{m_\alpha} - e_\alpha|$. For $\alpha \notin A_m$, $|-m^{(2)}_\alpha| \le r_m$ implies $(I-\Pi_\alpha)z^{-m^{(2)}_\alpha} = 0$, so $c^{(\alpha)}_{m_\alpha} - e_\alpha = 0$ by \eqref{eq:closure_residual}. For $\alpha \in A_m$, we have $|m^{(1)}_\alpha| \ge |m^{(2)}_\alpha| \ge r_m + 1$; using Hermitian symmetry $|c^{(\alpha)}_{m_\alpha} - e_\alpha| = |c^{(\alpha)}_{|m_\alpha|} - \langle\Pi_\alpha z^{|m^{(1)}_\alpha|}, \Pi_\alpha z^{-|m^{(2)}_\alpha|}\rangle_{c^{(\alpha)}}|$ when $m_\alpha < 0$, Lemma~\ref{lem:verbl_general} with $a = |m^{(1)}_\alpha|$, $a' = |m^{(2)}_\alpha|$, and $r = r_m$ (so $a + a' - 1 = |m_\alpha| - 1$) proves~\textup{(i)}. Part~\textup{(ii)} follows immediately since $\varpi^{(\alpha)}_j = 0$ for all $j \ge \ell_\alpha$.
\end{proof}

\subsection{Stationary states and long-time behavior}\label{subsec:longtime}

We next study stationary states and long-time relaxation of the closed dynamics, beginning with how Bernstein--Szeg\H{o} laws arise as invariant densities of \eqref{eq:sde_exact} on $\T$. For $d=1$, let $b\in C^{r+1}(\T)$ and $\nu\in C^{r+2}(\T)$ satisfy $\nu>0$ (which holds in particular under Assumptions~\ref{asm:drift}--\ref{asm:diff}). By Appendix~\ref{app:pos_smooth}, the stationary Fokker--Planck equation
\begin{equation}\label{eq:stat_fp_1d}
  \partial_\theta^2(\nu p_\infty)-\partial_\theta(bp_\infty)=0 \qquad\text{on }\T
\end{equation}
admits a unique normalized positive solution $p_\infty$, and a normalized density $p\in C^2(\T)$ solves \eqref{eq:stat_fp_1d} if and only if
\begin{equation}\label{eq:stat_flux_1d}
  \partial_\theta(\nu p)-bp\ \text{ is constant on }\T.
\end{equation}

\begin{Prop}\label{prop:bs_sde}
Let $d=1$.
\begin{enumerate}[(i)]
    \item Let $b\in C^{r+1}(\T)$ and $\nu\in C^{r+2}(\T)$ with $\nu>0$, and let $p$ be a degree-$\ell$ Bernstein--Szeg\H{o} density in \eqref{eq:bs_density}. Then $p = p_\infty$ in \eqref{eq:stat_fp_1d} if and only if there exist $0 < \omega\in C^{r+2}(\T)$ and $J\in\R$ such that
    \begin{equation}\label{eq:bs_sde_form}
        \nu(\theta)=\omega(\theta)\,\big|\Phi_\ell(e^{i\theta})\big|^2,
        \qquad
        b(\theta)=\big(\partial_\theta\omega(\theta)+J\big)\,\big|\Phi_\ell(e^{i\theta})\big|^2,
        \qquad\theta\in\T.
    \end{equation}
    \item If $(b,\nu)$ satisfies Assumptions~\ref{asm:drift}--\ref{asm:diff} with invariant density $p_\infty$, then for every $\varepsilon>0$ there exist $\ell\ge1$ and $(\tilde b, \tilde\nu)$ of the form \eqref{eq:bs_sde_form}, satisfying Assumptions~\ref{asm:drift}--\ref{asm:diff} with degree-$\ell$ Bernstein--Szeg\H{o} invariant density $\tilde p$, such that
    \begin{equation}\label{eq:bs_sde_dense}
        \|\tilde b-b\|_{C^{r+1}(\T)}+\|\tilde\nu-\nu\|_{C^{r+2}(\T)}+\|\tilde p-p_\infty\|_{C^{r+2}(\T)} \le \varepsilon.
    \end{equation}
\end{enumerate}
\end{Prop}

\begin{proof}
For~(i), if \eqref{eq:bs_sde_form} holds, then $\nu p = \sigma_0^2\omega$ and $bp = \sigma_0^2(\partial_\theta\omega + J)$, so $\partial_\theta(\nu p) - bp = -\sigma_0^2 J$ is constant and uniqueness gives $p = p_\infty$. Conversely, if $p = p_\infty$, setting $\omega := \nu/|\Phi_\ell(e^{i\theta})|^2 \in C^{r+2}(\T)$ gives $\omega > 0$ and $\nu p = \sigma_0^2\omega$, so \eqref{eq:stat_flux_1d} yields $bp = \sigma_0^2(\partial_\theta\omega + J)$ for some $J\in\R$, proving \eqref{eq:bs_sde_form}.

For~(ii), \eqref{eq:stat_flux_1d} implies $\nu p_\infty \in C^{r+2}(\T)$, hence $p_\infty, 1/p_\infty \in C^{r+2}(\T)$ since $\nu, p_\infty > 0$. Let $F_\ell$ be the order-$\ell$ Fej\'er mean of $1/p_\infty$. Then $F_\ell \ge \min_\T(1/p_\infty) > 0$ is a trigonometric polynomial of degree at most $\ell$ satisfying
\begin{equation}\label{eq:fejer_conv}
    \big\|F_\ell-1/p_\infty\big\|_{C^{r+2}(\T)}\to0 \qquad\text{as }\ell\to\infty.
\end{equation}
By the Fej\'er--Riesz theorem, $F_\ell$ is a positive multiple of $|\Phi_\ell(e^{i\theta})|^2$ for a monic polynomial $\Phi_\ell$ of degree $\ell$ with all zeros in $\mathbb{D}$, where a power of $z$ is included in $\Phi_\ell$ when the degree of $F_\ell$ is smaller than $\ell$. Consequently, the normalization $\tilde p := ((2\pi)^{-1}\int_\T F_\ell^{-1}\,d\theta)^{-1}F_\ell^{-1}$ is of the form \eqref{eq:bs_density} and $\|\tilde p - p_\infty\|_{C^{r+2}(\T)} \to 0$. Setting $g := p_\infty/\tilde p > 0$, $\tilde b := gb$, and $\tilde\nu := g\nu$, we have $\partial_\theta(\tilde\nu\tilde p) - \tilde b\tilde p = \partial_\theta(\nu p_\infty) - bp_\infty = \mathrm{const}$, so $\tilde p$ is invariant for $(\tilde b, \tilde\nu)$. Finally, $\|g-1\|_{C^{r+2}(\T)}\to0$ as $\ell\to\infty$, and since $\tilde b-b=(g-1)\,b$ and $\tilde\nu-\nu=(g-1)\,\nu$, the Leibniz rule gives
    \[
    \|\tilde b-b\|_{C^{r+1}(\T)}+\|\tilde\nu-\nu\|_{C^{r+2}(\T)}
    \le2^{r+2}\big(\|b\|_{C^{r+1}(\T)}+\|\nu\|_{C^{r+2}(\T)}\big)
    \|g-1\|_{C^{r+2}(\T)} .
    \]
    By Lemma~\ref{lem:fourier_trunc}(i), $\|\tilde\nu-\nu\|_{\ell^1}\le2^{r+2}\kappa_1\|\tilde\nu-\nu\|_{C^{r+2}(\T)}\to0$, so for $\ell$ sufficiently large $\tilde\nu$ also satisfies
    \eqref{eq:cont_osc_small} and \eqref{eq:bs_sde_dense} holds.
\end{proof}

Proposition~\ref{prop:bs_sde}\textup{(i)} describes all coefficients on $\T$ whose invariant density is a Bernstein--Szeg\H{o} density. In the proof of~\textup{(ii)}, the coefficients $\tilde b$ and $\tilde\nu$ are obtained from $b$ and $\nu$ by multiplication with the same positive function $g$, which amounts to a time change of the diffusion. Every admissible SDE \eqref{eq:sde_exact} on $\T$ is therefore, up to a time change arbitrarily close to the identity, an SDE whose invariant density is a Bernstein--Szeg\H{o} density.

We now turn to the stationary states and long-time behavior of the discrete scheme \eqref{eq:mRPC_scheme} in arbitrary dimension $d \ge 1$, writing it as $\hat c^{\,k+1}=\hat c^{\,k}+h\,\Fcal_N(\hat c^{\,k})$ with $\Fcal_N(\hat c):=\big((\Fcal_b+\Fcal_\sigma)\Ext_N\hat c\big)\big|_{B_N}$ and $\Fcal_b, \Fcal_\sigma$ from Section~\ref{subsec:time_disc}.

\begin{Prop}\label{prop:fixed_points}
For every closure map $\Ecal$ and every $h>0$, an array $\hat c\in\Dcal(\Ecal)$ is a fixed point of \eqref{eq:mRPC_scheme} if and only if $\Fcal_N(\hat c)=0$, i.e., if and only if it is an equilibrium of the semi-discrete system $\dot{\hat c}=\Fcal_N(\hat c)$. In particular, if $b_S = b$, $\nu_S = \nu$, and $c$ is the moment sequence of a strictly positive invariant density $p_\infty$ satisfying $\Ecal_m(c) = c_m$ for all $m\in\Scal_{N,S}$, then $c|_{B_N}\in\Dcal(\Ecal)$ is an exact fixed point of \eqref{eq:mRPC_scheme}.
\end{Prop}

\begin{proof}
Clearly $\hat c = \hat c + h\Fcal_N(\hat c)$ if and only if $\Fcal_N(\hat c) = 0$. When $p_\infty > 0$, $b_S=b$, $\nu_S=\nu$, and $\Ecal_m(c)=c_m$ on $\Scal_{N,S}$, Parseval's identity gives $c|_{B_N}\in\Dcal(\Ecal)$ and stationarity of $p_\infty$ gives $\Fcal_N(c|_{B_N}) = ((\Fcal_b+\Fcal_\sigma)c)|_{B_N} = 0$.
\end{proof}

The same holds for IMEX or exponential Euler steps in which the diagonal part $-(n^\top\nu_0n)\hat c_n$ is treated implicitly or exactly. The stationary bias of such schemes is thus purely a closure (and coefficient truncation) bias. Specializing now to $\T^d$-$\mRPC$, we next prove exponential convergence to equilibria on which the closure is exact, and bound the stationary bias near general equilibria. Set $S_2:=\max\{|s|_2:\ |s|_\infty\le S\}\le\sqrt d\,S$, and for the positive invariant density $p_\infty$ of \eqref{eq:sde_exact}, let $(C_{\mathrm{sh}},\delta_*)$ and $(C_2,\delta_2)$ be the constants of Proposition~\ref{prop:stable_error} and Lemma~\ref{lem:weighted_lip} (with $s=2$) for the class $\Mcal(\min_{\T^d} p_\infty, \max_{\T^d} p_\infty, \|p_\infty\|_{C^{r+1}(\T^d)})$.

\begin{Prop}\label{prop:exp_conv}
Let Assumptions~\ref{asm:diff} and~\ref{asm:cfl} hold with $b_S=b$ and $\nu_S=\nu$, let $c$ be the moment sequence of the invariant density $p_\infty$ of \eqref{eq:sde_exact}, and assume that $\Ecal_m(c)=c_m$ for all $m\in\Scal_{N,S}$, as in Proposition~\ref{prop:bs_exactness} and Corollary~\ref{coro:bs_tensor}. If
\begin{equation}\label{eq:kappa_cond}
  \kappa:=\big(1+4dC_2\big)\Big((1+S_2)^2\,\theta_0+(1+S_2)\frac{\|b\|_{\ell^1}}{\lambda_0}\Big)<1 ,
\end{equation}
then every trajectory of \eqref{eq:mRPC_scheme} with Hermitian $\hat c^{\,0}$, $\hat c^{\,0}_0=1$ and $\delta_N(c,\hat c^{\,0})<\delta_2$ satisfies
\[
\delta_N(c,\hat c^{\,k})\le\big(1-h(1-\kappa)\lambda_0\big)^k\,\delta_N(c,\hat c^{\,0})\le e^{-(1-\kappa)\lambda_0t_k}\,\delta_N(c,\hat c^{\,0}),\qquad k\ge0 .
\]
\end{Prop}

\begin{Prop}\label{prop:stat_bias}
Let Assumptions~\ref{asm:diff} and~\ref{asm:cfl} hold with $b_S=b$ and $\nu_S=\nu$, let $c$ be the moment sequence of the invariant density $p_\infty$, and set
\[
\eta_\infty=\sum_{m\in\Scal_{N,S}}|\Ecal_m(c)-c_m|,\qquad \Gamma_N=dN^2\|\nu\|_{\ell^1}+\sqrt d\,N\|b\|_{\ell^1},\qquad \kappa_0=\theta_0+\frac{\|b\|_{\ell^1}}{\lambda_0}.
\]
\begin{enumerate}[(i)]
\item If \eqref{eq:kappa_cond} holds and $\Gamma_N\eta_\infty<(1-\kappa)\lambda_0\delta_2$, the scheme has a fixed point $\hat c^{\,*}$ with $\delta_N(c,\hat c^{\,*})\le\Gamma_N\eta_\infty/((1-\kappa)\lambda_0)$.
\item If $(1+C_{\mathrm{sh}})\kappa_0<1$, every fixed point with $\delta_N(c,\hat c^{\,*})<\delta_*$ satisfies
\[
\delta_N(c,\hat c^{\,*})\le\frac{\kappa_0}{1-(1+C_{\mathrm{sh}})\kappa_0}\,\eta_\infty .
\]
\end{enumerate}
\end{Prop}

The proofs of Propositions~\ref{prop:exp_conv} and~\ref{prop:stat_bias} are given in Appendix~\ref{app:mrpc_proofs}. Since $\eta_\infty \le C_\eta N^{-q}$ by Proposition~\ref{prop:closure_error}, the smallness hypothesis in Proposition~\ref{prop:stat_bias}\textup{(i)} holds automatically for large $N$; in one dimension, Theorem~\ref{thm:verblunsky} further yields $\eta_\infty \le 2\sum_{l=1}^S l(\sum_{j=N-l}^{N+l-1}|\varpi_j^\infty|^2)^{1/2}$ in terms of the Verblunsky coefficients $\varpi_j^\infty$ of $p_\infty$. Conditions \eqref{eq:kappa_cond} and $(1+C_{\mathrm{sh}})\kappa_0<1$ require the drift to be small compared with the diffusion; the experiments of Section~\ref{subsec:num_bs} show exponential convergence well beyond this regime.

\begin{remark}\label{rem:bs_stat}
Since the fixed points of the explicit Euler scheme \eqref{eq:mRPC_scheme} are the equilibria of the semi-discrete closed system for every closure (Proposition~\ref{prop:fixed_points}), the stationary limit of \eqref{eq:mRPC_scheme} carries no time-discretization bias, in contrast to Euler--Maruyama discretizations of \eqref{eq:sde_exact}; what distinguishes $\T^d$-$\mRPC$ at Bernstein--Szeg\H{o} equilibria and their tensor products (Proposition~\ref{prop:bs_exactness} and Corollary~\ref{coro:bs_tensor}) is the absence of closure bias ($\eta_\infty = 0$), so that trajectories converging into the $\delta_*$-neighborhood of $c$ recover the exact invariant moments. Explicit finite-bandwidth diffusions with such invariant densities arise on $\T$ from \eqref{eq:bs_sde_form} with a trigonometric polynomial $\omega>0$, and in higher dimensions via coupled tensor-product constructions as in Section~\ref{subsec:num_bs}.
\end{remark}

\begin{remark}\label{rem:kuramoto}
The exactness class has a natural physical instance. For the mean-field Kuramoto model of identical noisy phase oscillators \cite{zbMATH03890953}, the law of one phase solves
$d\theta_t=\big(\omega+K\,\mathrm{Im}(Z_te^{-i\theta_t})\big)dt+\sqrt{2D}\,dW_t$ with $Z_t=\E[e^{i\theta_t}]=c_{-1}(t)$, and its moments satisfy
\[
\dot c_n=-(in\omega+Dn^2)\,c_n-\tfrac{nK}{2}\big(Z\,c_{n+1}-\overline Z\,c_{n-1}\big),\qquad n\in\Z ,
\]
a hierarchy of bandwidth one that is nonlinear through $Z$, and therefore outside the linear setting of Sections~\ref{sec:main}--\ref{Conver}. For $D=0$ and $c_n=\alpha^n$, $n\ge0$, with $|\alpha|<1$, one has $Z=\bar\alpha$ and the right-hand side equals $n\alpha^{n-1}\dot\alpha$ with $\dot\alpha=\alpha\big(-i\omega+\tfrac K2(1-|\alpha|^2)\big)$: the Poisson kernels form an invariant family, the Ott--Antonsen manifold \cite{zbMATH06427760}. Poisson kernels are Bernstein--Szeg\H{o} densities of degree one, on which $\mRPC$ is exact for every window (Proposition~\ref{prop:bs_exactness}), so the semi-discrete closed $\mRPC$ system with $N\ge1$ coincides with the exact hierarchy on this family and reproduces the Ott--Antonsen dynamics exactly. The zero closure replaces $c_{N+1}=\alpha^{N+1}$ by $0$, an error that is large in the strongly synchronized regime $|\alpha|\to1$. For $D>0$, the closure error is controlled by Theorem~\ref{thm:verblunsky} through the Verblunsky coefficients $\varpi_j$, $j\ge1$, which vanish on the Ott--Antonsen manifold.
\end{remark}

\subsection{Local maximum-determinant characterization and comparison with the Burg closure}\label{subsec:local_entropy}

We next characterize the $\T^d$-$\mRPC$ map on arbitrary positive definite moment arrays as an index-wise local maximum-determinant completion, and compare it with the global Burg closure of Example~\ref{ex:burg}. Using the local Gram matrix $G_m(c)$ and vectors $g_{1,m}(c), g_{2,m}(c)$ from \eqref{eq:Gm_def}--\eqref{eq:g2m_def}, we begin with the local variational and positivity properties for each shell index $m \in \Scal_{N,S}$.

\begin{Prop}
\label{prop:schur_center}
Let $N \ge S \ge 1$, and let $c = (c_n)_{n \in B_N}$ be Hermitian with $\Tcal_N(c) \succ 0$. For each $m \in \Scal_{N,S}$ and $x \in \C$, define the augmented local Gram matrix on $I_m \cup \{m^{(1)}, -m^{(2)}\}$ and residual variances by
\begin{equation}
\label{eq:local_gram_aug}
M_m(x) =
\begin{pmatrix}
G_m(c) & g_{1,m}(c) & g_{2,m}(c) \\
g_{1,m}(c)^* & c_0 & x \\
g_{2,m}(c)^* & \bar{x} & c_0
\end{pmatrix},
\qquad
\sigma_{j,m}^2 = c_0 - g_{j,m}(c)^* G_m(c)^{-1} g_{j,m}(c)
\quad (j=1,2).
\end{equation}
Then $\sigma_{1,m},\sigma_{2,m}>0$, and:
\begin{enumerate}[(i)]
    \item For every $x \in \C$,
    \begin{equation}
    \label{eq:schur_det}
    \det M_m(x)
    = \det G_m(c)\,\bigl(\sigma_{1,m}^2 \sigma_{2,m}^2
    - |x - \Ecal_m(c)|^2\bigr);
    \end{equation}
    hence $M_m(x) \succeq 0$ (resp.\ $M_m(x) \succ 0$) if and only if $|x - \Ecal_m(c)| \le \sigma_{1,m}\sigma_{2,m}$ (resp.\ $< \sigma_{1,m}\sigma_{2,m}$), and in particular $M_m(\Ecal_m(c)) \succ 0$.
    \item $x = \Ecal_m(c)$ is the unique maximizer of $\log\det M_m(x)$ over $\{x \in \C : M_m(x) \succ 0\}$.
    \item Whenever $M_m(x)\succ0$, $\big[M_m(x)^{-1}\big]_{m^{(1)},-m^{(2)}} = 0$ if and only if $x=\Ecal_m(c)$.
\end{enumerate}
\end{Prop}

\begin{proof}
Since $|m^{(1)}|_\infty + |m^{(2)}|_\infty = |m|_\infty \ge N + 1$ and $r_m = N - |m^{(1)}|_\infty$, we have $|m^{(1)}|_\infty \ge |m^{(2)}|_\infty \ge r_m + 1$; together with $m = m^{(1)} + m^{(2)} \neq 0$, this ensures that the indices in $I_m \cup \{m^{(1)}, -m^{(2)}\}$ are distinct. For $u_1 = m^{(1)}$ and $u_2 = -m^{(2)}$, any two indices in $I_m \cup \{u_j\}$ have $\ell^\infty$-distance at most $r_m + |u_j|_\infty \le N$, so a shift embeds $I_m \cup \{u_j\}$ into $\{0,\dots,N\}^d$. Thus $\begin{psmallmatrix} G_m(c) & g_{j,m}(c) \\ g_{j,m}(c)^* & c_0 \end{psmallmatrix}$ is, up to permutation, a principal submatrix of $\Tcal_N(c) \succ 0$, whence $G_m(c) \succ 0$ and its Schur complements satisfy $\sigma_{j,m}^2 > 0$ ($j=1,2$).

With $A = (g_{1,m}(c),\, g_{2,m}(c))$ and $\Ecal_m(c) = g_{1,m}(c)^* G_m(c)^{-1} g_{2,m}(c)$, the Schur complement of $G_m(c)$ in $M_m(x)$ is
\[
S_m(x)
= \begin{pmatrix} c_0 & x \\ \bar{x} & c_0 \end{pmatrix} - A^* G_m(c)^{-1} A
= \begin{pmatrix}
\sigma_{1,m}^2 & x - \Ecal_m(c) \\
\overline{x - \Ecal_m(c)} & \sigma_{2,m}^2
\end{pmatrix}.
\]
Since $G_m(c) \succ 0$, block elimination yields $\det M_m(x) = \det G_m(c)\det S_m(x)$, proving \eqref{eq:schur_det}, and $M_m(x) \succeq 0$ (resp.\ $\succ 0$) holds if and only if $S_m(x) \succeq 0$ (resp.\ $\succ 0$). As $\sigma_{1,m}, \sigma_{2,m} > 0$, the latter reduces to $\det S_m(x) \ge 0$ (resp.\ $> 0$), giving~(i) and immediately~(ii). Finally, when $M_m(x) \succ 0$, the trailing $2\times 2$ block of $M_m(x)^{-1}$ is $S_m(x)^{-1}$, whose $(1,2)$ entry $-(x - \Ecal_m(c)) / \det S_m(x)$ vanishes if and only if $x = \Ecal_m(c)$, proving~(iii).
\end{proof}

\begin{remark}
\label{rem:schur_local_global}
When $c = c[\mu]|_{B_N}$ consists of the Fourier moments of a positive measure $\mu$ on $\T^d$, the variances in Proposition~\ref{prop:schur_center} are the squared prediction residuals $\sigma_{1,m}^2 = \|(I - \Pi_m^c)z^{m^{(1)}}\|_c^2$ and $\sigma_{2,m}^2 = \|(I - \Pi_m^c)z^{-m^{(2)}}\|_c^2$, so Cauchy--Schwarz applied to \eqref{eq:closure_residual} places $c_m[\mu]$ inside the admissible disk $|x - \Ecal_m(c)| \le \sigma_{1,m}\sigma_{2,m}$. In contrast to the zero closure, which sets $x = 0$ and violates $M_m(0) \succeq 0$ whenever $|\Ecal_m(c)| > \sigma_{1,m}\sigma_{2,m}$, the $\T^d$-$\mRPC$ map always places each shell moment at the center of its local admissible disk, maximizing the local Burg-type log-determinant entropy $\log\det M_m(x)$ purely algebraically. See Section~\ref{subsec:num_osc} for a numerical illustration.
\end{remark}

Parts~\textup{(ii)} and~\textup{(iii)} of Proposition~\ref{prop:schur_center} clarify the relation between $\T^d$-$\mRPC$ and the Burg maximum entropy closure of Example~\ref{ex:burg}; write $\Ecal$ and $\Ecal^{\mathrm B}$ for the two closures, respectively. By Part~\textup{(ii)}, both rest on the same principle, a maximum-determinant completion, applied globally by Burg and index by index by $\mRPC$. Specifically, suppose that the stored moments $c$ admit a Burg density $p_{\mathrm B}=1/\mathcal Q$. For $f\in L^\infty(\T^d)$, let $T(f)=(\widehat f_{i-j})_{i,j\in\Z^d}$. In the Fourier basis, $T(f)$ represents multiplication by $f$, so $T(p_{\mathrm B})^{-1}=T(\mathcal Q)$. Since $\mathcal Q$ has frequencies in $B_N$, for every $m\in\Scal_{N,S}$ we have
\[
  \big[T(p_{\mathrm B})^{-1}\big]_{m^{(1)},-m^{(2)}}
     =\widehat{\mathcal Q}_m=0,
  \qquad
  \big[M_m(\Ecal_m(c))^{-1}\big]_{m^{(1)},-m^{(2)}}=0 .
\]
Because the local Gram matrix $M_m(\Ecal_m^{\mathrm B}(c))$ is a principal submatrix of $T(p_{\mathrm B})$, Proposition~\ref{prop:schur_center}\textup{(iii)} implies that the two predictions agree at $m$ if and only if the inverse of this submatrix retains the indicated zero of $T(p_{\mathrm B})^{-1}$.

This zero-preservation condition holds in one dimension for $S=1$ and odd $N$: then $2r_m+1=N$, the augmented index set $I_m\cup\{m^{(1)},-m^{(2)}\}$ is the full block $\{-r_m-1,\dots,r_m+1\}$, and the center of its positivity disk is the Schur extension of $c_0,\dots,c_N$, which is the Burg value \cite{zbMATH02134205}. Likewise, both closures are exact on Bernstein--Szeg\H{o} densities and their tensor products, Burg up to degree $N$ in each variable and $\mRPC$ up to degree $2\lfloor(N-S)/2\rfloor+1$ (Corollary~\ref{coro:bs_tensor}). Beyond these regimes, however, restricting $T(p_{\mathrm B})$ to a finite submatrix generally does not preserve the zeros of its inverse, and the two closures differ in two respects. First, the Burg closure solves a global convex problem whose evaluation involves integrals of $1/\mathcal Q$ over $\T^d$, whereas $\mRPC$ is explicit. Second, the Burg closure is defined only for arrays admitting a positive denominator $\mathcal Q$, which for $d\ge3$ can fail near smooth densities in the sense of Proposition~\ref{prop:mrpc_burg_comparison}, whereas $\mRPC$ only requires positive definite local Gram matrices.
\begin{Prop}\label{prop:mrpc_burg_comparison}
Let $d\ge3$, let $c=\hat p\in\mathcal M(a,A,M)$ with $c_0=1$, and set $D_N=|B_N|=(2N+1)^d$.
Consider the Hermitian arrays in $\mathbb C^{B_N}$ for which the Burg closure is undefined and
the full mRPC extension on $B_{N+S}$ admits a strictly positive trigonometric polynomial
density. There is $\xi_0\in(0,1)$, independent of $N$, such that for all sufficiently large
$N$ and all $1\le S\le\xi_0N$, the $\ell^\infty(B_N)$-distance from $c|_{B_N}$ to this set
is comparable to $D_N^{-1}$, uniformly in $p$.

\end{Prop}
The proof is given in Appendix~\ref{app:mrpc_proofs}.

% Proposition~\ref{prop:mrpc_burg_comparison} highlights an advantage
% of the local projection approach underlying $\mRPC$. By predicting
% the shell moments directly, $\mRPC$ avoids imposing a prescribed
% form on the underlying density. This flexibility allows $\mRPC$ to
% produce globally realizable extensions even when the Burg closure
% fails to exist. (same as the description above prop 6.16)

\subsection{Extension to sparse index sets}
\label{subsec:sparse_mrpc}

The full box $B_N$ in \eqref{eq:N_def} has cardinality $(2N+1)^d$, which grows rapidly with the dimension $d$. Because the $\T^d$-$\mRPC$ formula \eqref{eq:mRPC_closure_def} evaluates only entries of the stored moment array and requires no spatial quadrature on $\T^d$, both the algorithm and its convergence analysis extend directly to general finite symmetric index sets.

Let $\Sigma \subset B_S$ be a finite symmetric set ($-\Sigma = \Sigma$, $0 \in \Sigma$) containing the Fourier supports of the truncated coefficients $b_S$ and $\nu_S$ in \eqref{eq:bS_nuS_def}, and let $\Lambda \subset \Z^d$ be a finite symmetric set of stored indices satisfying $\Sigma \subset \Lambda$. Advancing the moment hierarchy \eqref{eq:mod_moment_ode} on $\Lambda$ couples $\Lambda$ only to the exterior boundary shell
$
  \partial\Lambda = (\Lambda + \Sigma) \setminus \Lambda,
$
which reduces to $\Scal_{N,S}$ in \eqref{eq:shell_def} when $\Lambda = B_N$ and $\Sigma = B_S$. Since $0 \in \Lambda$, every shell index satisfies $m \neq 0$, so $\partial\Lambda$ partitions into conjugate pairs $\{m, -m\}$. For each $m \in \partial\Lambda$, we fix a split $m = m^{(1)} + m^{(2)}$ in $\Z^d$ and a finite symmetric window $I_m = -I_m \subset \Z^d$ containing $0$ such that
\begin{equation}\label{eq:sparse_win}
  I_m - I_m \subset \Lambda, \quad  m^{(1)} - I_m \subset \Lambda, \quad  I_m + m^{(2)} \subset \Lambda,  \qquad  (-m)^{(j)} = -m^{(j)}\ (j=1,2), \quad  I_{-m} = I_m.
\end{equation}
Admissible choices always exist: writing $m = n + s$ with $n \in \Lambda$ and $s \in \Sigma \subset \Lambda$, the trivial split $(m^{(1)}, m^{(2)}) = (n, s)$ with $I_m = \{0\}$ satisfies \eqref{eq:sparse_win} (giving $\Ecal_m(c) = c_n c_s$ when $c_0 = 1$), while balanced splits allow larger windows.

For any finite $I \subset \Z^d$, write $G_I(c) := (c_{i-j})_{i,j \in I}$ and set $\Ical(\Lambda) := \{I \subset \Z^d \text{ finite} : I - I \subset \Lambda\}$. On the open domain $\Dcal_\Lambda(\Ecal) := \{\tilde c \in \C^\Lambda \text{ Hermitian} : G_I(\tilde c) \succ 0\ \forall\, I \in \Ical(\Lambda)\}$ (which coincides with \eqref{eq:mRPC_domain_def} when $\Lambda = B_N$), condition \eqref{eq:sparse_win} implies that $I_m$, $I_m \cup \{m^{(1)}\}$, and $I_m \cup \{-m^{(2)}\}$ belong to $\Ical(\Lambda)$ and that $I_m \cup \{m^{(1)}, -m^{(2)}\}$ consists of distinct indices. Defining $\Ecal_m(\tilde c) = g_{1,m}(\tilde c)^* G_m(\tilde c)^{-1} g_{2,m}(\tilde c)$ on $\partial\Lambda$ via \eqref{eq:Gm_def}--\eqref{eq:g2m_def}, Propositions~\ref{lem:closure_proj} and~\ref{prop:schur_center} hold verbatim on $\Dcal_\Lambda(\Ecal)$. The explicit Euler scheme \eqref{eq:mRPC_scheme} advances $\hat c^{\,k} \in \C^\Lambda$ from $\hat c^{\,0}_n = c_n(0)$ ($n \in \Lambda$) by
\begin{equation}\label{eq:sparse_scheme}
  \hat c^{\,k+1}_n
  = \hat c^{\,k}_n
    - h \sum_{s \in \Sigma} \big(n^\top \nu_s n + i\,n \cdot b_s\big)(\Ext_\Lambda \hat c^{\,k})_{n+s},
  \qquad n \in \Lambda,
\end{equation}
with $b_s = 0$ for $|s|_\infty > S_b$ and $\nu_s = 0$ for $|s|_\infty > S_\sigma$. Since Lemma~\ref{lem:commutator_decay} holds for any finite window $I_m \subset \Z^d$ with the same kernel $\Kcal$, Theorems~\ref{thm:main} and~\ref{thm:prob_measure} extend directly to \eqref{eq:sparse_scheme}.

\begin{Prop}\label{prop:sparse_mrpc}
Let Assumptions~\ref{asm:drift}--\ref{asm:init} hold, and assume \eqref{eq:theta0_cond} with $C_{\mathrm{sh}}$ from Proposition~\ref{prop:stable_error} for $\Mcal(\underline p, \overline p, M)$. For $\Lambda \supset \Sigma$ equipped with splits and windows satisfying \eqref{eq:sparse_win}, assume $h \max_{n \in \Lambda} n^\top \nu_0 n \le \vartheta$ for some $\vartheta \in (0,1)$ with $T/h \in \N$, and let
\[
  \eta_\Lambda := \sum_{m \in \partial\Lambda} \sup_{0 \le t \le T} \big|c_m^S(t) - \Ecal_m(c^S(t))\big|
\]
be the shell closure error along \eqref{eq:mod_moment_ode}. Then there exist $\eta_0, h_0 > 0$ and $C_T, C_T^0 > 0$, depending only on $T, d, b, \sigma, p_0, \vartheta$ (and independent of $\Lambda, \Sigma, S, h$ and the choice of splits and windows), such that whenever $\eta_\Lambda \le \eta_0$ and $0 < h \le h_0$, the sparse $\mRPC$ scheme \eqref{eq:sparse_scheme} is well defined in $\Dcal_\Lambda(\Ecal)$ up to time $T$ and satisfies
\begin{equation}\label{eq:sparse_err}
  \sum_{n \in \Lambda} \max_{0 \le k \le T/h} \big|\hat c^{\,k}_n - c_n(t_k)\big|
  \le C_T\big(\eta_\Lambda + h\big) + C_T^0\big(S_b^{-q} + S_\sigma^{-q}\big),
  \qquad
  \eta_\Lambda \le C_\eta \Big(\min_{m \in \partial\Lambda} |m|_\infty\Big)^{-q},
\end{equation}
with $C_\eta$ as in \eqref{eq:eta_L_def}. Moreover, each $\Ext_\Lambda \hat c^{\,k}$ matches on $\Lambda \cup \partial\Lambda$ the Fourier moments of a continuous probability density $\tilde p^{\,k} \ge \tfrac12\underline p$ on $\T^d$, and both $\max_k \|\tilde p^{\,k} - p(t_k)\|_{L^\infty(\T^d)}$ and $\max_k W_1(\tilde\mu^k, \mu(t_k))$ obey the bound in \eqref{eq:sparse_err}.
\end{Prop}

\begin{proof}
The proof of Lemma~\ref{lem:commutator_decay} uses only the orthonormality of $\{e^{in\cdot\theta}\}_{n \in I_m}$ in $L^2(\T^d)$ and thus dominates $G_m(c)^{-1}$ by the same kernel $\Kcal$ in \eqref{eq:Gm_inv_kernel} for every $c \in \Mcal(\underline p, \overline p, M)$ and every finite $I_m \subset \Z^d$. Since the index shift $i' = m^{(1)} - i$, $j' = m^{(2)} + j$ in Propositions~\ref{prop:closure_error}--\ref{prop:stable_error} relies only on $m^{(1)} + m^{(2)} = m$ and \eqref{eq:sparse_win}, we obtain $|\Ecal_m(c)| \le (\bar c * \Kcal * \bar c)(m) = \phi_m$ on $\partial\Lambda$---giving $\eta_\Lambda \le (\normw{\phi}{q} + \normw{\gamma^S}{q})(\min_{m \in \partial\Lambda}|m|_\infty)^{-q} \le C_\eta (\min_{m \in \partial\Lambda}|m|_\infty)^{-q}$---and, for $\delta_* = \min\{1/(2\|\Kcal\|_{\ell^1}), \underline p/2\}$ and any Hermitian $\tilde c \in \C^\Lambda$ with $|\tilde c_n - c_n| \le w_n$ and $\|w\|_{1,\Lambda} := \sum_{n \in \Lambda} w_n < \delta_*$, we have $G_I(\tilde c) \succeq (\underline p - \|w\|_{1,\Lambda})\Id \succeq \tfrac12\underline p\,\Id$ (so $\tilde c \in \Dcal_\Lambda(\Ecal)$) and $|\Ecal_m(\tilde c) - \Ecal_m(c)| \le \psi_m(w)$ on $\partial\Lambda$ with $\sum_{m \in \partial\Lambda} \psi_m(w) \le C_{\mathrm{sh}}\|w\|_{1,\Lambda}$.

Splitting $\Lambda$ into $\{n \in \Lambda : |n|_\infty < n_0\}$ and $\{n \in \Lambda : |n|_\infty \ge n_0\}$ (empty sums being zero) and noting that $n + s \in \Lambda \cup \partial\Lambda$ for all $n \in \Lambda$ and $s \in \Sigma$, Lemmas~\ref{lem:moment-closure-error}--\ref{lem:high_freq} and the discrete Gr\"onwall argument of Section~\ref{subsec:proof_main} yield $E^k := \sum_{n \in \Lambda}\max_{j \le k}|\hat c^{\,j}_n - c_n^S(t_j)| \le C_T(\eta_\Lambda + h)$ prior to exiting $\{E^k < \delta_{\mathrm{tube}}\}$. Choosing $\eta_0, h_0 > 0$ so that $(1 + C_{\mathrm{sh}})C_T(\eta_0 + h_0) + \eta_0 < \delta_{\mathrm{tube}} = \min\{\delta_*, \underline p/2\}$ closes the bootstrap to $k = T/h$, yields \eqref{eq:sparse_err} via Lemma~\ref{lem:poly_approx}, and ensures $\sum_{m \in \Lambda \cup \partial\Lambda}|(\Ext_\Lambda \hat c^{\,k})_m - c_m^S(t_k)| < \underline p/2$, from which the density bounds follow as in Theorem~\ref{thm:prob_measure} and Corollary~\ref{coro:W1}.
\end{proof}

For two standard choices of $\Lambda$, the shell error $\eta_\Lambda$ in \eqref{eq:sparse_err} specializes as follows:
\begin{itemize}
\item \emph{Anisotropic boxes.} For $\Lambda = B_{\mathbf{N}} := \{n \in \Z^d : |n_\alpha| \le N_\alpha,\ 1 \le \alpha \le d\}$ with $N_\alpha \ge S$, componentwise halving \eqref{eq:m_split} with $I_m = \{j \in \Z^d : |j_\alpha| \le \min(N_\alpha - |m_\alpha^{(1)}|, \lfloor N_\alpha / 2 \rfloor)\}$ satisfies \eqref{eq:sparse_win}, and \eqref{eq:sparse_err} gives $\eta_{B_{\mathbf{N}}} \le C_\eta (\min_\alpha N_\alpha)^{-q}$.
\item \emph{Hyperbolic crosses.} For $\Lambda = \Lambda_N^{\mathrm{hc}} := \{n \in \Z^d : \omega(n) := \prod_{\alpha=1}^d (1 + |n_\alpha|) \le N + 1\}$ with $\Sigma \subset \Lambda_N^{\mathrm{hc}}$ (splitting $m$ to minimize $\max\{\omega(m^{(1)}), \omega(m^{(2)})\}$), \eqref{eq:sparse_err} gives $\eta_{\Lambda_N^{\mathrm{hc}}} = O(N^{-q/d})$. If moreover $\sup_{t \in [0,T]}\max_{\beta \in \{0,\dots,q+2\}^d}\|\partial_\theta^\beta p_S(t)\|_{L^\infty(\T^d)} \le M_{\mathrm{mix}}$, integration by parts and the commuting derivations $\ad_{\Dcal_1}^{\beta_1}\cdots\ad_{\Dcal_d}^{\beta_d}$ yield $O(\omega(n)^{-(q+2)})$ decay for $c^S(t)$ and $G_m(c^S(t))^{-1}$, sharpening the bound to $\eta_{\Lambda_N^{\mathrm{hc}}} \le C_{\mathrm{mix}}(N + 1)^{-q}$.
\end{itemize}

In contrast to the zero closure, which restricts to $\Lambda$ as a sparse Fourier--Galerkin scheme but loses shell accuracy and local positivity (see Proposition~\ref{prop:schur_center}), the Shannon and Burg closures do not admit a quadrature-free sparse reduction: even if the log-density or reciprocal-density polynomials of Examples~\ref{ex:me}--\ref{ex:burg} are restricted to frequencies in $\Lambda$, evaluating their moments on $\Lambda \cup \partial\Lambda$ and Newton Hessians on $\Lambda - \Lambda$ still requires spatial integration over $\T^d$. Operating purely algebraically within $\tilde c \in \C^\Lambda$ via local solves of size $|I_m|$, $\T^d$-$\mRPC$ avoids spatial grids altogether; optimal sparse window selection and sharp mixed-regularity PDE bounds for \eqref{eq:fp_mod} are left to future work.

    \section{Numerical Experiments}\label{sec:numerics}
In this section we test the scheme \eqref{eq:mRPC_scheme} numerically. The examples are tested with up to four closure maps, the $\mRPC$ closure \eqref{eq:mRPC_closure_def}, the zero closure of Example~\ref{ex:zero}, the Shannon maximum entropy closure of Example~\ref{ex:me} and the Burg maximum entropy closure of Example~\ref{ex:burg} with the same initial moments and the same step size $h$.  With the constants obtained for $\mRPC$, condition \eqref{eq:theta0_cond} is not verified in the examples below (Remark~\ref{rem:scope}); they test the method beyond the regime covered by Theorem~\ref{thm:main}.

The reference moments $c^{\mathrm{ref}}_n(t)$ are computed from the moment system \eqref{eq:exact_moment_ode} truncated to $|n|_\infty\le M$ with $M\gg N$. With $t_k$ ranging over the output times, we measure the error by
\begin{equation}\label{eq:num_err_def}
  E_N(t_k)=\sum_{n\in B_N}\big|\hat c^{\,k}_n-c^{\mathrm{ref}}_n(t_k)\big|,
  \qquad
  E_{\Sigma,N}=\sum_{n\in B_N}\max_{k}\big|\hat c^{\,k}_n-c^{\mathrm{ref}}_n(t_k)\big| ,
\end{equation}
so that $E_{\Sigma,N}$ is the left-hand side of \eqref{eq:main_err_bound}.

For the Shannon and Burg closures, all integrals of $e^{\Lambda}$ and
$1/\mathcal{Q}$, in the moment-matching equations and in \eqref{eq:me_closure},
\eqref{eq:burg_closure}, are approximated by the trapezoidal rule on a uniform
grid with $H$ points per coordinate; the
resulting discrete moment equations are solved at each time step by
Newton--CG, started from the multipliers of the previous step, with tolerance
$10^{-12}$ in the maximum norm in Section~\ref{subsec:num_osc} and $10^{-3}$ in
Sections~\ref{subsec:num_bs} and~\ref{subsec:num_concentrated}.
In one dimension the Burg closure is evaluated without a grid or an iteration by recursion.

\subsection{Diffusion coefficients with small and large oscillations}\label{subsec:num_osc}

We first consider two test cases on $\T$, both started from the von Mises density
$
  p_0(\theta)=\frac{e^{2\cos(\theta-1.6)}}{I_0(2)}$, with moments $
  c_n(0)=\frac{I_{|n|}(2)}{I_0(2)}\,e^{-1.6in},
$
where $I_n$ is the modified Bessel function of the first kind.

The first test case is
\begin{equation}\label{eq:num_conv_sde}
  d\theta_t=(0.7-0.8\sin\theta_t)\,dt+\sqrt{0.4\,(1+0.85\cos2\theta_t)}\,dW_t,
  \qquad 0\le t\le T=6.
\end{equation}
We fix $h=10^{-5}$ and consider
$N=8,12,16,20,24,32,40$.
With these parameters, Assumptions~\ref{asm:drift}--\ref{asm:cfl} hold. To isolate the spatial discretization error, we compute
the reference moments with $M=256$ using the same explicit Euler scheme and step size.
The Shannon closure uses $H=512$.

\begin{figure}[H]
  \centering
  \includegraphics[width=0.5\textwidth]
  {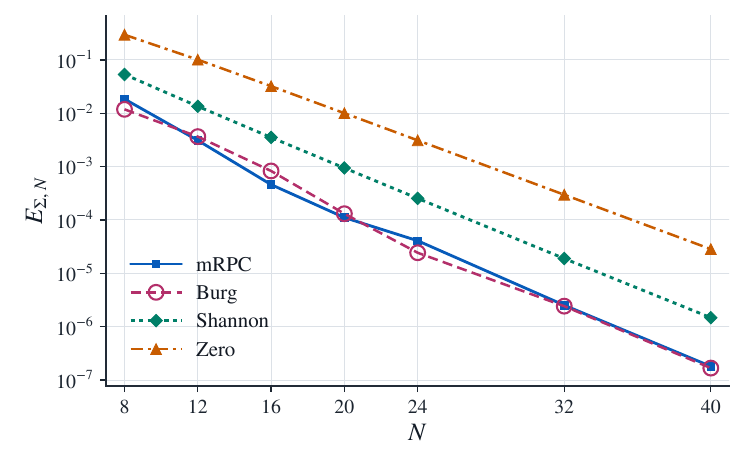}
  \caption{Example \eqref{eq:num_conv_sde}.
  Convergence of the four closures measured by
  $E_{\Sigma,N}$ with $h=10^{-5}$.}
  \label{fig:num_conv}
\end{figure}

Figure~\ref{fig:num_conv} shows the decay of $E_{\Sigma,N}$ as $N$ increases. For these analytic data, all four closures exhibit nearly exponential convergence over the range tested.

The second test case turns to a diffusion coefficient with large oscillations, built from the Fej\'er kernel \cite{zbMATH06313565}
\[
  F_K(\theta)=\frac{1}{K+1}\Big|\sum_{j=0}^{K}e^{ij\theta}\Big|^2
  =\sum_{|s|\le K}\Big(1-\frac{|s|}{K+1}\Big)e^{is\theta}.
\]
The SDE is defined as
\begin{equation}\label{eq:num_fejer_sde}
  d\theta_t=(0.5-0.8\sin\theta_t)\,dt+\sqrt{0.4\,\big(0.3+F_K(\theta_t)\big)}\,dW_t,
  \qquad 0\le t\le T=60.
\end{equation}

We take $K=15$.
Here $S_b=1$ and $S_\sigma=S=15$.
In this case, Assumptions~\ref{asm:drift}, \ref{asm:init} and~\ref{asm:cfl} still hold, but the small-oscillation condition \eqref{eq:cont_osc_small} fails.
We use $N=39$ and $N=79$, $h=5\times10^{-5}$ and
$H=512$ for the Shannon closure.
We compute the reference moments by applying the matrix exponential to the system truncated at $M=512$.

\begin{figure}[htbp]
  \centering
  \includegraphics[width=0.8\textwidth]{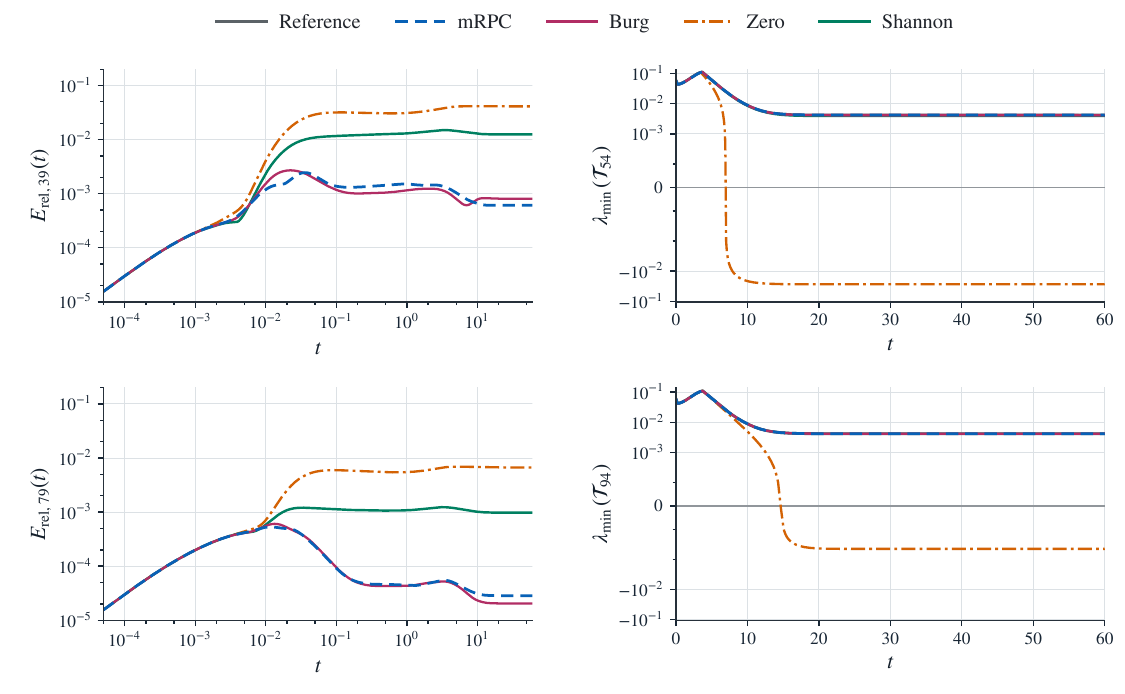}
  \caption{Example \eqref{eq:num_fejer_sde} with $N=39$ (top) and $N=79$ (bottom). Left: the relative error $E_{\mathrm{rel},N}(t)$. Right: the smallest eigenvalue of $\Tcal_{N+S}(\Ext_N\hat c^{\,k})$, together with that of $\Tcal_{N+S}(c^{\mathrm{ref}}(t))$.}
  \label{fig:num_fejer}
\end{figure}

Two quantities are reported in Figure~\ref{fig:num_fejer}: the relative error
$
  E_{\mathrm{rel},N}(t_k)=E_N(t_k)\Big/\sum_{0<|n|\le N}\big|c^{\mathrm{ref}}_n(t_k)\big| ,
$
and the smallest eigenvalue of the extended Toeplitz matrix $\Tcal_{N+S}(\Ext_N\hat c^{\,k})$ of \eqref{eq:ext_toeplitz_coercive}.

The four relative error curves nearly coincide up to $t\approx 10^{-3}$.
At $T=60$, the relative errors for $\mRPC$ and Burg are more than
an order of magnitude smaller than those for Shannon and the zero
closure. For $N=39$, $\mRPC$ yields a smaller terminal error than
Burg, whereas the reverse holds for $N=79$. For both values of $N$,
however, the maximum relative error over all output times is smaller
for $\mRPC$ than for Burg.

The extended Toeplitz matrices for $\mRPC$, Burg, and Shannon
remain positive definite at all output times. For the zero closure,
the smallest eigenvalue is first observed to be negative at
$t\approx 6.94$ for $N=39$ and at $t\approx 14.67$ for $N=79$.
Thus, for the parameters considered here, the $\mRPC$ scheme
remains stable and accurate even though the small-oscillation
condition~\eqref{eq:cont_osc_small} is violated.

\begin{figure}[htbp]
  \centering
  \includegraphics[width=0.45\textwidth]{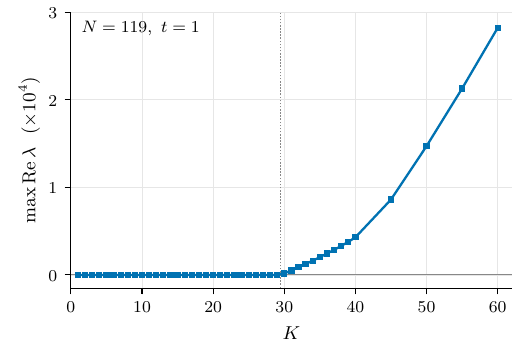}
 \caption{Largest real part of the eigenvalues of the $\mRPC$ moment system
linearized about the exact moments at $t=1$, for the Fej\'er diffusion
coefficient of order $K$ and $N=119$. The exact moments are
taken from the reference system with $M=512$ for $K\le20$, $M=896$ for
$21\le K\le40$ and $M=1280$ for $K\ge45$.}
  \label{fig:num_fejer_growth}
\end{figure}

Without the condition \eqref{eq:cont_osc_small}, however, stability is not
guaranteed. To see where it is lost, we test the stability of the exact
solution under the $\mRPC$ closure directly, without running the scheme.
Replacing $c^S$ by $\Ext_N\tilde c$ on the right-hand side of
\eqref{eq:mod_moment_ode} gives a closed system $\dot{\tilde c}=\Fcal_N(\tilde c)$
on $B_N$, of which \eqref{eq:mRPC_scheme} is the explicit Euler discretization.
We evaluate its Jacobian $D\Fcal_N$ at the exact moments $c(1)$, taken from the
reference system, and compute its eigenvalues, excluding the zero eigenvalue
that comes from $\tilde c_0=1$. A positive real part means that a small
deviation from the exact moments grows exponentially under the closed system.
Figure~\ref{fig:num_fejer_growth} shows the largest real part for $N=119$ as
$K$ varies. For $K\le29$ it is negative. From $K=30$ on it is positive and
grows with $K$, so small errors are amplified, however small the time step.
Hence the smallness of the oscillation in Theorem~\ref{thm:main} cannot be
dropped for the $\mRPC$ closure.
% Without the condition \eqref{eq:cont_osc_small}, however, stability is not guaranteed. To illustrate this, we repeat the computation with $K=40$, $N=59$ and $T=1$, and with $M=896$ for the reference. The results are shown in Figure~\ref{fig:num_fejer_K40}. Around $t=0.24$, however, the $\mRPC$ error grows rapidly and the extended Toeplitz matrix becomes indefinite. The matrix $\Tcal_N(\hat c^{\,k})$ still remains positive definite for some time, so that the scheme can be continued, but the computed moments are no longer accurate. Near $t=0.87$ this matrix also loses positive definiteness, and the computation breaks down. Hence the smallness of the oscillation in Theorem~\ref{thm:main} cannot be dropped for the $\mRPC$ closure.

\begin{remark}\label{rem:hybrid}
The instability can be detected during the computation. By
Theorem~\ref{thm:prob_measure}, the matrix $\Tcal_{N+S}(\Ext_N\hat c^{\,k})$ is
positive definite in the regime covered by the theory, so its loss of
positivity signals that the computation has left this regime. One can
therefore use the $\mRPC$ closure by default and switch to the zero closure of
Example~\ref{ex:zero} for the next $k_0$ steps whenever
$\lambda_{\min}\big(\Tcal_{N+S}(\Ext_N\hat c^{\,k})\big)<\varepsilon$, with a
threshold $\varepsilon\ge0$. Since the zero closure is defined for every
array, the computation can always be continued in this way.
\end{remark}

% \begin{figure}[H]
%   \centering
%   \includegraphics[width=\textwidth]{fejer_K40.pdf}
%   \caption{Example \eqref{eq:num_fejer_sde} with $K=40$ and $N=59$. Left: the relative error $E_{\mathrm{rel},N}(t)$. Right: the smallest eigenvalue of $\Tcal_{N+S}(\Ext_N\hat c^{\,k})$, together with that of $\Tcal_{N+S}(c^{\mathrm{ref}}(t))$. The cross marks the last time at which $\Tcal_N(\hat c^{\,k})$ is positive definite.}
%   \label{fig:num_fejer_K40}
% \end{figure}

\subsection{Bernstein--Szeg\H{o} invariant density}\label{subsec:num_bs}

The next test case verifies the exactness properties of
Section~\ref{subsec:1d_exactness} in dimension $d=4$, where they hold for
tensor products of Bernstein--Szeg\H{o} densities (Corollary~\ref{coro:bs_tensor}).

For $\alpha=1,\dots,4$ let
$
  q_\alpha(\theta_\alpha)=Z_\alpha\,\big|e^{i\theta_\alpha}-\zeta_{\alpha,1}\big|^2\,
  \big|e^{i\theta_\alpha}-\zeta_{\alpha,2}\big|^2,
$
where $Z_\alpha>0$ is chosen such that
$(2\pi)^{-1}\int_\T q_\alpha^{-1}\,d\theta_\alpha=1$. Consider
\begin{equation}\label{eq:num_bs_sde}
  d\theta_t=b(\theta_t)\,dt+\sqrt{2\nu(\theta_t)}\,dW_t,
  \qquad 0\le t\le T=100,
\end{equation}
on $\T^4$, with $\nu=\diag(\nu_1,\dots,\nu_4)$ and
\begin{align*}
b_\alpha(\theta)&=q_\alpha(\theta_\alpha)\big[J_\alpha+0.04\sin(\theta_{\alpha-1}-\delta_\alpha)\big],  \quad \nu_\alpha(\theta)=0.1\,q_\alpha(\theta_\alpha)\big[1+0.3\cos(\theta_{\alpha+1}-\gamma_\alpha)\big],
\end{align*}
\[\text{where}\qquad
\begin{array}{c|ccrrr}
 \alpha&\zeta_{\alpha,1}&\zeta_{\alpha,2}&J_\alpha&\delta_\alpha&\gamma_\alpha\\ \hline
 1&0.85\,e^{0.4i}&-0.50\,e^{0.4i}&0.08&1.0&0.3\\
 2&0.80\,e^{-1.1i}&0.45\,e^{1.5i}&-0.05&-0.4&-0.8\\
 3&0.85\,e^{2.0i}&0.40\,e^{5.3i}&0.06&0.7&1.5\\
 4&0.75\,e^{-2.5i}&0.50\,e^{0.4i}&-0.07&2.0&2.2
\end{array}
\]
and the indices are taken modulo $4$.

Let $p_\infty(\theta)=\prod_{\alpha=1}^4q_\alpha(\theta_\alpha)^{-1}$. Neither
$\nu_\alpha p_\infty$ nor $b_\alpha p_\infty$ depends on $\theta_\alpha$, so
every term of $\nabla^2_\theta:(\nu p_\infty)-\nabla_\theta\cdot(bp_\infty)$
vanishes and $p_\infty$ is the invariant density. It is a tensor product of
Bernstein--Szeg\H{o} densities of degree $\ell=2$. The density is sharply peaked,
with values ranging from $2.7\times10^{-3}$ to $4.1\times10^{3}$. We start from
the uniform density $p_0=1$, which is far from $p_\infty$.

The parameters are chosen as follows. The error is measured on $B_4$ and we take $T=100$. For
$\mRPC$ we take $N=4$. The other three closures are run with larger
discretizations. The zero and Shannon closures use twice the order, $N=8$. The
Burg closure uses $N=4$, and both entropy closures use $H=24$. Larger values of $N$ and $H$ quickly become expensive in four dimensions,
since the number of stored moments grows like $N^4$ and the number of grid
points like $H^4$.  And for the
Burg closure the Newton systems are ill-conditioned for such a sharply peaked
density. With the present parameters the zero, Shannon and Burg runs already
take about $251.7$, $368.6$ and $2530.1$ seconds of CPU time, compared with $106.1$ seconds
for $\mRPC$. All closures use $h=2.5\times10^{-3}$.

The moments $c^\infty_n$ of $p_\infty$ are products of one-dimensional moments
and can be computed to machine precision. We measure the relative distance to
them on $B_4$ using
$
  E^{\infty}_{\mathrm{rel},4}(t_k)
  =\sum_{n\in B_4\setminus\{0\}}\big|\hat c^{\,k}_n-c^\infty_n\big|
  \Big/\sum_{n\in B_4\setminus\{0\}}\big|c^\infty_n\big| .
$
This quantity equals $1$ at $t=0$. Its decay reflects the relaxation to
equilibrium, and the level at which it stops decreasing is the error of the
closure at the invariant density.

\begin{figure}[H]
  \centering
  \includegraphics[width=0.38\textwidth]{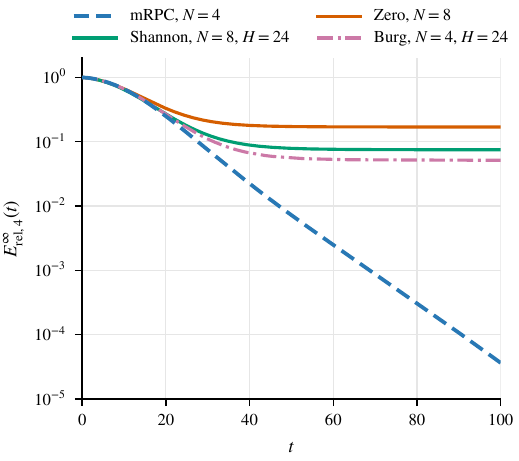}
  \caption{Example \eqref{eq:num_bs_sde}: the relative distance
  $E^{\infty}_{\mathrm{rel},4}(t)$ to the invariant moments.}
  \label{fig:num_bs}
\end{figure}

Figure~\ref{fig:num_bs} shows $E^{\infty}_{\mathrm{rel},4}(t)$. Although the
initial density is far from $p_\infty$ and the $\mRPC$ closure is exact only at
$p_\infty$, the $\mRPC$ solution converges to the invariant moments: its error
decays exponentially over the whole time interval. The other three closures level off at errors between $5\%$ and $17\%$.
For the zero and Shannon closures such a bias is expected. Neither is exact at
$p_\infty$, and both converge slowly in $N$ for a density of this type: because
the zeros $\zeta_{\alpha,j}$ lie close to the unit circle, the Fourier
coefficients of $p_\infty$, which the zero closure truncates, and those of
$\log p_\infty$, which the Shannon closure represents only up to order $N$,
decay slowly. The Burg closure, like $\mRPC$, is exact at $p_\infty$,
because $1/p_\infty=\prod_\alpha q_\alpha$ is a positive trigonometric
polynomial with frequencies in $B_2$, but only in the continuum. In practice it
requires a grid with $H^d$ points, and in dimension four the affordable values
of $H$ are too small to resolve the sharply peaked density, so the Burg
solution does not reach the invariant moments. 

\subsection{Advection-dominated transport in an ABC-type flow}\label{subsec:num_concentrated}

Consider
\begin{equation}\label{eq:h24_sde}
  d\theta_t=b(\theta_t)\,dt+\sqrt{2\nu(\theta_t)}\,dW_t,
  \qquad 0\le t\le T=8,
\end{equation}
on $\T^3$, with $\omega=(0.72,-0.30,0.21)^\top$ and
\begin{align*}
 b(\theta)&=\omega+0.04\textstyle\sum_{i=1}^3\big[
 -u_i\sin(\theta_i+\phi_i)e_i
 +v_i\sin(\theta_i+\beta_i)e_{i+1}
 +w_i\cos(\theta_i+\gamma_i)e_{i+2}\big],\\
 \nu(\theta)&=10^{-3}\left(1+0.03\textstyle\sum_{i=1}^3\lambda_i
 \cos(\theta_i+\gamma_i)\right)\Id ,
\end{align*}
\[\text{where}\qquad
\begin{array}{c|rrrrrrr}
 i&u_i&v_i&w_i&\phi_i&\beta_i&\gamma_i&\lambda_i\\ \hline
 1&0.56&1.40&0.65&0.43&-0.30&1.04&0.40\\
 2&0.37&1.00&-0.85&-0.75&0.20&0.31&0.33\\
 3&0.25&-1.15&0.48&1.17&0.83&-0.58&0.27
\end{array}.
\]
Here $e_i$ are the coordinate vectors, with indices taken modulo $3$.
We have $S_b=S_\sigma=1$ and $\theta_0=0.03$. With these parameters Assumptions~\ref{asm:drift}--\ref{asm:cfl} hold.

The initial density is a mixture of the uniform density and three periodized Gaussian densities
with means $\mu_j$ and diagonal covariance matrices $\mathrm{diag}(s_{j1}^2,s_{j2}^2,s_{j3}^2)$.
The initial moments are
\begin{equation}\label{eq:h24_law}
 c_n(0)=0.008\,\delta_{n0}+0.992\textstyle\sum_{j=1}^3a_j
 \exp\left(-i n\cdot\mu_j-\tfrac12\textstyle\sum_{\alpha=1}^3 s_{j\alpha}^2 n_\alpha^2\right),
\end{equation}
\[\text{with}\qquad
\begin{array}{c|c|c}
 a_j&\mu_j&(s_{j1},s_{j2},s_{j3})\\ \hline
 0.50 &(0.46,-1.20,0.97)&(0.065,1.5,1.3)\\
 0.32 &(0.43,1.20,-1.36)&(0.072,1.3,1.6)\\
 0.18 &(0.45,2.55,0.14)&(0.078,1.6,1.5)
\end{array}.
\]
The density is sharply concentrated in the first coordinate.

For $\varepsilon=10^{-3},10^{-4},10^{-5}$ we require
\begin{equation}\label{eq:h24_error}
 R_6=\max_{0\le k\le T/h}
 \frac{\sum_{n\in B_6\setminus\{0\}}|\hat c_n^{\,k}-c_n^{\mathrm{ref}}(t_k)|}
 {\sum_{n\in B_6\setminus\{0\}}|c_n^{\mathrm{ref}}(t_k)|}
 \le\varepsilon .
\end{equation}
We take $h=1/768$ and use the same Euler scheme with $M=32$ for the reference.
For the two entropy closures we use $H=48$,
the coarsest grid on which the Shannon solver attained all three targets.
\begin{table}[H]
\centering
\caption{Smallest $N$ attaining each tolerance, relative error $R_6$ and CPU time in seconds. A cross indicates that the computation was not carried to $T=8$.}
\vspace{3pt}
\label{tab:h24}
\small
\setlength{\tabcolsep}{3.3pt}
\renewcommand{\arraystretch}{1.18}
\begin{tabular*}{\linewidth}{@{\extracolsep{\fill}}c crr crr crr c@{}}
\hline
&\multicolumn{3}{c}{$\mRPC$}&\multicolumn{3}{c}{Shannon}&\multicolumn{3}{c}{Zero}&Burg\\
\cline{2-4}\cline{5-7}\cline{8-10}
$\varepsilon$&$N$&$R_6$&Time&$N$&$R_6$&Time&$N$&$R_6$&Time&\\
\hline
$10^{-3}$&6&$5.78\times10^{-4}$&3.57&6&$3.15\times10^{-4}$&81.1&8&$9.03\times10^{-4}$&0.39&$\times$\\
$10^{-4}$&7&$4.09\times10^{-5}$&19.0&7&$4.20\times10^{-5}$&82.5&10&$1.05\times10^{-5}$&0.58&$\times$\\
$10^{-5}$&8&$5.13\times10^{-6}$&27.8&8&$4.58\times10^{-6}$&84.5&11&$1.03\times10^{-6}$&0.67&$\times$\\
\hline
\end{tabular*}
\end{table}

For $N=6,\ldots,10$ and FFT grids $H=48,64,80$, the initial Burg denominator $\mathcal Q$ changed sign between grid points. For $N=6$ and $H=128$, we obtained a strictly positive
$\mathcal Q$. However, the first time step alone took about $505$ CPU seconds, so we did not pursue the computation to $T=8$.

As shown in Table~\ref{tab:h24}, the zero closure is the cheapest at every tolerance, but it requires a larger truncation level than the other two closures.
Even with the previous multipliers as initial guesses, the Shannon closure
requires a Newton update at every step. Its CPU times are about $23$, $4.3$ and $3.0$ times those of $\mRPC$, respectively.

\begin{remark}
    In the examples of Sections~\ref{subsec:num_bs} and~\ref{subsec:num_concentrated},
where moments of moderate order are computed, $\mRPC$ is faster than the Shannon
and Burg entropy closures at comparable or better accuracy. For moments of
higher order, the entropy closures need a tighter Newton tolerance than the
$10^{-3}$ used here, because moments smaller than the tolerance are not resolved.
This may increase their cost substantially, although acceleration techniques such
as preconditioning the dual Newton iteration, regularization, or parallel
implementations can reduce it. The cost of $\mRPC$ also increases with the order
of the moments, since its local Gram systems become larger. In that regime we
suggest applying $\mRPC$ on sparse index sets (Section~\ref{subsec:sparse_mrpc}),
which reduces both the number of stored moments and the size of these systems.
The detailed discussion and testing of such sparse algorithms is left to future work.

\end{remark}

    \appendix

    \section{Proof of Lemma~\ref{lem:pos_smooth_density}}
    \label{app:pos_smooth}

\begin{proof} 
Write \eqref{eq:fp_mod} in non-divergence form as $\partial_t p_S = \Lcal_S^* p_S = \Tr(\nu_S \nabla_\theta^2 p_S) + (2\nabla_\theta \cdot \nu_S - b_S)\cdot \nabla_\theta p_S + (\nabla_\theta^2 : \nu_S - \nabla_\theta \cdot b_S) p_S$. By \eqref{eq:nuS_ellip}, \eqref{eq:unif_ellip}, and Lemma~\ref{lem:fourier_trunc}(ii), $\nu_S$ satisfies the $S$-independent uniform ellipticity
\begin{equation}\label{eq:nuS_unif_ellip}
    \underline{\lambda}\,\Id \preceq \nu_S(\theta) \preceq \overline{\lambda}\,\Id, \qquad
    \overline{\lambda} := \|\nu\|_{\ell^1}.
\end{equation}
Since $2d \in (1,\infty)$, rectangular Fourier partial sums commute with $\partial_\theta^\beta$ and are uniformly bounded in $L^{2d}(\T^d)$ \cite[Thm.~4.1.8]{zbMATH06313565}. Applying Morrey's embedding $W^{1,2d}(\T^d) \hookrightarrow C^{0,1/2}(\T^d)$ \cite[Thm.~7.26]{zbMATH01554166} gives the $S$-independent bounds
\[
    \|b_S\|_{C^{r,1/2}(\T^d)} \le C_{d,r}\|b_S\|_{W^{r+1,2d}(\T^d)} \le C'_{d,r}\|b\|_{C^{r+1}(\T^d)}, \qquad
    \|\nu_S\|_{C^{r+1,1/2}(\T^d)} \le C'_{d,r}\|\nu\|_{C^{r+2}(\T^d)},
\]
so all coefficients of $\Lcal_S^*$ are bounded in $C^{r-1,1/2}(\T^d)$ uniformly in $S$. Lifting the equation and $p_0 \in C^{r+2}(\T^d) \hookrightarrow C^{r+1,1/2}(\T^d)$ to $2\pi\Z^d$-periodic functions on $\R^d$, global parabolic Schauder theory \cite[Ch.~IV, Thm.~5.1]{zbMATH03277871} on $[0,T]\times\R^d$ for each $T > 0$ yields a unique bounded classical solution $p_S$ on $[0,\infty)\times\R^d$, which is $2\pi\Z^d$-periodic by uniqueness and thus belongs to $C^1([0,\infty);C^{r-1}(\T^d))\cap C([0,\infty);C^{r+1}(\T^d))$. Taking $T = 1$ also gives the short-time bound $\sup_{0 \le t \le 1} \|p_S(t)\|_{C^{r+1}(\T^d)} \le C_1 \|p_0\|_{C^{r+2}(\T^d)}$, with $C_1$ independent of $S$.

Next, consider the stationary Fokker--Planck equation $\Lcal_S^* p_{\infty,S} = 0$ on $\T^d$ in divergence form,
\begin{equation}\label{eq:stat_fp_div}
    \nabla_\theta \cdot \big(\nu_S(\theta) \nabla_\theta p_{\infty,S} + \tilde{b}_S(\theta) p_{\infty,S}\big) = 0, \qquad
    \tilde{b}_S(\theta) := \nabla_\theta \cdot \nu_S(\theta) - b_S(\theta),
\end{equation}
where $\|\tilde{b}_S\|_{L^\infty(\T^d)} \le \sqrt{d}\,\normw{\nu}{1} + \|b\|_{\ell^1} < \infty$ uniformly in $S$ by Lemma~\ref{lem:fourier_trunc}(ii). Since $\Lcal_S$ is a uniformly elliptic operator on $\T^d$ with $C^{r+1}$ coefficients and $\Lcal_S \one = 0$, equation \eqref{eq:stat_fp_div} admits a unique classical stationary density $p_{\infty,S} > 0$ normalized by $(2\pi)^{-d}\int_{\T^d} p_{\infty,S}\,d\theta = 1$ \cite[Ch.~3, Sec.~3.3]{zbMATH03627589}. Viewing $p_{\infty,S}$ as a $2\pi\Z^d$-periodic solution on $\R^d$ and covering $[0,2\pi]^d$ by finitely many balls, Moser's Harnack inequality \cite[Thm.~8.20]{zbMATH01554166} with \eqref{eq:nuS_unif_ellip} and the uniform $L^\infty$ bound on $\tilde{b}_S$ yields a constant $C_H \ge 1$, depending only on $d, \underline{\lambda}, \overline{\lambda}$, and $\sqrt{d}\,\normw{\nu}{1} + \|b\|_{\ell^1}$, such that
\begin{equation}\label{eq:harnack_ratio}
    \max_{\theta \in \T^d} p_{\infty,S}(\theta) \le C_H \min_{\theta \in \T^d} p_{\infty,S}(\theta).
\end{equation}
The stationary functions $\underline{w}_S := (p_* / \max_{\T^d} p_{\infty,S}) p_{\infty,S}$ and $\overline{w}_S := (p^* / \min_{\T^d} p_{\infty,S}) p_{\infty,S}$ solve \eqref{eq:fp_mod} and satisfy $\underline{w}_S \le p_0 \le \overline{w}_S$ at $t = 0$. By the parabolic comparison principle on $\T^d$, we have $\underline{w}_S \le p_S(t,\cdot) \le \overline{w}_S$ for all $t \ge 0$, which together with \eqref{eq:harnack_ratio} gives the $S$- and $T$-independent bounds
\[
    \underline{p} := C_H^{-1} p_* \le \underline{w}_S(\theta) \le p_S(t, \theta) \le \overline{w}_S(\theta) \le C_H p^* =: \overline{p}, \qquad \forall\, t \ge 0, \ \theta \in \T^d.
\]
For $t_0 \ge 1$, applying interior parabolic Schauder estimates \cite[Ch.~IV, Thm.~10.1]{zbMATH03277871} on $[t_0 - \tfrac12, t_0]\times[0,2\pi]^d \subset [t_0 - 1, t_0]\times[-2\pi, 4\pi]^d$ yields $\|p_S(t_0)\|_{C^{r+1}(\T^d)} \le C_2 \|p_S\|_{L^\infty([t_0-1,t_0]\times\T^d)} \le C_2 \overline{p}$, with $C_2$ independent of $S, t_0$, and $T$. Setting $M := \max\{C_1\|p_0\|_{C^{r+2}(\T^d)}, C_2\overline{p}\}$ proves \eqref{eq:p_pS_Cr_bound}.

Finally, \eqref{eq:gamma_l1q_bound} follows as in the proof of Lemma~\ref{lem:fourier_trunc}(i): integrating by parts $r+1$ times in \eqref{eq:moment_def} and using \eqref{eq:p_pS_Cr_bound} gives $|c_n^S(t)|\le2^{r+1}M(1+|n|_\infty)^{-(r+1)}$ for all $n\in\Z^d$ and $t\ge0$, and summing with the weight $(1+|n|_\infty)^q$ yields $\normw{\gamma^S}{q}\le2^{r+1}M\kappa_d=M_\gamma$. The same argument applies to $p$.
\end{proof}

    \section{Proof of the properties in Examples~\ref{ex:me} and~\ref{ex:burg}}
\label{app:me}

In this appendix we verify Assumption~\ref{asm:closure} on $\mathcal M(a,A,M)$ for the Shannon and Burg maximum entropy closures of Examples~\ref{ex:me} and~\ref{ex:burg} for all sufficiently large $N$, via a contraction and coefficientwise majorant argument in Fourier space. We first carry out the proof in detail for the Shannon closure \eqref{eq:me_closure} and then describe the modifications needed for the Burg closure \eqref{eq:burg_closure}. Throughout this appendix, $r=q+d$, and $0<a\le A<\infty$, $M>0$ are fixed. For a function $f$ on $\T^d$, $\hat f_n$ denotes its $n$-th Fourier coefficient defined as in \eqref{eq:moment_def}, so that $c_n=\hat p_n$ for a density $p$. Given $c\in\mathcal M(a,A,M)$, we write $p$ for the density in \eqref{eq:reg_moment_set} with $c=\hat p$. Let $\mathcal P_N$ be the space of real trigonometric polynomials with frequencies in $B_N$, and let $P_Nf=\sum_{n\in B_N}\hat f_ne^{in\cdot\theta}$.

For the Shannon closure \eqref{eq:me_closure} and $\tilde c\in\mathcal D(\Ecal)$, let $\Lambda(\tilde c)\in\mathcal P_N$ be the unique polynomial with $\widehat{e^{\Lambda(\tilde c)}}_n=\tilde c_n$ for $n\in B_N$, so that the closure \eqref{eq:me_closure} reads $\Ecal_m(\tilde c)=\widehat{e^{\Lambda(\tilde c)}}_m$. Since the closure reads only the stored moments, for a full sequence $c$ we write $\Lambda(c)$ and $\Ecal_m(c)$ for $\Lambda(c|_{B_N})$ and $\Ecal_m(c|_{B_N})$, as in Assumption~\ref{asm:closure}. We also write $\mathscr R(f)=e^f-1-f$. Besides $\ell^1=\ell^1(\Z^d)$ we use the weighted space $X$ of sequences $x=(x_n)_{n\in\Z^d}$ with $\|x\|_X:=\sup_{n\in\Z^d}(1+|n|_\infty)^{r}|x_n|<\infty$, and for a function $f$ we set $\|f\|_Y=\|\hat f\|_Y$, $Y\in\{\ell^1,X\}$. Recall $\kappa_d=\sum_n(1+|n|_\infty)^{-(d+1)}$; since $r\ge d+1$, we have $\sum_n(1+|n|_\infty)^{-r}\le\kappa_d$. For non-negative $U,W\in\ell^1$, define $E(U)=\sum_{\ell\ge1}U^{*\ell}/\ell!$ and $R(U)=E(U)-U$.

Since $\widehat{fg}=\hat f*\hat g$, the componentwise bounds $|\hat f|\le U$ and $|\hat g|\le W$ imply
\begin{equation}\label{eq:me_majorants}
  |\widehat{e^f-1}|\le E(U),\qquad
  |\widehat{\mathscr R(f+g)-\mathscr R(f)}|\le R(U+W)-R(U),
\end{equation}
where the second inequality follows by expanding $(f+g)^\ell-f^\ell$.

\begin{Lemma}\label{lem:me_algebra}
Let $Y$ be $\ell^1$ or $X$, and set $\kappa_{\ell^1}=1$, $\kappa_X=3\cdot2^{r}\kappa_d$. Then $\|x\|_{\ell^1}\le\kappa_d\|x\|_X$, and for $x,y\in Y$,
\begin{equation}\label{eq:me_young}
  \|x*y\|_Y\le\kappa_Y\|x\|_Y\|y\|_Y .
\end{equation}
Consequently, for functions $f,g$ with $\|f\|_Y,\|g\|_Y\le t$,
\begin{equation}\label{eq:me_exp_bounds}
  \|e^f-1\|_Y\le\kappa_Y^{-1}\big(e^{\kappa_Yt}-1\big),\qquad
  \|\mathscr R(f)-\mathscr R(g)\|_Y\le\big(e^{\kappa_Yt}-1\big)\|f-g\|_Y .
\end{equation}
\end{Lemma}

\begin{proof}
The bound $\|x\|_{\ell^1}\le\kappa_d\|x\|_X$ is immediate, and for
$Y=\ell^1$ \eqref{eq:me_young} is Young's inequality. For $Y=X$, fix $n$.
Since $|n|_\infty\le|k|_\infty+|n-k|_\infty$, every $k$ satisfies
$|n-k|_\infty\ge|n|_\infty/2$ or $|k|_\infty\ge|n|_\infty/2$. In the first
case $|x_{n-k}|\le2^r(1+|n|_\infty)^{-r}\|x\|_X$, while
$\sum_k|y_k|\le\kappa_d\|y\|_X$; the second case is symmetric. Hence
$(1+|n|_\infty)^r\sum_k|x_{n-k}||y_k|\le2^{r+1}\kappa_d\|x\|_X\|y\|_X$,
which gives \eqref{eq:me_young} because $2^{r+1}\kappa_d\le\kappa_X$.
By \eqref{eq:me_young}, $\|f^\ell\|_Y\le\kappa_Y^{\ell-1}t^\ell$ and, using
$f^\ell-g^\ell=\sum_{i=0}^{\ell-1}f^i(f-g)g^{\ell-1-i}$,
$\|f^\ell-g^\ell\|_Y\le\ell\,\kappa_Y^{\ell-1}t^{\ell-1}\|f-g\|_Y$ for
$\ell\ge1$. Dividing by $\ell!$ and summing the first bound over $\ell\ge1$
and the second over $\ell\ge2$ gives \eqref{eq:me_exp_bounds}, since
$\ell/\ell!=1/(\ell-1)!$.
\end{proof}

% \begin{proof}
%     The bound $\|x\|_{\ell^1}\le\kappa_d\|x\|_X$ is immediate, and for $Y=\ell^1$ \eqref{eq:me_young} is Young's inequality. For $Y=X$, fix $n$ and split the sum $\sum_k|x_{n-k}||y_k|$ into the indices with $|k|_\infty\le|n|_\infty/2$, those with $|n-k|_\infty\le|n|_\infty/2$, and the remaining ones. In the first part $|n-k|_\infty\ge|n|_\infty/2$, hence $|x_{n-k}|\le2^r(1+|n|_\infty)^{-r}\|x\|_X$, while $\sum_k|y_k|\le\kappa_d\|y\|_X$; the second part is symmetric; in the third part both $|k|_\infty$ and $|n-k|_\infty$ exceed $|n|_\infty/2$, and the same bound applies. Summing the three parts gives \eqref{eq:me_young}.

%     By \eqref{eq:me_young}, $\|f^\ell\|_Y\le\kappa_Y^{\ell-1}\|f\|_Y^\ell$ for $\ell\ge1$. Hence
%     \[
%       \|e^f-1\|_Y\le\sum_{\ell\ge1}\frac{\kappa_Y^{\ell-1}t^\ell}{\ell!}=\kappa_Y^{-1}\big(e^{\kappa_Yt}-1\big),
%     \]
%     and, using $f^\ell-g^\ell=\sum_{i=0}^{\ell-1}f^i(f-g)g^{\ell-1-i}$,
%     \[
%       \|\mathscr R(f)-\mathscr R(g)\|_Y
%       \le\sum_{\ell\ge2}\frac{\ell\,\kappa_Y^{\ell-1}t^{\ell-1}}{\ell!}\|f-g\|_Y
%       =\big(e^{\kappa_Yt}-1\big)\|f-g\|_Y .
%     \]
% \end{proof}

We next fix the constants that depend only on the class. For $c=\hat p\in\mathcal M(a,A,M)$, the bounds $p\ge a$ and $\|p\|_{C^{r+1}}\le M$ imply $\|\log p\|_{C^{r+1}}\le C(a,M)$ by the chain rule, and integration by parts as in the proof of Lemma~\ref{lem:fourier_trunc} gives
\begin{equation}\label{eq:me_envelopes}
  |\hat p_n|\le\bar c_n:=C_1(1+|n|_\infty)^{-(r+1)},\qquad
  |\widehat{\log p}_n|\le C_2(1+|n|_\infty)^{-(r+1)},\qquad n\in\Z^d .
\end{equation}
For a finite $I\subset\Z^d$, put $T_I(p)=(\hat p_{i-j})_{i,j\in I}$. The proof of Lemma~\ref{lem:commutator_decay} applies to every finite $I$ and shows that $T_I(p)^{-1}$ is dominated by
\begin{equation}\label{eq:me_kernel}
  K_n:=C_3(1+|n|_\infty)^{-(r+1)},\qquad n\in\Z^d,
\end{equation}
with the same $C_3$ for every finite $I$ and every $c\in\mathcal M(a,A,M)$. The constants $C_1,C_2,C_3$ depend only on $a,M,d,q$. We set $Q=K*\bar c$, so that $\|Q\|_X\le\kappa_XC_1C_3$ and $\|Q\|_{\ell^1}\le\|K\|_{\ell^1}\|\bar c\|_{\ell^1}$ by \eqref{eq:me_young}.
Choose $0<\sigma\le1$ such that
\begin{equation}\label{eq:me_sigma}
  \kappa_X\|Q\|_X\big(e^{\kappa_X\sigma}-1\big)\le\tfrac12,\qquad
  \|Q\|_{\ell^1}\big(e^{(1+\kappa_d)\sigma}-1\big)\le\tfrac12,
\end{equation}
and let $N_*$ be the smallest integer with
\begin{equation}\label{eq:me_Nstar}
  2\big(1+\kappa_X\|Q\|_X\big)C_2\le\sigma\,(N_*+2).
\end{equation}

Finally, let $A_N=T_{B_N}(p)$. For $g\in\mathcal P_N$ and $n\in B_N$, since $\hat g$ is supported in $B_N$,
\begin{equation}\label{eq:me_AN}
  (A_N\hat g)_n=\sum_{k\in B_N}\hat p_{n-k}\hat g_k=\widehat{pg}_n .
\end{equation}
For real $f$ with $\hat f\in\ell^1$, let $\mathcal B_Nf\in\mathcal P_N$ be the polynomial whose coefficient vector $y\in\C^{B_N}$ solves $A_Ny=(\widehat{pf}_n)_{n\in B_N}$. Since $A_N$ and its inverse map Hermitian vectors to Hermitian vectors, $\mathcal B_Nf$ is real. For $n\in B_N$, \eqref{eq:me_kernel} and \eqref{eq:me_envelopes} give
\[
  |\widehat{\mathcal B_Nf}_n|
  \le\sum_{k\in B_N}K_{n-k}\,|\widehat{pf}_k|
  \le\sum_{k}K_{n-k}\sum_{l}\bar c_{k-l}|\hat f_l|
  =\big(Q*|\hat f|\big)_n ,
\]
and $\widehat{\mathcal B_Nf}_n=0$ for $n\notin B_N$. Together with \eqref{eq:me_young} this yields
\begin{equation}\label{eq:me_BN}
  |\widehat{\mathcal B_Nf}|\le Q*|\hat f|,\qquad
  \|\mathcal B_Nf\|_X\le\kappa_X\|Q\|_X\|f\|_X,\qquad
  \|\mathcal B_Nf\|_{\ell^1}\le\|Q\|_{\ell^1}\|f\|_{\ell^1}.
\end{equation}

\begin{Lemma}\label{lem:me_exist}
Let $c\in\mathcal M(a,A,M)$ and $N\ge N_*$. Then $c|_{B_N}\in\mathcal D(\Ecal)$, and $\Lambda_N:=\Lambda(c)$ can be written as $\Lambda_N=\log p+v$ with
\begin{equation}\label{eq:me_v_envelope}
  |\hat v_n|\le V_n:=\sigma(1+|n|_\infty)^{-r},\qquad
  |\widehat{e^{\Lambda_N}}_n|\le\Phi_n:=C_\Phi(1+|n|_\infty)^{-r},
  \qquad n\in\Z^d,
\end{equation}
where $C_\Phi:=\kappa_XC_1\big(1+\kappa_X^{-1}(e^{\kappa_X\sigma}-1)\big)$ depends only on $a,M,d,q$.
\end{Lemma}

\begin{proof}
    Set $h:=(I-P_N)\log p$. By \eqref{eq:me_envelopes}, $\|h\|_X=\sup_{|n|_\infty>N}(1+|n|_\infty)^{r}|\widehat{\log p}_n|\le C_2/(N+2)$.
    On the closed set $\{v\ \text{real-valued}:\ \|v\|_X\le\sigma\}$ define
    $
      \mathcal F(v):=-h+\mathcal B_N\big(h-\mathscr R(v)\big).
    $
    Since $h$ and $\mathscr R(v)$ are real with coefficients in $\ell^1$, $\mathcal F(v)$ is real-valued. By \eqref{eq:me_BN} and \eqref{eq:me_Nstar},
    \[
      \|\mathcal F(0)\|_X\le\|h\|_X+\|\mathcal B_Nh\|_X
      \le\big(1+\kappa_X\|Q\|_X\big)\frac{C_2}{N+2}\le\frac{\sigma}{2},
    \]
    and for $\|v\|_X,\|v'\|_X\le\sigma$, \eqref{eq:me_BN}, \eqref{eq:me_exp_bounds} and \eqref{eq:me_sigma} give
    \[
      \|\mathcal F(v)-\mathcal F(v')\|_X
      \le\kappa_X\|Q\|_X\|\mathscr R(v)-\mathscr R(v')\|_X
      \le\kappa_X\|Q\|_X\big(e^{\kappa_X\sigma}-1\big)\|v-v'\|_X
      \le\tfrac12\|v-v'\|_X .
    \]
    Hence $\mathcal F$ maps the set into itself and is a contraction, so it has a fixed point $v$ with $\|v\|_X\le\sigma$, which is the first bound in \eqref{eq:me_v_envelope}.

    The fixed-point equation reads $v+h=\mathcal B_N(h-\mathscr R(v))$; in particular $v+h\in\mathcal P_N$. Applying $A_N$ to both sides and using \eqref{eq:me_AN} on the left and the definition of $\mathcal B_N$ on the right, we obtain $\widehat{p(v+h)}_n=\widehat{p(h-\mathscr R(v))}_n$ for $n\in B_N$, that is,
    \[
      \widehat{p\,(v+\mathscr R(v))}_n=\widehat{p\,(e^v-1)}_n=0,\qquad n\in B_N .
    \]
    Therefore $\Lambda_N:=\log p+v=P_N\log p+(v+h)$ belongs to $\mathcal P_N$, and $e^{\Lambda_N}=pe^v=p+p(e^v-1)$ satisfies $\widehat{e^{\Lambda_N}}_n=\hat p_n=c_n$ for $n\in B_N$. Thus $c|_{B_N}\in\mathcal D(\Ecal)$, and by the uniqueness noted after \eqref{eq:me_closure}, $\Lambda_N=\Lambda(c)$. Finally, $\|p\|_X\le C_1$ by \eqref{eq:me_envelopes}, and \eqref{eq:me_young}, \eqref{eq:me_exp_bounds} give
    \[
      \|e^{\Lambda_N}\|_X\le\kappa_X\|p\|_X\|e^v\|_X
      \le\kappa_XC_1\big(1+\kappa_X^{-1}(e^{\kappa_X\sigma}-1)\big)=C_\Phi ,
    \]
    which is the second bound in \eqref{eq:me_v_envelope}.
\end{proof}

\begin{Lemma}\label{lem:me_perturb}
Let $c\in\mathcal M(a,A,M)$, $N\ge N_*$, and $\delta_*:=\sigma/(2\|K\|_{\ell^1})$. Let $w=(w_n)_{n\in B_N}$ be non-negative with $\|w\|_{1,N}<\delta_*$, extended by zero outside $B_N$, and define
\begin{equation}\label{eq:me_W}
  W^{(0)}=0,\qquad W^{(j+1)}=K*w+Q*\big(R(V+W^{(j)})-R(V)\big),\qquad j\ge0 .
\end{equation}
Then $W^{(j)}$ is non-decreasing in $j$ and converges to a non-negative sequence $W(w)$ with
\begin{equation}\label{eq:me_W_bound}
  \|W(w)\|_{\ell^1}\le2\|K\|_{\ell^1}\|w\|_{1,N}.
\end{equation}
Moreover, every Hermitian $\tilde c\in\C^{B_N}$ with $|\tilde c_n-c_n|\le w_n$ on $B_N$ belongs to $\mathcal D(\Ecal)$ and satisfies
\begin{equation}\label{eq:me_lip_pointwise}
  |\Ecal_m(\tilde c)-\Ecal_m(c)|\le\big(\Phi*E(W(w))\big)_m,\qquad m\in\Scal_{N,S}.
\end{equation}
\end{Lemma}

\begin{proof}
    Set $t_w:=2\|K\|_{\ell^1}\|w\|_{1,N}$, so that $t_w<\sigma$, and note that $\|V\|_{\ell^1}\le\kappa_d\sigma$. For non-negative $W$ with $\|W\|_{\ell^1}\le\sigma$, the argument of Lemma~\ref{lem:me_algebra} in the convolution algebra $\ell^1$ gives
    \begin{equation}\label{eq:me_R_lip}
      \|R(V+W)-R(V)\|_{\ell^1}\le\big(e^{(1+\kappa_d)\sigma}-1\big)\|W\|_{\ell^1}.
    \end{equation}
    The right-hand side of \eqref{eq:me_W} is non-decreasing in $W$, and $W^{(1)}=K*w\ge0=W^{(0)}$, so the sequence $W^{(j)}$ is non-decreasing. If $\|W^{(j)}\|_{\ell^1}\le t_w$, then by Young's inequality, \eqref{eq:me_R_lip} and \eqref{eq:me_sigma},
    \[
      \|W^{(j+1)}\|_{\ell^1}
      \le\|K\|_{\ell^1}\|w\|_{1,N}+\|Q\|_{\ell^1}\big(e^{(1+\kappa_d)\sigma}-1\big)t_w
      \le\tfrac12t_w+\tfrac12t_w=t_w .
    \]
    By induction, $\|W^{(j)}\|_{\ell^1}\le t_w$ for all $j$, and the monotone limit $W(w)$ exists and satisfies \eqref{eq:me_W_bound}.

    Now let $\tilde c$ be as in the statement, and set $\epsilon:=\tilde c-c|_{B_N}$, a Hermitian vector with $|\epsilon_n|\le w_n$. Let $v$ and $\Lambda_N$ be as in Lemma~\ref{lem:me_exist}. On $\{u\in\mathcal P_N:\ \|u\|_{\ell^1}\le\sigma\}$ define
    \begin{equation}\label{eq:me_G}
      \mathcal G(u):=A_N^{-1}\epsilon-\mathcal B_N\big(\mathscr R(v+u)-\mathscr R(v)\big),
    \end{equation}
    where $A_N^{-1}\epsilon$ is identified with the polynomial in $\mathcal P_N$ having these coefficients; it is real since $A_N^{-1}$ preserves Hermitian vectors. By \eqref{eq:me_kernel}, $\|\mathcal G(0)\|_{\ell^1}=\|A_N^{-1}\epsilon\|_{\ell^1}\le\|K\|_{\ell^1}\|w\|_{1,N}<\sigma/2$, and since $\|v\|_{\ell^1}\le\kappa_d\sigma$, for $\|u\|_{\ell^1},\|u'\|_{\ell^1}\le\sigma$ we have $\|v+u\|_{\ell^1},\|v+u'\|_{\ell^1}\le(1+\kappa_d)\sigma$, so \eqref{eq:me_BN}, \eqref{eq:me_exp_bounds} and \eqref{eq:me_sigma} give
    \[
      \|\mathcal G(u)-\mathcal G(u')\|_{\ell^1}
      \le\|Q\|_{\ell^1}\big(e^{(1+\kappa_d)\sigma}-1\big)\|u-u'\|_{\ell^1}
      \le\tfrac12\|u-u'\|_{\ell^1}.
    \]
    Hence $\mathcal G$ has a fixed point $u$ with $\|u\|_{\ell^1}\le\sigma$. Applying $A_N$ to the fixed-point equation, using \eqref{eq:me_AN} and the identity $u+\mathscr R(v+u)-\mathscr R(v)=e^{v+u}-e^{v}$, we obtain
    \[
      \widehat{p\,(e^{v+u}-e^v)}_n=\epsilon_n,\qquad n\in B_N,
    \]
    that is, $\widehat{e^{\Lambda_N+u}}_n=c_n+\epsilon_n=\tilde c_n$ for $n\in B_N$. Since $\Lambda_N+u\in\mathcal P_N$, this proves $\tilde c\in\mathcal D(\Ecal)$ and $\Lambda(\tilde c)=\Lambda_N+u$.

    It remains to bound $\hat u$ by a sequence depending only on $w$. The iterates $u^{(0)}=0$, $u^{(j+1)}=\mathcal G(u^{(j)})$ converge to $u$ in $\ell^1$. Suppose $|\widehat{u^{(j)}}|\le W^{(j)}$ componentwise. By \eqref{eq:me_kernel}, \eqref{eq:me_BN}, \eqref{eq:me_majorants} and \eqref{eq:me_v_envelope},
    \[
      |\widehat{u^{(j+1)}}|
      \le K*|\epsilon|+Q*\big|\widehat{\mathscr R(v+u^{(j)})-\mathscr R(v)}\big|
      \le K*w+Q*\big(R(V+W^{(j)})-R(V)\big)=W^{(j+1)} .
    \]
    Since $u^{(0)}=0=W^{(0)}$, induction and passage to the limit give $|\hat u|\le W(w)$. Finally,
    \[
      \Ecal_m(\tilde c)-\Ecal_m(c)
      =\widehat{e^{\Lambda_N+u}}_m-\widehat{e^{\Lambda_N}}_m
      =\widehat{e^{\Lambda_N}\big(e^{u}-1\big)}_m ,
    \]
    and \eqref{eq:me_v_envelope} together with \eqref{eq:me_majorants} yields \eqref{eq:me_lip_pointwise}.
\end{proof}

\begin{Prop}\label{prop:me_closure}
The closure \eqref{eq:me_closure} satisfies Assumption~\ref{asm:closure} on $\mathcal M(a,A,M)$ for every $N\ge N_*$ and every $S\in\N_0$, with $\delta_*$ as in Lemma~\ref{lem:me_perturb} and
\[
  C_{\mathrm{con}}=\frac{2d\,3^{d-1}}{q}\,C_\Phi,\qquad
  C_{\mathrm{sh}}=2e\,\kappa_dC_\Phi\|K\|_{\ell^1}.
\]
The constants $N_*,\delta_*,C_{\mathrm{con}},C_{\mathrm{sh}}$ depend only on $a,M,d,q$.
\end{Prop}

\begin{proof}
    Every $\tilde c\in\mathcal D(\Ecal)$ is the moment array of the real density $e^{\Lambda(\tilde c)}$, whose Fourier coefficients are Hermitian; this proves condition (i).

    For condition (ii), take $\phi=\Phi|_{\Scal_{N,S}}$, which does not depend on $c$. By Lemma~\ref{lem:me_exist}, $|\Ecal_m(c)|=|\widehat{e^{\Lambda_N}}_m|\le\phi_m$ for every $c\in\mathcal M(a,A,M)$ and $m\in\Scal_{N,S}$. Since the number of indices with $|m|_\infty=j$ is $(2j+1)^d-(2j-1)^d\le2d\,3^{d-1}j^{d-1}$,
    \[
      \sum_{m\in\Scal_{N,S}}\phi_m
      \le C_\Phi\sum_{j>N}2d\,3^{d-1}j^{d-1}(1+j)^{-r}
      \le2d\,3^{d-1}C_\Phi\sum_{j>N}j^{-(q+1)}
      \le\frac{2d\,3^{d-1}C_\Phi}{q}\,N^{-q}
      =C_{\mathrm{con}}N^{-q}.
    \]

    For condition (iii), take $\psi(w)=\Phi*E(W(w))$. Since $K,Q,V,\Phi$ depend only on $a,M,d,q$, the sequence $\psi(w)$ depends only on $w$. Lemma~\ref{lem:me_perturb} gives the pointwise bound in \eqref{eq:asm_static_lip}. With $t_w=2\|K\|_{\ell^1}\|w\|_{1,N}\le1$, Young's inequality, $\|E(W)\|_{\ell^1}\le e^{\|W\|_{\ell^1}}-1$, \eqref{eq:me_W_bound} and $\|\Phi\|_{\ell^1}\le\kappa_dC_\Phi$ yield
    \[
      \sum_{m\in\Scal_{N,S}}\psi_m(w)
      \le\|\Phi\|_{\ell^1}\|E(W(w))\|_{\ell^1}
      \le\kappa_dC_\Phi\big(e^{t_w}-1\big)
      \le e\,\kappa_dC_\Phi\,t_w
      =C_{\mathrm{sh}}\|w\|_{1,N}.
    \]
\end{proof}

The Burg closure \eqref{eq:burg_closure} of Example~\ref{ex:burg} is treated by the same argument as the Shannon closure, with the exponential replaced by the reciprocal. We look for $\mathcal{Q}=1/p+v$ instead of $\Lambda=\log p+v$, and in place of $e^{\log p+v}=pe^{v}$ we use
\[
  \frac{1}{1/p+v}=p-p^{2}v+\mathscr T(v),\qquad
  \mathscr T(v)=\frac{p^{3}v^{2}}{1+pv}=\sum_{k\ge0}(-1)^{k}p^{k+3}v^{k+2}.
\]
Accordingly, $h$ becomes $(I-P_N)(1/p)$, the matrix $A_N$ becomes $T_{B_N}(p^{2})$, the polynomial $\mathcal B_Nf$ is defined through $\widehat{p^{2}f}$ instead of $\widehat{pf}$, and $\mathscr R$ is replaced by $-p^{-2}\mathscr T$, so that $\mathcal B_N(p^{-2}\mathscr T(v))$ is bounded componentwise by $K*|\widehat{\mathscr T(v)}|$. In \eqref{eq:me_G}, the term $A_N^{-1}\epsilon$ is also replaced by $-A_N^{-1}\epsilon$, with $\epsilon$ unchanged. Since $p^{2}\ge a^{2}$ and both $\|p^{2}\|_{C^{r+1}}$ and $\|1/p\|_{C^{r+1}}$ are bounded in terms of $a$ and $M$, a dominating kernel $K$ for $T_I(p^{2})^{-1}$ and the bounds \eqref{eq:me_envelopes}, now with $1/p$ in place of $\log p$, are obtained exactly as before. Choose $\sigma,\delta_*>0$ sufficiently small and $N_*$ sufficiently large, uniformly over $\mathcal M(a,A,M)$, so that the reciprocal series converge on the corresponding $X$ and $\ell^1$ balls, $\mathcal{Q},\mathcal{Q}+u>0$, and the Picard maps and their non-negative majorant maps are self-maps with contraction factors at most $1/2$. This is possible since the nonlinear Lipschitz constants are $O(\sigma)$. The common coefficientwise majorants are obtained from the displayed series using $|\hat p|\le\bar c$ and the inverse kernel $K$. Thus the arguments of Lemmas~\ref{lem:me_exist}--\ref{lem:me_perturb} apply with recomputed constants. For the final perturbation estimate, use $(\mathcal{Q}+u)^{-1}-\mathcal{Q}^{-1}=-p^2u+\mathscr T(v+u)-\mathscr T(v)$. The same majorant argument gives $\psi(w)$ depending only on the class parameters and $w$, with $\sum_{m\in\Scal_{N,S}}\psi_m(w)\le C_{\mathrm{sh}}\|w\|_{1,N}$. Together with the same shell-decay argument and Hermitian symmetry, this verifies Assumption~\ref{asm:closure} for the Burg closure \eqref{eq:burg_closure}, with constants depending only on $a,M,d,q$.

\section{Additional proofs for Section~\ref{sec:mrpc_analysis}}
\label{app:mrpc_proofs}

In this appendix we collect the proofs of Propositions~\ref{prop:exp_conv}, \ref{prop:stat_bias}, and~\ref{prop:mrpc_burg_comparison}, beginning with a weighted $\ell^1$ Lipschitz estimate for $\T^d$-$\mRPC$ used in the first two results.

\begin{Lemma}\label{lem:weighted_lip}
Let $0<a\le A$, $M>0$ and $0\le s\le q$. There are $\delta_s\in(0,\delta_*]$ and $C_s>0$, depending only on $a,M,d,q,s$, such that for every $c\in\Mcal(a,A,M)$ and every Hermitian $\tilde c\in\C^{B_N}$ with $\delta_N(c,\tilde c)<\delta_s$,
\[
\sum_{m\in\Scal_{N,S}}(1+|m|_\infty)^s\,|\Ecal_m(\tilde c)-\Ecal_m(c)|\le C_s\sum_{n\in B_N}(1+|n|_\infty)^s\,|\tilde c_n-c_n| .
\]
\end{Lemma}

\begin{proof}
Let $\epsilon=|\tilde c-c|$, extended by zero outside $B_N$. The proof of Proposition~\ref{prop:stable_error} bounds $|\Ecal_m(\tilde c)-\Ecal_m(c)|$ by $(\epsilon*\tilde\Kcal*|\tilde c|)(m)+(|c|*\tilde\Kcal*\epsilon*\Kcal*|\tilde c|)(m)+(|c|*\Kcal*\epsilon)(m)$, with $\tilde\Kcal=\sum_{l\ge0}(\Kcal*\epsilon)^{*l}*\Kcal$, $|c|\le\bar c$ and $|\tilde c|\le\bar c+\epsilon$. Expanding, the right-hand side is a sum of convolutions $f_1*\dots*f_k$ of sequences in $\{\epsilon,\Kcal,\bar c\}$, each containing $\epsilon$; the term of order $l$ in $\tilde\Kcal$ has $k\le 2l+5$ factors. Since $1+|\sum_ia_i|_\infty\le k\max_i(1+|a_i|_\infty)$,
\[
\sum_n(1+|n|_\infty)^s(f_1*\dots*f_k)_n\le k^s\sum_{i=1}^k\normw{f_i}{s}\prod_{j\ne i}\|f_j\|_{\ell^1}.
\]
Let $B=\max\{1,\normw{\Kcal}{s},\normw{\bar c}{s}+1\}$, which is finite since $\Kcal,\bar c\in\ell^1_q$. Placing the weight on a factor $\epsilon$, or on another factor while bounding one factor $\epsilon$ by $\|\epsilon\|_{\ell^1}\le\normw{\epsilon}{s}$, each term of order $l$ is bounded by $(2l+5)^{s+1}B^{5}(B\|\epsilon\|_{\ell^1})^{l}\normw{\epsilon}{s}$. Choosing $\delta_s\le\min\{\delta_*,1/(2B)\}$ makes the sum over $l$ converge, which gives the claim.
\end{proof}

\begin{proof}[Proof of Proposition~\ref{prop:exp_conv}]
Let $e^k_n=\hat c^{\,k}_n-c_n$ for $n\in B_N$ and $e^k_m=\Ecal_m(\hat c^{\,k})-c_m=\Ecal_m(\hat c^{\,k})-\Ecal_m(c)$ for $m\in\Scal_{N,S}$; then $e^k_0=0$. Since $p_\infty$ is stationary and the closure is exact at $c$, $\Fcal_N(c)=0$, and subtracting gives, for $n\in B_N\setminus\{0\}$ and $\mu_n=n^\top\nu_0n\ge\lambda_0|n|_2^2$,
\[
e^{k+1}_n=(1-h\mu_n)e^k_n-h\sum_{0<|s|_\infty\le S_\sigma}(n^\top\nu_sn)\,e^k_{n+s}-ih\sum_{|s|_\infty\le S_b}(n\cdot b_s)\,e^k_{n+s}.
\]
By Assumption~\ref{asm:cfl}, $0\le1-h\mu_n\le1$. Take absolute values, sum over $n$, and shift $m=n+s$. For $m\ne0$, $|m-s|_2\le(1+S_2)|m|_2$ and $|m|_2\le|m|_2^2$, so
\[
\delta_N(c,\hat c^{\,k+1})\le\delta_N(c,\hat c^{\,k})-h\lambda_0\sum_{n\in B_N\setminus\{0\}}|n|_2^2|e^k_n|
+h\lambda_0\Big((1+S_2)^2\theta_0+(1+S_2)\frac{\|b\|_{\ell^1}}{\lambda_0}\Big)\sum_{m\ne0}|m|_2^2|e^k_m|,
\]
where the last sum runs over $B_N\cup\Scal_{N,S}$. By Lemma~\ref{lem:weighted_lip} with $s=2$ and $(1+|n|_\infty)^2\le4|n|_2^2$ for $n\ne0$, its part over $\Scal_{N,S}$ is at most $4dC_2\sum_{n\in B_N\setminus\{0\}}|n|_2^2|e^k_n|$, as long as $\delta_N(c,\hat c^{\,k})<\delta_2$. Hence
$\delta_N(c,\hat c^{\,k+1})\le\delta_N(c,\hat c^{\,k})-h(1-\kappa)\lambda_0\sum_{n\ne0}|n|_2^2|e^k_n|\le(1-h(1-\kappa)\lambda_0)\,\delta_N(c,\hat c^{\,k})$, using $|n|_2\ge1$. The error decreases, so $\hat c^{\,k}$ stays in the ball where Lemma~\ref{lem:weighted_lip} applies, and induction concludes.
\end{proof}

\begin{proof}[Proof of Proposition~\ref{prop:stat_bias}]
\textup{(i)} Let $\rho=\Gamma_N\eta_\infty/((1-\kappa)\lambda_0)<\delta_2$, and let $\Bcal$ be the compact convex set of Hermitian $x\in\C^{B_N}$ with $x_0=1$ and $\delta_N(c,x)\le\rho$. Since the exact stationary hierarchy holds at $c$ with the true shell moments, $\Fcal_N(c)_n=\sum_s\big(-(n^\top\nu_sn)-i(n\cdot b_s)\big)(\Ecal_{n+s}(c)-c_{n+s})$, the sum running over $n+s\in\Scal_{N,S}$, and $|n|_2\le\sqrt d\,N$ gives $\|\Fcal_N(c)\|_{1,N}\le\Gamma_N\eta_\infty$. For $x\in\Bcal$, the computation in the proof of Proposition~\ref{prop:exp_conv}, with $e_n=x_n-c_n$ and $e_m=\Ecal_m(x)-\Ecal_m(c)$, gives $\|x-c+h(\Fcal_N(x)-\Fcal_N(c))\|_{1,N}\le(1-h(1-\kappa)\lambda_0)\rho$, hence $\delta_N(c,x+h\Fcal_N(x))\le(1-h(1-\kappa)\lambda_0)\rho+h\Gamma_N\eta_\infty=\rho$. The map $x\mapsto x+h\Fcal_N(x)$ is continuous on $\Bcal\subset\Dcal(\Ecal)$ and maps $\Bcal$ into itself, so it has a fixed point by Brouwer's theorem.

\textup{(ii)} At a fixed point, $\Fcal_N(\hat c^{\,*})=0$. Let $e_n=\hat c^{\,*}_n-c_n$ on $B_N$ and $e_m=\Ecal_m(\hat c^{\,*})-c_m$ on $\Scal_{N,S}$. Subtracting the exact stationary hierarchy and dividing by $\mu_n\ge\lambda_0|n|_2^2\ge\lambda_0$ gives, for $n\ne0$, $|e_n|\le\sum_{s\ne0}\lambda_0^{-1}\|\nu_s\|_{2\to2}|e_{n+s}|+\sum_s\lambda_0^{-1}|b_s|_2|e_{n+s}|$. Summing over $n$, $\delta\le\kappa_0(\delta+\sum_{m\in\Scal_{N,S}}|e_m|)$ with $\delta=\delta_N(c,\hat c^{\,*})$. By Proposition~\ref{prop:stable_error}, $\sum_m|\Ecal_m(\hat c^{\,*})-\Ecal_m(c)|\le C_{\mathrm{sh}}\delta$, so $\sum_m|e_m|\le C_{\mathrm{sh}}\delta+\eta_\infty$, and the claim follows.
\end{proof}

\begin{proof}[Proof of Proposition~\ref{prop:mrpc_burg_comparison}]
By Appendix~\ref{app:me}, the Burg closure exists in a fixed $\ell^1$ neighborhood of $c|_{B_N}$.
Since $\|\tilde c-c\|_{1,N}\le D_N\|\tilde c-c\|_{\ell^\infty(B_N)}$, this gives the lower bound.

To control the mRPC extension at this scale, recall from Lemma~\ref{lem:commutator_decay} that
$|(G_m(c)^{-1})_{ij}|\lesssim(1+|i-j|_\infty)^{-r-1}$. The coefficients $c_n$ have the same decay.
Convolution preserves this decay, so on the shell \eqref{eq:mRPC_closure_def} gives
$D_N(|\Ecal_m(c)|+|c_m|)\lesssim N^{d-r-1}=N^{-q-1}$.
For any fixed $C_0$, $\Ecal_m$ is uniformly Lipschitz on arrays within $C_0/D_N$ of $c$ admitting a density
bounded below by $a/2$. Indeed, suppress $m$, write $x_i=G^{-1}g_i$ at $c$ and use primes at a perturbed array.
Decay gives $\|x_i\|_1\lesssim1$ and positivity gives $\|(G')^{-1}\|_{2\to2}\le2/a$.
As the entries of $\Delta G$ and $\Delta g_i$ are $O(D_N^{-1})$, $\|x_i'-x_i\|_1\le\sqrt{D_N}\,\|(G')^{-1}\|_{2\to2}\|\Delta g_i-\Delta Gx_i\|_2\lesssim1$.

For any two such arrays the identity
$\Delta\Ecal_m=(\Delta g_1)^*x_2'+x_1^*(\Delta g_2-\Delta Gx_2')$
now gives the claim. In particular, if $\|\tilde c-c\|_{\ell^\infty(B_N)}\le\delta/D_N$,
then $\tilde p\ge a-\delta$. Replacing its shell coefficients by the mRPC values changes it by at most
$C(\delta+N^{-q-1})$ in $L^\infty$, since $|\Scal_{N,S}|\lesssim D_N$ for $S\le N$.
For small $\delta$ and large $N$ this preserves positivity. The Fej\'er means preserve any positive lower bound,
and restoring finitely many prescribed coefficients costs arbitrarily little in $L^\infty$.

For the upper bound let $P_L$ project onto the trigonometric polynomials $\Pcal_L$ supported in $B_L$.
With $L=\lfloor N/2\rfloor$, introduce a single zero in the denominator by setting
\[
 F(\theta)=\prod_{\alpha=1}^d\left|\frac1L\sum_{k=0}^{L-1}e^{ik\theta_\alpha}\right|^2,
 \qquad \mathcal Q=Z\,P_L(1/p)(1-F),\qquad f=1/\mathcal Q ,
\]
where $Z$ normalizes $f$. On $[-\pi,\pi]^d$ we have
$1-F\gtrsim\min\{1,L^2|\theta|_\infty^2\}$.
For a coordinate of largest modulus, this follows from the geometric sum when $|\theta|_\infty\ge2\pi/L$
and from $1-\cos(k\theta_\alpha)\gtrsim k^2\theta_\alpha^2$ for $k\le L/2$ otherwise.
Integrating separately on $|\theta|_\infty\le1/L$ and its complement gives
$\int F/(1-F)\lesssim L^{-d}$ since $d>2$ and $\int F=L^{-d}$.
Fourier decay gives $\|(I-P_L)(1/p)\|_{L^\infty}\lesssim L^{-q-1}$, while Parseval bounds the $L^2$ error by $CL^{-r-1}$.
It follows that $Z=1+O(D_N^{-1})$, $f\ge a/2$ and $\|f-p\|_{L^1}\lesssim D_N^{-1}$.
If some $\mathcal Q'>0$ in $\Pcal_N$ gave the same stored moments, testing $f-1/\mathcal Q'$
against $\mathcal Q'-\mathcal Q\in\Pcal_N$ would give
$\int(\mathcal Q'-\mathcal Q)^2/(\mathcal Q'\mathcal Q)=0$, contrary to $\mathcal Q(0)=0$.
The Lipschitz estimate bounds each mRPC error for $f$ by $O(D_N^{-1})$.
Thus the shell correction costs $O(|\Scal_{N,S}|/D_N)=O(S/N)$ in $L^\infty$.
Taking $\xi_0$ small and using the same Fej\'er approximation completes the proof.

\end{proof}

\section*{Acknowledgments}

GB was partly supported by the Visiting Professors Scheme of the University of Hong Kong (2026/27). ZZ was partly supported by the Hong Kong RGC Grant (Projects 17304324 and 17300325), the Seed Funding Programme for Basic Research (HKU), and the Hong Kong RGC Research Fellow Scheme (2025). The computations were performed using the research computing facilities offered by Information Technology Services, the University of Hong Kong.

\section*{Use of generative AI}

Generative AI (Claude Fable 5.1 and Opus 5.5) was used in the preparation of this work: to help draft and revise the text and the proofs; to audit the manuscript for internal consistency and gaps in its arguments and proofs; to help with bibliographical data; and to assist in debugging numerical experiment scripts. All such output was checked by the authors, who are solely accountable for the correctness of all statements, proofs, and numerical results.

    \bibliography{main}
    
\end{document}